\pdfoutput=1
\documentclass[11pt,letterpaper]{article}

\usepackage[T1]{fontenc}
\usepackage[scaled=0.92]{helvet}
\usepackage[letterpaper,top=1in,bottom=1in,left=1in,right=1in]{geometry}
\usepackage{amsmath}
\usepackage{amsthm}
\usepackage{mathptmx}
\usepackage{amssymb}
\usepackage{bm}
\usepackage{setspace}
\usepackage{fancyhdr}
\usepackage{xcolor}
\usepackage{graphicx,booktabs}
\graphicspath{{./}{figures/}}
\usepackage[labelfont=bf,font=small,labelsep=space]{caption}

\usepackage{natbib}
 \bibpunct[, ]{(}{)}{,}{a}{}{,}%

\definecolor{preprintlink}{RGB}{12,52,118}
\usepackage[
  colorlinks=true,
  linkcolor=preprintlink,
  citecolor=preprintlink,
  urlcolor=preprintlink,
  bookmarksopen=true,
  bookmarksnumbered=true,
  pdftitle={Finding a Population Having the Better Distribution: Theory and Sequential Search},
  pdfauthor={Michael N. Katehakis, Sheldon M. Ross, Tianchi Zhao},
  pdfsubject={Sequential Bayesian Analysis, Optimal Search and Surveillance, Multi-Armed Bandits, Optimal Stopping},
  pdfkeywords={search and surveillance, sequential target detection, multi-armed bandits, Gittins index, optimal stopping}
]{hyperref}

\renewcommand{\normalsize}{\fontsize{11.5pt}{16.5pt}\selectfont}
\normalsize

\newtheoremstyle{preprint-thm}
  {8pt}{8pt}{\itshape}{}{\scshape}{.}{0.5em}{}
\newtheoremstyle{preprint-rem}
  {8pt}{8pt}{\normalfont}{}{\scshape}{.}{0.5em}{}

\theoremstyle{preprint-thm}
\newtheorem{theorem}{Theorem}
\newtheorem{lemma}{Lemma}
\newtheorem{corollary}{Corollary}
\newtheorem{proposition}{Proposition}
\newtheorem{assumption}{Assumption}

\theoremstyle{preprint-rem}
\newtheorem{remark}{Remark}

\newcommand{\Halmos}{\hfill$\square$}
\makeatletter
\renewenvironment{proof}[1]{%
  \par\vspace{4pt}\noindent\emph{#1}\hspace{0.75em}\ignorespaces
}{%
  \par\vspace{6pt}%
}

\renewcommand\section{\@startsection{section}{1}{\z@}%
  {-14pt \@plus -3pt \@minus -2pt}%
  {6pt \@plus 2pt}%
  {\normalfont\large\bfseries\sffamily}}
\renewcommand\subsection{\@startsection{subsection}{2}{\z@}%
  {-11pt \@plus -2pt \@minus -2pt}%
  {4pt \@plus 1pt}%
  {\normalfont\normalsize\bfseries\sffamily}}
\renewcommand\paragraph{\@startsection{paragraph}{4}{\z@}%
  {6pt \@plus 2pt \@minus 1pt}%
  {-0.6em}%
  {\normalfont\normalsize\itshape}}
\makeatother

\newcommand{\ACKNOWLEDGMENT}[1]{%
  \subsection*{Acknowledgments}
  {\small #1\par}%
}

\newcommand{\ECSwitch}{%
  \clearpage
  \setcounter{section}{0}%
  \renewcommand{\thesection}{A.\arabic{section}}%
  \renewcommand{\theHsection}{A.\arabic{section}}%
  \setcounter{subsection}{0}%
  \renewcommand{\thesubsection}{A.\arabic{section}.\arabic{subsection}}%
  \renewcommand{\theHsubsection}{A.\arabic{section}.\arabic{subsection}}%
  \setcounter{equation}{0}%
  \renewcommand{\theequation}{A.\arabic{equation}}%
  \renewcommand{\theHequation}{A.\arabic{equation}}%
  \setcounter{table}{0}%
  \renewcommand{\thetable}{A.\arabic{table}}%
  \renewcommand{\theHtable}{A.\arabic{table}}%
  \setcounter{figure}{0}%
  \renewcommand{\thefigure}{A.\arabic{figure}}%
  \renewcommand{\theHfigure}{A.\arabic{figure}}%
  \setcounter{theorem}{0}%
  \renewcommand{\thetheorem}{A.\arabic{theorem}}%
  \renewcommand{\theHtheorem}{A.\arabic{theorem}}%
  \setcounter{lemma}{0}%
  \renewcommand{\thelemma}{A.\arabic{lemma}}%
  \renewcommand{\theHlemma}{A.\arabic{lemma}}%
  \setcounter{proposition}{0}%
  \renewcommand{\theproposition}{A.\arabic{proposition}}%
  \renewcommand{\theHproposition}{A.\arabic{proposition}}%
  \setcounter{corollary}{0}%
  \renewcommand{\thecorollary}{A.\arabic{corollary}}%
  \renewcommand{\theHcorollary}{A.\arabic{corollary}}%
  \setcounter{remark}{0}%
  \renewcommand{\theremark}{A.\arabic{remark}}%
  \renewcommand{\theHremark}{A.\arabic{remark}}%
  \fancyhf{}%
  \fancyhead[L]{\footnotesize \textbf{Katehakis, Ross, and Zhao:} \emph{Finding a Population Having the Better Distribution}}%
  \fancyhead[R]{\small \thepage}%
}

\newcommand{\ECHead}[1]{%
  \noindent{\Large\bfseries\sffamily #1\par}%
  \vspace{6pt}%
  \noindent\rule{\textwidth}{0.6pt}\par
  \vspace{10pt}%
}

\fancypagestyle{firstpage}{%
  \fancyhf{}%
  \fancyfoot[C]{\footnotesize \thepage}%
}

\newcommand{\bet}{\beta}
\newcommand{\de}{\delta}
\newcommand{\al}{\alpha}
\newcommand{\si}{\sigma}
\newcommand{\E}{\mathbb{E}}
\newcommand{\PR}{\mathbb{P}}
\newcommand{\lst}{\le_{\mathrm{st}}}
\newcommand{\gst}{\ge_{\mathrm{st}}}
\DeclareMathOperator{\logit}{logit}

\begin{document}
\thispagestyle{firstpage}

\noindent{\LARGE\bfseries\sffamily Finding a Population Having the Better Distribution:\\[2pt]
Theory and Sequential Search\par}
\vspace{10pt}

\noindent{\large Michael N. Katehakis}\par
\noindent{\footnotesize Department of Management Science and Information Systems, Rutgers University, \texttt{mnk@rutgers.edu}}\par
\vspace{4pt}
\noindent{\large Sheldon M. Ross}\par
\noindent{\footnotesize Department of Industrial and Systems Engineering, University of Southern California, \texttt{smross@usc.edu}}\par
\vspace{4pt}
\noindent{\large Tianchi Zhao}\par
\noindent{\footnotesize Department of Industrial and Systems Engineering, University of Southern California, \texttt{tianchiz@usc.edu}}\par
\vspace{6pt}
\noindent{\footnotesize December 21, 2026}\par
\vspace{8pt}

\noindent\rule{\textwidth}{0.6pt}\par
\vspace{6pt}
{\small\setstretch{1.15}%
\noindent\textbf{Abstract.} There are infinitely many populations, each either \emph{good} with known
observation density $f$ or \emph{bad} with known density $g$. An unsampled
population is good with prior probability $\al$; sampled populations carry
posterior probabilities updated by Bayes' rule. In the first problem, sampling
continues until some posterior reaches a target threshold $\de$, minimizing the
expected sample count. By introducing a discount factor and utilizing Gittins-index theory we show it
is always optimal to sample a population currently most likely to be good,
extending a result of Chandrasekaran and Karp from Bernoulli to arbitrary
densities. In the second problem, each sample costs $1$ and one may stop and
accept a population, earning reward $R$ if good. Without restricting policies
from revisiting discarded populations, we prove that, from a fresh start, an
optimal policy never returns: it discards below $\al$, samples on $[\al, p^*)$,
and accepts at or above $p^*$.
We give a necessary and sufficient condition for $p^* = \al$ and closed-form
bounds on $p^*$, construct monotone lower and upper dynamic-programming
sequences converging to the value function and $p^*$ without discounting, and
apply the results to wide-area surveillance, target detection, and airframe
inspection.\par
\vspace{5pt}%
\noindent\textbf{Key words:} search and surveillance; sequential target detection; multi-armed
bandits; Gittins index; optimal stopping\par
\vspace{3pt}%
\noindent\textbf{Subject classifications:} Military: search/surveillance; Dynamic programming/optimal
control: Markov; Statistics: Bayesian\par}
\vspace{4pt}
\noindent\rule{\textwidth}{0.6pt}\par
\vspace{10pt}

\section{Introduction}

Many problems in wide-area surveillance, threat detection, and defensive
screening require an operator or sensor to search across a large collection of
candidate locations or items using noisy, costly looks. An electronically
steered phased-array radar scanning resolution cells under ``alert--confirm''
beam scheduling \citep{ms62}, an autonomous reconnaissance platform conducting
two-stage search and interdiction under false alarms and missed detections
\citep{stone75,krr12,akl16}, a border or port facility screening containers for
contraband, and an inspection crew scanning military airframe structures for
critical fatigue cracks \citep{mil1823a} all face the same sequential decision
at each step: take another look at the candidate currently under examination,
commit to declaring it, or set it aside to examine a fresh candidate, while
deciding whether a partially promising candidate passed over earlier ever merits
a return look.

We formulate and solve this decision problem in its canonical form as sequential
sampling across an infinite pool of independent populations, each having one of
two known observation distributions: a \emph{good} population, such as an
occupied target cell or threat-bearing item, has density $f$, and a \emph{bad}
population has density $g$. Each unsampled population is good independently with
prior probability $\al \in (0, 1)$, and successive observations drawn from any
population are conditionally independent and identically distributed with
density $f$ or $g$ according to its unknown type, updating its posterior
probability of being good via Bayes' rule, as formalized in Section
\ref{sec:model}. Throughout, $f$ and $g$ are densities with respect to a common
dominating measure $\mu$ on the observation space, for example Lebesgue measure
in the continuous case and counting measure in the discrete case. We write
$f \neq g$, and call $f$ and $g$ distinct, when $f$ and $g$ differ on a set of
positive $\mu$-measure.

In Problem~1, studied in Section \ref{sec:optimal}, at each stage one
either takes another sample from a population sampled before or starts a fresh
one, continuing until some population's posterior probability of being good,
given its samples so far, is at least a specified level $\de \in (0,1)$. The
objective is to reach that point in the fewest samples, in expectation, i.e., to
find, in minimal expected time, a population that is good with probability at
least $\de$. The threshold $\de$ is the minimum posterior probability required
before committing: larger $\de$ demands higher posterior confidence and can
require a longer search.

We show that the optimal strategy is the greedy rule: always sample the
population currently most likely to be good (Corollary \ref{cor:greedy}). For
Bernoulli $f$ and $g$ this was proved by \citet{ck} using results from Markov
game theory, an intuitive result but, perhaps surprisingly, not
straightforward to establish; we extend it to arbitrary densities, by a
different method. We introduce a discount factor, place the problem within the
framework of halting, or absorbing, bandit problems \citep{ckr}, and use
Gittins-index theory \citep{gittins,gw}: the optimal policy at every discount factor is to sample the
population of largest current probability of being good, and letting the
discount factor tend to $1$ recovers the undiscounted result. The monotonicity
of the index in the state, on which our proof is based, is obtained from the
restart formulation of \citet{kv}, avoiding any comparison of stopping rules
across states.

In Problem~2, studied in Section \ref{sec:reward}, each sample costs
$1$, one may stop at any time and accept a population, and a reward $R$ is earned
if the accepted population is good. When revisiting previously sampled
populations is permitted, the natural state records the posterior probabilities
of all populations sampled so far, and retaining a partially promising
population as a fallback can strictly raise value at multi-candidate states, so
related quickest-search models have imposed a no-return restriction by
assumption. A central finding here is that no such restriction is needed: we
prove that, among \emph{all} policies, an optimal policy from a fresh start
never returns to a discarded population and follows a simple two-threshold rule
in the active posterior alone, discarding below $\al$, sampling on
$[\al, p^*)$, and accepting at or above $p^*$. We establish this in two steps.
We first solve the problem within the class of policies that never return to a
discarded population, always drawing a fresh population rather than going back
to one set aside earlier, for which the state collapses to the single current
posterior probability. We then prove in Theorem \ref{thm:nr} that this
restriction is without loss: an explicit additive upper bound on the value of
the unrestricted multi-population problem is attained by the two-threshold
policy at the initial state, and wherever at most one population lies strictly
above $\al$.

Because we prove that never returning to a discarded population is optimal
among all policies from the fresh start of Problem~2 (Theorem \ref{thm:nr} and
Corollary \ref{cor:nr}), the optimal search reduces to a two-boundary sequential
test in the log-likelihood ratio, so its closest relatives are the sequential
probability ratio test of \citet{wald}, the sequential design of experiments of
\citet{chernoff}, and the Bayesian sequential testing theory of \citet{shiryaev}.
The option to stop and accept a population connects Problem 2 to optimal
search-and-stop \citep{ross69}, while the option to discard the current
population and draw a fresh one at known cost relates it to the Pandora's-box
model of \citet{weitzman} and to bandit problems with infinitely many arms.

\citet{mr} treat this infinitely-armed setting directly, studying two problems
that between them prefigure both of ours. In the first, the arms are fixed and
their distributions unknown; sampling the current leader while forcing occasional
exploration makes the running average converge almost surely to the best arm's
mean. This is an ancestor of the frequentist multi-armed bandit literature, in which
no prior is available, exploration must be forced, and optimality is asymptotic.
As prominent alternative methods for sequential allocation across populations
with unknown distributions, \citet{kr} construct an upper-confidence index
policy for normal arms that attains the optimal logarithmic regret rate, and
\citet{bk96} develop general adaptive Kullback--Leibler
divergence indices for multiparameter and nonparametric families, establishing
the sharp asymptotic regret lower bound and index rules that achieve it. The
contrast with the present problem is instructive: under those prior-free
methods, each population's distribution must be learned from its own samples, so
every suboptimal population is still probed of order $\log t$ times, whereas
here $f$, $g$, and the prior $\al$ are given, the posterior probability of being
good is a one-dimensional sufficient statistic, and the greedy rule of Corollary
\ref{cor:greedy} is exactly optimal for the stated expected-hitting-time
objective, rather than only asymptotically.

Their second problem is nearer our Problem 2. There each observation is either
drawn afresh from a known reservoir $Q$ or repeats the current maximum, and the
optimal rule is again a threshold: accept the current maximum once it exceeds a
level that solves a fixed-point equation in an expected positive part, exactly
the form of \eqref{eq:c1}--\eqref{eq:c2}, with the same horizon-monotone
thresholds as our $p^*_n$. The mechanism differs, however: there $Q$ is known and
repeating an observation returns the same number, so nothing is learned by
repetition, whereas here each further sample refines a posterior, and it is that
posterior that is the state.

\citet{bcz} consider a sequence of choices from infinitely many Bernoulli arms
whose parameters are drawn from a reservoir distribution, under a long-run
failure-rate criterion. The objectives there are asymptotic, measuring failure rate or
regret as the horizon grows, rather than the exact expected sampling time of
Problem~1 or the exact expected net return of Problem~2, so what our setting
shares with that strand is its structure rather than its results: infinitely
many exchangeable populations, with a fresh one always available at a known
prior probability.

Closest to the never-return property established in Section \ref{sec:reward} is
the work of \citet{hpr}, whose policies for the infinite-armed Bernoulli bandit are optimal
for the almost sure average reward and never return to a discarded arm, a run of
failures being the signal to move on. That memoryless policies of this shape can
be optimal in a neighboring model is a useful precedent for Theorem
\ref{thm:nr}; the criterion there is not ours, and neither result implies the
other.

In a one-sequence-at-a-time quickest-search formulation that minimizes
false-identification probability plus a constant per-sample cost, affinely
equivalent to Problem~2 with $R$ equal to the reciprocal per-sample cost, for
densities sharing a common support, \citet{lpxg} restrict policies so that an
abandoned sequence may never be revisited and show that the optimal rule within
that never-return class is a cumulative-sum (CUSUM) procedure that switches to
a fresh sequence whenever the current posterior probability falls below $\al$.
Here no such no-switch-back restriction or common-support condition is imposed:
never returning is proved to be optimal among all policies from a fresh start
and whenever at most one population stands strictly above $\al$, rather than
assumed as part of the model.

\paragraph{Contributions.} The main optimality results for both problems hold
for any distinct densities $f$ and $g$, without support or continuity
restrictions. Our central conceptual contribution concerns Problem~2: without
imposing the no-switch-back restriction or common-support condition assumed in
prior quickest-search work, we introduce an additive superharmonic functional
across retained populations (Lemma \ref{lem:super}) to prove that never
returning to a discarded population is optimal among \emph{all} policies from
the fresh start and at every state with at most one candidate strictly above
$\al$, collapsing the unrestricted multi-population problem to a scalar
two-threshold rule (Theorems \ref{thm:threshold} and \ref{thm:nr} and Corollary
\ref{cor:nr}). Analytic counterexamples in Section \ref{sec:nrnum} establish
that this at-most-one-candidate boundary is sharp. Three developments support
this core result. First, for Problem~1, we extend optimality of the greedy rule
from the Bernoulli model of \citet{ck} to arbitrary distinct densities via a
restart-equation proof of Gittins-index monotonicity (Theorem \ref{thm:index}
and Corollary \ref{cor:greedy}). Second, for Problem~2, we characterize
immediate acceptance by a single inequality, establish closed-form bounds and
reward monotonicity for $p^*$ (Corollary \ref{cor:pstar} and Remark
\ref{rem:Rmono}), and construct undiscounted monotone lower and upper
dynamic-programming sequences converging to both $V$ and $p^*$ after \citet{kd},
paired with exact rational, interval-certified continuum grid, and regenerative
simulation methods (Proposition \ref{prop:upper} and Sections \ref{sec:sim},
\ref{sec:lp}, and \ref{sec:numerics}). Third, Section \ref{sec:managerial}
translates these structural and computational results into operational
guidelines for wide-area radar surveillance, port and border threat screening,
and military airframe inspection.

\section{Model, Bayes Dynamics, and Preliminary Results}
\label{sec:model}

Consider a countably infinite collection of populations $i = 1, 2, \ldots$, each
having an unknown binary type $\theta_i \in \{0, 1\}$: population $i$ is
\emph{good} ($\theta_i = 1$), with observation density $f$, or \emph{bad}
($\theta_i = 0$), with observation density $g$. Each population not previously
sampled is good with the same prior probability $\al$. We allow the decision
process to begin at a moment when $k \geq 0$ populations $1, \ldots, k$, with
$k < \infty$, have previously been sampled and carry current posterior
probabilities $\al_1, \ldots, \al_k$ of being good given their past
observations, while every unsampled population $i > k$ sits at $\al$;
equivalently, $\al_1, \ldots, \al_k$ may represent heterogeneous initial priors
on $k$ distinguished populations, and when $k = 0$ all populations begin at
$\al$. Population types $(\theta_i)_{i \geq 1}$ are mutually independent;
conditional on $\theta_i$, successive observations drawn from population $i$ are
independent and identically distributed with density $f$ if $\theta_i = 1$ and
density $g$ if $\theta_i = 0$, independently of all observations drawn from
other populations.

\paragraph{Notation.} We use the notation $U \gst V$ to mean that $U$ is
stochastically larger than $V$; that is, $\PR(U > x) \geq \PR(V > x)$ for all
$x$. We write ``nondecreasing'' and ``nonincreasing'' for weak monotonicity
and reserve ``strictly increasing'' and ``strictly decreasing'' for strict
conclusions; in particular, to say that $U_p$ is \emph{stochastically
nondecreasing} in $p$ is to say that $U_{p_1} \lst U_{p_2}$ whenever
$p_1 \leq p_2$. We write
$x^+ = \max\{x, 0\}$, $\mathbf 1\{\cdot\}$ for the indicator function,
$\logit p = \log(p/(1-p))$ for the log-odds on $(0, 1)$, extended by
$\logit 0 = -\infty$ and $\logit 1 = +\infty$, and
$\varsigma(\ell) = 1/(1 + e^{-\ell})$ for its inverse on $[-\infty, +\infty]$,
with $\varsigma(-\infty) = 0$ and $\varsigma(+\infty) = 1$. With $\mu$ denoting the common dominating measure of $f$ and $g$ introduced in
Section~1, so that $f \neq g$ means difference on a set of positive
$\mu$-measure, we read $f(y)/g(y) = +\infty$ where $g(y) = 0 < f(y)$, taking
$\log 0 = -\infty$,
$\log(+\infty) = +\infty$, and $0 \log 0 = 0$. Finally,
$D_{\mathrm{KL}}(f \parallel g) = \int f \log(f/g)\, d\mu$, equal to $+\infty$
when $\int_{\{g=0\}} f\, d\mu > 0$, denotes the Kullback--Leibler divergence of
$f$ from $g$, and $d_{\mathrm{TV}}(f, g) = \frac{1}{2} \int |f - g|\, d\mu$
denotes the total variation distance between $f$ and $g$.

We impose the following standing assumption throughout the paper.
\begin{assumption}
\label{as:standing}
$(i)$ $0 < \al < 1$; $(ii)$ $f \neq g$.
\end{assumption}

Nothing beyond $f \neq g$ is required of $f$ and $g$; in particular, they need
not have the same support: for instance, $\mathrm{Bern}(0.7)$ versus
$\mathrm{Bern}(1)$ is covered on the same footing as $\mathrm{Bern}(0.7)$ versus
$\mathrm{Bern}(0.3)$, so a single observation on $\{g = 0 < f\}$ or
$\{f = 0 < g\}$ may settle a population's type at posterior $1$ or $0$.
Condition $(i)$ rules out fresh populations whose type is already certain before
any sampling takes place, and condition $(ii)$ rules out uninformative sampling:
if $f = g$ $\mu$-almost everywhere, then posterior probabilities remain
unchanged with probability $1$ at every draw, with $Y_p = p$ in \eqref{eq:update}
below, so in Problem 1 no policy reaches a target $\de$ above the initial
posteriors, while in Problem 2 sampling only incurs cost $1$ and immediate
acceptance is trivially optimal.

\paragraph{Bayes updating and multi-population dynamics.} Suppose we sample a
population whose current state is $p \in [0, 1]$; that is, $p$ is the current
probability that the population is good given all observations drawn from it so
far, with $p = \al$ if it has not yet been sampled. At the boundary priors the
type is already certain, so $Y_0 = 0$ and $Y_1 = 1$. For $0 < p < 1$, treating
$p$ as the prior probability for this draw and letting $\xi_p$ denote the newly
observed value, Bayes' rule updates the population's state to the new posterior
probability
\begin{equation}
Y_p \;=\; \PR(\mbox{good} \mid p, \xi_p)
      \;=\; \frac{p f(\xi_p)}{p f(\xi_p) + (1-p) g(\xi_p)}
      \;=\; \frac{ \frac{f(\xi_p)}{g(\xi_p)} }
                 { \frac{f(\xi_p)}{g(\xi_p)} + \frac{1-p}{p} }
      \quad (0 < p < 1) .
\label{eq:update}
\end{equation}
Here the first ratio defines $Y_p$ whenever $p f(\xi_p) + (1-p) g(\xi_p) > 0$:
it gives $Y_p = 1$ when $g(\xi_p) = 0 < f(\xi_p)$ and $Y_p = 0$ when
$f(\xi_p) = 0 < g(\xi_p)$, and agrees with the second ratio whenever
$g(\xi_p) > 0$. The remaining event $\{f(\xi_p) = g(\xi_p) = 0\}$ has
probability zero under the predictive density below, where we set $Y_p = p$.
Thus, with probability $1$, $Y_p$ depends on $\xi_p$ only through the
likelihood ratio $f(\xi_p)/g(\xi_p) \in [0, +\infty]$, and is nondecreasing in
both $f(\xi_p)/g(\xi_p)$ and $p$ by Lemma \ref{lem:stinc}.

The observation $\xi_p$ is drawn from the population's own density, which is
$f$ with probability $p$ and $g$ with probability $1-p$; unconditionally, it has
the \emph{predictive} density
$$ h_p \;=\; p f + (1-p) g \qquad (p \in [0, 1]) , $$
with $h_1 = f$ and $h_0 = g$ at the endpoints. All expectations and
probabilities involving $\xi_p$ or $Y_p$ are taken under this predictive law. In
particular the posterior is a martingale:
$$ \E[Y_p] \;=\; \int \frac{p f}{h_p}\, h_p\, d\mu
   \;=\; p \int f\, d\mu \;=\; p , $$
the integrand being read as $0$ where $h_p = 0$.

To record the joint evolution of all populations under adaptive sampling, recall
that $\theta_i \in \{0, 1\}$ indicates whether population $i$ is good, with
$\theta_i = 1$ and density $h_1 = f$, or bad, with $\theta_i = 0$ and density
$h_0 = g$. Write $H_0$ for any pre-time-$0$ observation history on populations
$1, \ldots, k$, summarized by $(\al_1, \ldots, \al_k)$ and trivial when
$k = 0$, and for $t \geq 1$ let $H_t = (H_0, I_1, Z_1, \ldots, I_t, Z_t)$
denote the observed history after $t$ stages, where $I_r$ is the population
sampled at stage $r$ and $Z_r$ is the value observed. Throughout both
optimization problems below, an admissible \emph{nonanticipating} policy $\pi$
is any history-dependent, possibly randomized rule whose decision at each stage
$r \geq 1$, whether to stop, including which population to accept in Problem~2,
or which population $I_r \geq 1$ to sample next, is a measurable function of the
observed history $H_{r-1}$ and optional
auxiliary randomization independent of all population types and observations;
conditioning on any auxiliary randomization reduces $\pi$ to a mixture of
deterministic functions of the observed history, leaving optimal expected costs
and returns unchanged. Because $f$, $g$, and $\al$ are known, with no unknown
parameter shared across populations, and both the types and conditional sample
draws are mutually independent across populations, under any admissible policy,
for any stage $t \geq 1$ and any finite $N \geq \max\{k, i_1, \ldots, i_t\}$,
the conditional joint likelihood of $(\theta_1, \ldots, \theta_N)$ and
$(I_1, Z_1, \ldots, I_t, Z_t)$ given $H_0$ at
$\eta_t = (i_1, z_1, \ldots, i_t, z_t)$ factorizes across populations as
$$ \Bigl( \prod_{r=1}^t \PR(I_r = i_r \mid H_0,\, \eta_{r-1}) \Bigr)
   \prod_{i=1}^N \Bigl[\, \PR(\theta_i \mid H_0)\,
   \prod_{r \leq t \,:\, i_r = i} h_{\theta_i}(z_r) \,\Bigr] . $$
Here $\eta_{r-1} = (i_1, z_1, \ldots, i_{r-1}, z_{r-1})$, the event
$\{I_r = i_r\}$ for $i_r \geq 1$ denotes continuing at stage $r$ by sampling
population $i_r$, and $\PR(\theta_i = 1 \mid H_0)$ equals $\al_i$ for
$i \leq k$ and $\al$ for $i > k$. Conditioning on $H_t = (H_0, \eta_t)$ cancels the policy prefactor and
leaves a product over $i = 1, \ldots, N$. Three structural properties follow for both optimization
problems below. First, conditional on $H_t$, including at time $0$ after any
adaptive prior sampling of populations $1, \ldots, k$, the types
$(\theta_i)_{i \geq 1}$ remain mutually independent $\mathrm{Bern}(P_{i,t})$
variables, and population $i$'s posterior $P_{i,t} = \PR(\theta_i = 1 \mid H_t)$
depends only on its own observations. Second, when population $j \neq i$ is
sampled at stage $t+1$, the $i$th factor is unchanged, so $P_{i,t+1} = P_{i,t}$:
every population not selected at that stage remains frozen, whether or not it
has been sampled previously. Third, although repeated draws
from a single population are marginally exchangeable rather than independent,
passing to the posterior state $p \in [0, 1]$ restores the Markov property:
conditional on $H_t$ and $I_{t+1} = i$ with $P_{i,t} = p$, $Z_{t+1}$ has
predictive density $h_p$ depending on $H_t$ only through $p$, so $P_{i,t+1}$
transitions according to $Y_p$ in \eqref{eq:update} independently of all other
populations. Equivalently, viewed in each population's own sample count, as if
reading from independent pre-drawn sample sequences for each population, the
posterior state processes of distinct populations are mutually independent
time-homogeneous Markov chains on $[0, 1]$.

We conclude this section with two monotonicity lemmas for the likelihood ratio
and the Bayes update \eqref{eq:update} that underlie our analysis of both
problems. The first says that the likelihood ratio is stochastically larger when
the data come from $f$ than when they come from $g$.

\begin{lemma}
\label{lem:lr}
Let $X$ have density $f$ and $Z$ have density $g$. Then
$$\frac{f(X)}{g(X)} \;\gst\; \frac{f(Z)}{g(Z)} .$$
\end{lemma}

\begin{proof}{Proof}
Recall that $f(y)/g(y) = +\infty$ where $g(y) = 0 < f(y)$. For
$E_f = \{y : f(y) = 0\}$, integrating the density $f$ of $X$ over $E_f$ gives
$\PR(X \in E_f) = \int_{E_f} f(y)\, \mu(dy) = 0$, since the integrand vanishes
on $E_f$; thus $f(X) > 0$ with probability $1$, and by the same argument applied
to $E_g = \{y : g(y) = 0\}$, $g(Z) > 0$ with probability $1$; in particular,
neither $X$ nor $Z$ ever falls where $f(y) = g(y) = 0$. Because $f(X) > 0$ and $g(X) \geq 0$,
we have $f(X)/g(X) \in (0, +\infty]$ with probability $1$, which for $x \leq 0$
gives $\PR(f(X)/g(X) > x) = 1 \geq \PR(f(Z)/g(Z) > x)$. For $x > 0$, write
$A_x = \{y : f(y) > x\, g(y)\}$. Where $g(y) > 0$, $f(y)/g(y) > x$ is
$f(y) > x\, g(y)$, and where $g(y) = 0 < f(y)$ both $f(y)/g(y) = +\infty > x$
and $f(y) > 0 = x\, g(y)$ hold; since $f(X) > 0$ and $g(Z) > 0$ with probability
$1$, the events $\{f(X)/g(X) > x\}$ and $\{f(Z)/g(Z) > x\}$ coincide almost
surely with $\{X \in A_x\}$ and $\{Z \in A_x\}$, so that
\begin{align*}
\PR\Big( \frac{f(X)}{g(X)} > x \Big) &= \int_{A_x} f(y)\, \mu(dy) , \\
\PR\Big( \frac{f(Z)}{g(Z)} > x \Big) &= \int_{A_x} g(y)\, \mu(dy) .
\end{align*}
If $x \geq 1$, then, since $f(y) > x\, g(y)$ for every $y \in A_x$,
$$ \int_{A_x} f(y)\, \mu(dy) \;\geq\; x \int_{A_x} g(y)\, \mu(dy)
   \;\geq\; \int_{A_x} g(y)\, \mu(dy) . $$
If $0 < x < 1$, work instead with the complementary set
$A_x^c = \{y : f(y) \leq x\, g(y)\}$:
$$ \PR\Big( \frac{f(X)}{g(X)} \leq x \Big)
   \;=\; \int_{A_x^c} f(y)\, \mu(dy) \;\leq\; x \int_{A_x^c} g(y)\, \mu(dy)
   \;\leq\; \int_{A_x^c} g(y)\, \mu(dy)
   \;=\; \PR\Big( \frac{f(Z)}{g(Z)} \leq x \Big) , $$
and subtracting both sides from $1$ gives
$\PR(f(X)/g(X) > x) \geq \PR(f(Z)/g(Z) > x)$. Hence this inequality holds for
every $x$, which is the stochastic order asserted. \Halmos
\end{proof}

\begin{remark}
\label{rem:convention}
In the language of hypothesis testing, consider testing the null hypothesis
$H_0 : g$ against the alternative $H_1 : f$, from a single observation. The
likelihood-ratio test that rejects $H_0$ when $f/g > x$ has size, or Type~I
error probability, $s_x := \PR(f(Z)/g(Z) > x)$ and power $\PR(f(X)/g(X) > x)$,
so the inequality $\PR(f(X)/g(X) > x) \geq s_x$ of Lemma \ref{lem:lr} simply
says that its power is at least its size, meaning that the test is unbiased. For $x \geq 0$,
this also follows from the Neyman--Pearson lemma \citep{np}: that test
maximizes power among all tests of size at most $s_x$, so its power
$\PR(f(X)/g(X) > x)$ is at least the power $s_x$ of the trivial randomized test
that ignores the observation and rejects $H_0$ with fixed probability $s_x$.

When $f = 0$ $\mu$-almost everywhere on $\{g = 0\}$, the ratio $f(X)/g(X)$
dominates $f(Z)/g(Z)$ in likelihood-ratio order; Appendix \ref{ec:lrorder} records this statistical context, which is not used
below.
\end{remark}

\begin{lemma}
\label{lem:stinc}
Let $\xi_p$ be the observed value when we sample from a population that is good
with probability $p \in [0, 1]$, and let $Y_p$ be the Bayes update
\eqref{eq:update}. Then $f(\xi_p)/g(\xi_p)$ is stochastically nondecreasing in
$p$, and so is $Y_p$.
\end{lemma}

\begin{proof}{Proof}
Let $X$ have density $f$ and $Z$ have density $g$, and abbreviate
\begin{align*}
G_f(x) &= \PR\Big( \frac{f(X)}{g(X)} > x \Big), \\
G_g(x) &= \PR\Big( \frac{f(Z)}{g(Z)} > x \Big) .
\end{align*}
The population sampled is good with probability $p$, in which case $\xi_p$ has
the distribution of $X$, and bad with probability $1-p$, in which case it has
the distribution of $Z$. Because neither $X$ nor $Z$ ever falls where
$f(y) = g(y) = 0$, as shown in the proof of Lemma \ref{lem:lr},
$\PR(f(\xi_p) = g(\xi_p) = 0) = 0$ for every $p \in [0, 1]$, so
$L_p := f(\xi_p)/g(\xi_p) \in [0, \infty]$ is well defined with probability $1$.
Conditioning on the population's type gives, for every $x \in \mathbb{R}$,
$$ \PR( L_p > x )
   \;=\; p\, G_f(x) + (1-p)\, G_g(x)
   \;=\; G_g(x) + p\, \big[ G_f(x) - G_g(x) \big] . $$
Fix $0 \leq p_1 \leq p_2 \leq 1$. Since $G_f(x) - G_g(x) \geq 0$ for every $x$
by Lemma \ref{lem:lr},
$$ \PR(L_{p_2} > x) - \PR(L_{p_1} > x)
   \;=\; (p_2 - p_1)\, \big[ G_f(x) - G_g(x) \big] \;\geq\; 0 $$
for every $x$, so $L_{p_1} \lst L_{p_2}$, proving the first assertion.

For the second assertion, keep $0 \leq p_1 \leq p_2 \leq 1$. Because
$0 \leq Y_p \leq 1$ for every $p \in [0, 1]$, with $Y_0 = 0$ and $Y_1 = 1$ by
\eqref{eq:update}, the relation $Y_{p_1} \lst Y_{p_2}$ holds immediately when
$p_1 = 0$ or $p_2 = 1$, and for all $p_1, p_2$ both $\PR(Y_{p_1} > y)$ and
$\PR(Y_{p_2} > y)$ equal $1$ when $y < 0$ and $0$ when $y \geq 1$. Suppose
therefore that $0 < p_1 \leq p_2 < 1$ and $0 \leq y < 1$, and put
$c(p, y) = [(1-p)/p] \cdot [y/(1-y)] \in [0, \infty)$ for $0 < p < 1$. Outside
the zero-probability event $\{f(\xi_p) = g(\xi_p) = 0\}$, \eqref{eq:update}
gives $Y_p > y$ if and only if $L_p > c(p, y)$ in each of the three remaining
cases: when $f(\xi_p), g(\xi_p) > 0$, by rewriting
$p f(\xi_p)/[p f(\xi_p) + (1-p) g(\xi_p)] > y$ as
$p(1-y) f(\xi_p) > (1-p) y g(\xi_p)$; when $g(\xi_p) = 0 < f(\xi_p)$, where
both $Y_p = 1 > y$ and $L_p = +\infty > c(p, y)$ hold; and when
$f(\xi_p) = 0 < g(\xi_p)$, where both $Y_p = 0 > y$ and $L_p = 0 > c(p, y)$
fail. Because $(1-p)/p = 1/p - 1$ decreases in $p$ and $y/(1-y) \geq 0$, we
have $c(p_1, y) \geq c(p_2, y) \geq 0$, and $L_{p_1} \lst L_{p_2}$ yields
$$ \PR(Y_{p_1} > y) \;=\; \PR\big(L_{p_1} > c(p_1, y)\big)
   \;\leq\; \PR\big(L_{p_2} > c(p_1, y)\big)
   \;\leq\; \PR\big(L_{p_2} > c(p_2, y)\big) \;=\; \PR(Y_{p_2} > y) . $$
Hence $Y_{p_1} \lst Y_{p_2}$. \Halmos
\end{proof}

\section{Problem 1: Minimizing the Expected Number of Samples}
\label{sec:optimal}

In Problem 1 we wish to find, in the smallest expected number of samples, a
population whose posterior probability of being good is at least a prescribed
confidence threshold $\de$. Throughout this section we assume $\al < \de < 1$
and, if $k \geq 1$ populations have been sampled beforehand,
$\max_{i \leq k} \al_i < \de$; when $k = 0$, the second condition is void.
Requiring $\al < \de$ and $\max_{i \leq k} \al_i < \de$ rules out the degenerate
cases in which the search ends at time zero because a fresh or previously
sampled population already qualifies.

Neither $\al < \de < 1$ nor $\al > 0$ is
used in the proof of Corollary \ref{cor:greedy}, which is valid whether or not
the expected sampling time is finite; together with Assumption
\ref{as:standing}, they ensure by Remark \ref{rem:finite} that this expected
time is finite, $\al > 0$ bounding below the probability that the sampled
population is good and $\de < 1$ keeping the block length $n_0$ of that remark
finite.

We cast this problem as a halting bandit problem \citep{ckr}, so
that Gittins-index theory applies. Regard each population as a bandit whose
state is its current posterior probability $p \in [0, 1]$ of being good.
Sampling a population in state $p < \de$ costs $1$ and updates its state via the
Bayes transition $Y_p$ of \eqref{eq:update}; a population in state $p \geq \de$
is absorbing and cost-free, halting the search once reached, so no sample is
taken there and its state remains $p$; absorbing states are handled separately
wherever they arise, and never through $Y_p$. By the multi-population
factorization of Section \ref{sec:model}, passive arms remain frozen at zero
cost and active arms evolve as independent Markov processes on $[0, 1]$ with
bounded rewards $-C_j \in \{-1, 0\}$.

Modifying the problem to include a discount factor $\bet \in (0, 1)$ thus places
it within the framework in which it is optimal to sample a population whose
state has the smallest Gittins index; the general state space $[0, 1]$ and
countably infinite pool of populations are addressed in Remark
\ref{rem:continuum} and the truncation preceding Corollary \ref{cor:greedy}.
Writing $\nu(p)$ for the Gittins index of a population in state $p$, and letting
$C_j$ denote the undiscounted cost incurred in period $j$, it is well known
(see, for instance, \citealt{gw}) that
\begin{equation}
\nu(p) \;=\; \inf_{\tau \geq 1} \,
   \frac{ \E[\, C_1 + \bet C_2 + \cdots + \bet^{\tau-1} C_{\tau} \,] }
        { \E[\, 1 + \bet + \cdots + \bet^{\tau-1} \,] },
\label{eq:index}
\end{equation}
where the infimum is over all stopping times $\tau \geq 1$ of that
population's own observation history; that is, for each $j \geq 1$, the event
$\{\tau = j\}$ is determined by the first $j$ observations drawn from that
population. The index $\nu(p)$ is thus the smallest expected
discounted cost, per unit of expected discounted time, that can be achieved by
sampling that population up to a stopping time. At $p \geq \de$ one has
$C_j \equiv 0$, so $\nu(p) = 0$ by taking $\tau = 1$; at $p < \de$ the first
sample incurs $C_1 = 1$, later costs satisfy $C_j \geq 0$, and the denominator
is at most $1/(1-\bet)$, giving $\nu(p) \geq 1 - \bet > 0$. An optimal bandit
policy therefore holds a qualifying arm forever once one is reached, incurring
cost $1$ at each sample prior to reaching $\de$ and $0$ thereafter; its total
$\bet$-discounted cost is thus $\sum_{j=1}^T \bet^{j-1}$, which increases to
the sample count $T$ as $\bet \uparrow 1$, where $T$ is the number of samples taken
until some posterior reaches $\de$, while any policy that continues sampling
other arms after one reaches $\de$ incurs at least as much cost. Since costs are to be
minimized, the index rule samples a population of smallest index, which is the
usual largest-index rule applied to the rewards $-C_j$. Because Gittins-index
optimality is a property of \emph{discounted} bandits, we show that $\nu$ is
nonincreasing for every $\bet \in (0, 1)$, identifying the index policy with a
single $\bet$-free greedy rule, and then let $\bet \uparrow 1$ (Corollary
\ref{cor:greedy}).

Rather than work with \eqref{eq:index} directly, we use the restart formulation
of \citet{kv}. Let $C(p) = \mathbf 1\{p < \de\}$ denote the one-step cost at
state $p \in [0, 1]$, so $C(p) = 1$ below $\de$ and $C(p) = 0$ at absorbing
states $p \geq \de$. Fix a reference state $a \in [0, 1]$ and consider the
single-arm \emph{restart-in-$a$ Markov decision process}: at each period in
current state $p$, one either \emph{continues} from $p$, incurring $C(p)$ and
transitioning to $Y_p$ if $p < \de$ or remaining at $p$ if $p \geq \de$, or
\emph{restarts} in $a$, acting instantaneously as if the arm were in state $a$,
incurring $C(a)$ in the current period, and transitioning from $a$. Its optimal
total $\bet$-discounted cost function $w_a : [0, 1] \to \mathbb{R}_+$ is the
unique bounded fixed point of the $\bet$-contraction operator $\Gamma_a$ of
\citet{kv}, written here in cost form,
\begin{equation}
(\Gamma_a w)(p) \;=\; \min\big\{\, C(p) + \bet\, \E[w(Y_p)], \;\;
                              C(a) + \bet\, \E[w(Y_a)] \,\big\},
\label{eq:restart}
\end{equation}
where at any absorbing state $q \geq \de$ no sample is taken, so
$C(q) + \bet\, \E[w(Y_q)]$ is read as $\bet\, w(q)$ for both $q = p$ in the
continue branch and $q = a$ in the restart branch; only below $\de$ does
the Bayes update enter. The optimal value $w_a(a)$ from the restart state $a$
itself is the \emph{restart index} of state $a$, and \citet{kv} showed that it
is related to the Gittins index \eqref{eq:index} by
\begin{equation}
\nu(a) \;=\; (1-\bet)\, w_a(a) .
\label{eq:kv}
\end{equation}
Equivalently, $w_a(a) = \sum_{j=1}^{\infty} \bet^{j-1} \nu(a) = \nu(a)/(1-\bet)$,
so $\nu(a)$ is the constant per-period cost equivalent to the optimal
discounted cost $w_a(a)$ of the restart-in-$a$ problem; Remark
\ref{rem:continuum} and Appendix \ref{ec:restart}
record a self-contained verification of \eqref{eq:kv} from \eqref{eq:index} on
our general state space $[0, 1]$. Because $1 - \bet > 0$,
minimizing the Gittins index $\nu(a)$ is equivalent to minimizing the restart
index $w_a(a)$.

\subsection{Monotonicity of the index}

To show that $\nu$ is nonincreasing via \eqref{eq:restart} and \eqref{eq:kv},
let
$$ \mathcal H \;=\; \Big\{ w : 0 \leq w(p) \leq \frac{1}{1-\bet} \mbox{ for all } p,\;
   w \mbox{ is nonincreasing, and } w(p) = 0 \mbox{ for } p \geq \de \Big\} , $$
the class of bounded, nonnegative, nonincreasing functions on $[0,1]$ that vanish
on $[\de, 1]$; the bound $1/(1-\bet)$ is the discounted cost of sampling
forever.

\begin{theorem}
\label{thm:index}
$\nu(p)$ is a nonincreasing function of $p$, for any discount factor $\bet$.
\end{theorem}

\begin{proof}{Proof}
\emph{Step 1 (state monotonicity).} We claim that $\Gamma_a$ maps $\mathcal H$ into
itself. Let $w \in \mathcal H$.

\emph{Bounds.} For $p < \de$ the continue branch satisfies
$$ 0 \;\leq\; C(p) + \bet\, \E[w(Y_p)] \;\leq\; 1 + \frac{\bet}{1-\bet}
   \;=\; \frac{1}{1-\bet} , $$
and the restart branch satisfies the same bounds, being $1 + \bet\,\E[w(Y_a)]$
if $a < \de$ and $\bet w(a) = 0$ if $a \geq \de$; so their pointwise minimum
$\Gamma_a w$ lies in $[0, 1/(1-\bet)]$.

\emph{Vanishing above $\de$.} For $p \geq \de$ the arm is absorbing with
$C(p) = 0$ and $w$ vanishes there, so the continue branch is $\bet w(p) = 0$
while the restart branch is nonnegative, and hence $(\Gamma_a w)(p) = 0$.

\emph{Monotonicity below $\de$.} If $p_1 \leq p_2 < \de$, then
$Y_{p_1} \lst Y_{p_2}$ by Lemma \ref{lem:stinc}, and since $w$ is nonincreasing,
$$ \E[w(Y_{p_1})] \;\geq\; \E[w(Y_{p_2})] . $$
The cost $C = 1$ is the same at both states, so the continue branch is
nonincreasing in $p$ on $[0, \de)$, while the restart branch does not depend on
$p$; hence $(\Gamma_a w)(p_1) \geq (\Gamma_a w)(p_2)$.

\emph{Comparison across $\de$.} If $p_1 < \de \leq p_2$, then
$$ (\Gamma_a w)(p_1) \;\geq\; 0 \;=\; (\Gamma_a w)(p_2) . $$
Thus $\Gamma_a w \in \mathcal H$. The class $\mathcal H$ is
closed under uniform limits and contains the zero function, and $\Gamma_a$ is a
$\bet$-contraction in the supremum norm, being the pointwise minimum of two
$\bet$-contractions since $|\min\{x, y\} - \min\{x', y'\}| \leq
\max\{|x - x'|, |y - y'|\}$; so its fixed point $w_a$ lies in $\mathcal H$, and
in particular $w_a$ is nonincreasing. Iterating from the zero
function rather than from a nonzero constant keeps every iterate in
$\mathcal H$.

\emph{Step 2 (restart-state comparison).} Let $a_1 < a_2$ and $w \in \mathcal H$,
and write $r_a = C(a) + \bet\, \E[w(Y_a)]$ for $a < \de$ and $r_a = \bet w(a) = 0$
for $a \geq \de$ for the restart branch of \eqref{eq:restart}. Then
$r_{a_2} \leq r_{a_1}$, in each of three cases. If $a_1 < a_2 < \de$, then
$r_{a_i} = 1 + \bet\, \E[w(Y_{a_i})]$, and
$\E[w(Y_{a_1})] \geq \E[w(Y_{a_2})]$ by Lemma \ref{lem:stinc}, as in Step 1. If
$a_1 < \de \leq a_2$, then $r_{a_1} \geq 0 = r_{a_2}$, by nonnegativity of $w$
and because the restart value vanishes at and above $\de$. If
$\de \leq a_1 < a_2$, then $r_{a_1} = r_{a_2} = 0$. Hence $\Gamma_{a_2} w \leq \Gamma_{a_1} w$ pointwise, for every
$w \in \mathcal H$. Each $\Gamma_a$ is also monotone in $w$ and maps
$\mathcal H$ into itself, so by induction
$\Gamma_{a_2}^n 0 \leq \Gamma_{a_1}^n 0$ for every $n$, and passing to the limit
gives $w_{a_2} \leq w_{a_1}$ pointwise.

\emph{Step 3.} By \eqref{eq:kv} and Steps 1 and 2, for $a_1 < a_2$,
$$ \nu(a_2) = (1-\bet) w_{a_2}(a_2) \;\leq\; (1-\bet) w_{a_1}(a_2)
            \;\leq\; (1-\bet) w_{a_1}(a_1) = \nu(a_1), $$
the first inequality by the restart-state comparison of Step 2 and the second because
$w_{a_1}$ is nonincreasing by Step 1. \Halmos
\end{proof}

Lemma \ref{lem:stinc} is the only probabilistic input to the proof, and it is
used twice, once for the state and once for the restart state, in both cases
strictly below $\de$, where the dynamics are the Bayes update
\eqref{eq:update}. The absorbing modification is not stochastically monotone
across $\de$: a population at $p \geq \de$ stays at $p$, whereas one just below
$\de$ moves above $p$ with positive probability whenever the likelihood ratio is
large enough. Both steps above therefore compare the two sides of $\de$
directly, using only that the value vanishes at and above $\de$ and is
nonnegative below it.

\begin{remark}
\label{rem:functional}
The pair \eqref{eq:restart}--\eqref{eq:kv} must be written with the restart
branch as a \emph{functional of} $w$, as above and as in \citet{kv}. The
one-equation form $w_a(p) = \min\{C(p) + \bet \E[w_a(Y_p)],\, w_a(a)\}$, in which
the restart branch is the free constant $w_a(a)$, does not determine $w_a$: it is
satisfied by $w \equiv 0$ for every $a$, and would give $\nu \equiv 0$.
\end{remark}

\begin{remark}
\label{rem:continuum}
Two distinct facts on the general state space $[0, 1]$ enter the solution of
Problem~1, and it is useful to separate them. First is the single-arm restart
identity \eqref{eq:kv}, stated by \citet{kv} for finite state spaces. At $p = a$
the continuation and restart branches of \eqref{eq:restart} coincide, so
$w_a(a) = C(a) + \bet\,\E[w_a(Y_a)]$ and $w_a(p) \leq w_a(a)$ for all
$p \in [0, 1]$; telescoping \eqref{eq:restart} along pure continuation up to the
first hitting time $\tau^* = \inf\{j \geq 1 : w_a(S_j) = w_a(a)\}$ verifies
directly that $\tau^*$ attains \eqref{eq:index} with $\nu(a) = (1-\bet) w_a(a)$
regardless of the cardinality of the state space (Appendix \ref{ec:restart}).

Second is the multi-arm optimality of the Gittins-index policy for any finite
collection of $N$ independent arms on $[0, 1]$ at fixed $\bet \in (0, 1)$. This
follows from the cumulative collective payout (CCP) model of Section~5 of
\citet{ckr}, which reduces cumulative rewards to their collective-payout
Theorem~4 and Corollary~1; see also Theorem~2.1 of \citet{gw}. Their two
hypotheses hold directly here. Geometric discounting corresponds to an
independent halting time $\si_i$ with constant conditional halting probability
$1 - \bet \in (0, 1)$ at every step, so $\PR_i(\si_i < \infty) = 1$ and every
pre-halting step has positive halting probability $1 - \bet > 0$, verifying
their Assumption~2. Moreover, each arm's per-pull reward $-C_j \in \{-1, 0\}$ is
determined by its own observation history and bounded by $1$ in magnitude, so
the cumulative payout magnitude prior to halting is at most $\si_i$ with
$\E_i[\si_i] = 1/(1-\bet) < \infty$, verifying their Assumption~1.
\end{remark}

\begin{remark}
\label{rem:coupling}
A coupling suggests Theorem \ref{thm:index}: by Lemma \ref{lem:stinc} a
population started at $p_2 > p_1$ can be coupled to one started at $p_1$ so that
its state stays at least as high until it reaches $\de$, so its per-period costs
are dominated. This is only a heuristic as stated. A stopping rule optimal for
the population at $p_1$ depends in general on the coupled pair's joint
observation history rather than on the observations of the population at $p_2$
alone, whereas \eqref{eq:index} restricts $\tau$ to stopping rules of that
single population's own observation history. A rigorous version of this online
randomized history simulation is carried out for the heterogeneous-prior
truncation in Appendix \ref{ec:hetpriors}, summarized
at the end of Section \ref{sec:greedy}, and would here be paired with checking
that independent randomization cannot lower \eqref{eq:index}. The restart
argument above avoids this history-dependence issue altogether.
\end{remark}

\subsection{Optimality of the greedy rule}
\label{sec:greedy}

For any admissible history-dependent, possibly randomized policy $\pi$ of
Section \ref{sec:model}, let $T(\pi)$ be the number of samples taken, when policy
$\pi$ is employed, until some population's posterior probability of being good
is at least $\de$, with $T(\pi) = \infty$ if no population ever reaches $\de$,
and let
$$ T_{\bet}(\pi) \;=\; \sum_{j=1}^{T(\pi)} \bet^{j-1} $$
be the corresponding $\bet$-discounted time, equal to $1/(1-\bet)$ on
$\{T(\pi) = \infty\}$, which is the $\bet$-discounted cost of $\pi$ in the
bandit formulation. Let $\pi^*$ be the greedy rule, which always
samples a population having the largest current probability of being good,
with ties among populations of maximal posterior probability broken by the
lowest label, a fixed rule that does not depend on $\bet$ and is compatible
with every finite prefix $\{1, \ldots, N\}$.

The index theorem is normally stated for finitely many arms, and here there are
countably many. A truncation disposes of this. At any round only finitely many
populations have been sampled, and every population that has never been sampled
is in the same state $\al$. Fix $N > k$, write $M = N - k$, consider the problem
in which only the $k$ sampled populations and $M$ fresh ones are available, and
write $T_{\bet}^N(\pi)$ for the $\bet$-discounted cost of a policy $\pi$ in that
problem. By the index theorem, in a form valid on our state space by Remark
\ref{rem:continuum}, and since $\nu$ is nonincreasing by Theorem
\ref{thm:index}, the greedy rule is optimal for the $N$-population problem.

Each period samples exactly one population, so a fresh population consumes
the period in which it is first selected, and distinct fresh populations are
first selected in distinct periods. Hence the $(M+1)$st fresh population cannot
be called for before period $M+1$, and the first $M$ periods of any policy use
at most $M$ fresh populations. Consequently two policies that differ only in
what they do once the $M$ fresh populations are exhausted are identical on
periods $1, 2, \ldots, M$, and, since per-period costs lie in $\{0,1\}$, their
discounted costs differ by at most
$\sum_{j \geq M+1} \bet^{j-1} = \bet^{M}/(1-\bet)$.

Apply this twice. First, under lowest-label tie-breaking, greedy on
$\{1, \ldots, N\}$ and greedy on $\{1, 2, \ldots\}$ never call on any
population beyond $N = k + M$ during periods $1, \ldots, M$ and therefore agree
on periods $1, \ldots, M$, so
$\E[T_{\bet}(\pi^*)] \leq \E[T_{\bet}^N(\pi^*)] + \bet^{M}/(1-\bet)$. Second, any
policy $\pi$ for the original problem may be truncated to a policy $\pi^N$ that
uses only $N$ populations, identifying by exchangeability the $m$th distinct
fresh population first selected by $\pi$, for $m \leq M$, with the $(k+m)$th
population of the $N$-population problem: $\pi^N$ follows $\pi$ until $\pi$
calls for an $(M+1)$st distinct fresh population, and from then on continues in any fixed way
among the $N$ available populations. Its behavior from then on is immaterial,
since it begins after period $M$ and its discounted cost is covered by the tail
bound. Thus $\pi^N$ agrees with $\pi$ on periods $1, \ldots, M$, and
$\E[T_{\bet}^N(\pi^N)] \leq \E[T_{\bet}(\pi)] + \bet^{M}/(1-\bet)$. Since $\pi^*$
is optimal among policies that use only $N$ populations,
$$ \E[T_{\bet}(\pi^*)] \;\leq\; \E[T_{\bet}^N(\pi^*)] + \frac{\bet^{M}}{1-\bet}
   \;\leq\; \E[T_{\bet}^N(\pi^N)] + \frac{\bet^{M}}{1-\bet}
   \;\leq\; \E[T_{\bet}(\pi)] + \frac{2\bet^{M}}{1-\bet},  $$
and letting $N \to \infty$, so that $M = N - k \to \infty$, at fixed
$\bet \in (0, 1)$ before taking $\bet \uparrow 1$ below gives
$\E[T_{\bet}(\pi^*)] \leq \E[T_{\bet}(\pi)]$ for
every policy $\pi$ of the original problem and every $\bet \in (0,1)$.

\begin{corollary}
\label{cor:greedy}
The optimal strategy is to always sample from the population having the largest
current probability of being good, stopping when there is a population that is
good with probability at least $\de$.
\end{corollary}

\begin{proof}{Proof}
By Theorem \ref{thm:index} and the truncation argument above, for every policy
$\pi$ and every $\bet \in (0,1)$,
$$ \E[T_{\bet}(\pi^*)] \;\leq\; \E[T_{\bet}(\pi)] .$$
The policy $\pi^*$ is the \emph{same} policy for every $\bet$: by Theorem
\ref{thm:index} the index $\nu$ is nonincreasing in $p$ whatever the discount
factor, so the index rule is ``sample the population of largest current
posterior probability'' irrespective of $\bet$, and since lowest-label
tie-breaking does not depend on $\bet$, the fixed policy $\pi^*$ is optimal for
every $\bet$; by exchangeability of unsampled populations, any other
nonanticipating tie-breaking rule among populations of maximal posterior
probability attains the same value. We may therefore fix
$\pi^*$ and let $\bet \uparrow 1$ in the displayed inequality. From the
definition of $T_{\bet}(\pi)$ above, $T_{\bet}(\pi) \uparrow T(\pi)$ pathwise in
$[0, \infty]$ as $\bet \uparrow 1$, increasing to $T(\pi)$ when
$T(\pi) < \infty$ and to $\infty$ via $1/(1-\bet)$ when $T(\pi) = \infty$, so
the monotone convergence theorem gives $\E[T(\pi^*)] \leq \E[T(\pi)]$.

Note that this is a limit of discounted problems and not an application of the
index theorem to an undiscounted one. Geometric discounting is essential to the
interchange argument behind that theorem, and the index rule is not Bayes
optimal without it \citep{gw}; fixing a single $\bet$-free optimizer $\pi^*$
before letting $\bet \uparrow 1$ avoids any policy-compactness or
$\min_\pi$ and $\lim_{\bet \uparrow 1}$ interchange argument, while the
unnormalized sum $T_{\bet}(\pi)$ recovers the exact undiscounted hitting time
rather than a $(1-\bet)$-normalized long-run average cost. \Halmos
\end{proof}

\begin{remark}
\label{rem:finite}
Because monotone convergence applies in $[0, \infty]$, Corollary
\ref{cor:greedy} holds whether or not the expected sampling time is finite: if
$\E[T(\pi^*)] = \infty$, every policy has infinite expected time. Under
Assumption \ref{as:standing} and the standing bounds $\al < \de < 1$ and
$\max_{i \leq k} \al_i < \de$ of this section, however, $\E[T(\pi^*)] < \infty$,
so the conclusion is not vacuous.

Establishing that takes a little care when $k > 1$. One cannot simply follow a
single population to an exit, because the greedy rule suspends the population it
is sampling as soon as another overtakes it, and that can happen while the
suspended population is still well above $\al$. What rescues the argument is
that a population which is doing well is never suspended.

Since $f \neq g$, the set $\{f > g\}$ has positive $\mu$-measure, and there
$\int_{\{f>g\}} f \, d\mu > \int_{\{f>g\}} g \, d\mu \geq 0$; so
$\PR(\log\{f(X)/g(X)\} > 0) > 0$ when $X$ has density $f$, and there are
$c > 0$ and $\eta_f > 0$ with $\PR(\log\{f(X)/g(X)\} > c) \geq \eta_f$ in that
case. Put $n_0 = \lceil (\logit \de - \logit \al)/c \rceil$, finite
because $\de < 1$. Divide time into consecutive blocks of $n_0$ rounds. The
argument has three steps.

\emph{Step 1.} At each block start the population selected by $\pi^*$ has
posterior probability $p \geq \al$, since a never-sampled population sits at
$\al$ and $\pi^*$ takes the maximum. The predictive law of the next observation
from it is $p f + (1-p) g$, so, whatever the past, the next increment exceeds
$c$ with conditional probability at least $p\, \eta_f \geq \al \eta_f =: \eta_0
> 0$; the same bound holds at every later round of the block at which this
population is still selected with state at least $\al$. Only the bound under
$f$ is needed, the mixture weight being bounded below by $\al$. Iterating this
conditional bound over the $n_0$ rounds shows that the event described in Steps
2 and 3 has probability at least $\eta_0^{n_0}$, conditional on the history at
the block start.

\emph{Step 2.} Continue sampling the selected population hypothetically to the
end of the block if its posterior reaches $\de$ earlier. Because
$0 < \al \leq p < \de < 1$ at the block start, an increment exceeding $c > 0$
strictly raises that population's posterior above $p$, breaking any initial tie
and making it the unique maximum since unsampled populations do not move; so
if all $n_0$ increments in the block exceed $c$, $\pi^*$ keeps sampling that
same population at every step until it reaches $\de$.

\emph{Step 3.} After $n_0$ such increments its log-odds have increased by more
than $\logit \de - \logit \al$, so its posterior has reached
$\de$ and the search has ended.

By Steps 1 to 3, conditional on the past at each block start, the block ends
the search with probability at least $\eta_0^{n_0}$. Hence, if $G$ is geometric
with success probability $\eta_0^{n_0}$,
\begin{align*}
T(\pi^*) &\lst n_0\, G , \\
\E[T(\pi^*)] &\leq n_0\, \eta_0^{-n_0} \;<\; \infty .
\end{align*}
This upward-run bound relies solely on nondegeneracy $f \neq g$, requiring
neither finite Kullback--Leibler divergence nor positive expected log-odds
drift, and supplies geometrically decaying tails
$\PR(T(\pi^*) > r n_0) \leq (1 - \eta_0^{n_0})^r$ even when $f$ and $g$ have
different supports.
\end{remark}

\paragraph{Heterogeneous priors and finite pools.} Because neither the Bayes
transition $Y_p$ in \eqref{eq:update} nor the Gittins index $\nu(p)$ in
\eqref{eq:index} depends on $\al$, the greedy rule of Corollary
\ref{cor:greedy} with lowest-label tie-breaking does not require a common
prior across populations. For any finite collection of $N$ populations with
arbitrary priors $\al_1, \ldots, \al_N \in [0, 1]$, Theorem \ref{thm:index}
applies directly to the $N$ arms at every $\bet \in (0, 1)$, minimizing
$\E[T_{\bet}(\pi)]$ or equivalently maximizing $\E[\bet^{T(\pi)}]$, and passes
to the limit $\bet \uparrow 1$ as in Corollary \ref{cor:greedy}. When
$N < \infty$ and $\max_{1 \leq i \leq N} \al_i < \de$, however,
$\E[T(\pi)] = \infty$ for every policy $\pi$. Conditional on population $i$
being bad, so $\theta_i = 0$ and observations follow density $g$, Lemma
\ref{lem:lr} gives $g(Z) > 0$ and $f(Z)/g(Z) \in [0, \infty)$ almost surely, so
concavity of $\ell \mapsto p \ell / (p \ell + 1 - p)$ on $[0, \infty)$ together
with $\E_g[f(Z)/g(Z)] = \int_{\{g > 0\}} f\, d\mu \leq 1$ and Jensen's
inequality yields $\E_g[Y_p] \leq p$ for all $p \in [0, 1)$. Since
$P_{i,0} = \al_i < \de < 1$ and $f(Z)/g(Z) < \infty$ almost surely under $g$,
\eqref{eq:update} keeps $P_{i,s} \in [0, 1)$ for all $s \geq 0$ almost surely
under $g$, making $(P_{i,s})_{s \geq 0}$ in population $i$'s own sample count a
bounded nonnegative supermartingale under $g$ with $P_{i,0} = \al_i$. For
$\tau_i = \inf\{s \geq 0 : P_{i,s} \geq \de\}$ and any integer $m \geq 1$,
optional stopping at the bounded time $\tau_i \wedge m$ therefore gives
$\de\, \PR_g(\tau_i \leq m) \leq \E_g[P_{i,\tau_i \wedge m}] \leq \al_i$, and
letting $m \to \infty$ yields
$\PR_g(\sup_{s \geq 0} P_{i,s} \geq \de) \leq \al_i / \de < 1$. By independence
across populations, with probability at least
$$ \Bigl[ \prod_{i=1}^N (1 - \al_i) \Bigr]
   \Bigl[ \prod_{i=1}^N \Bigl(1 - \frac{\al_i}{\de}\Bigr) \Bigr] \;>\; 0 $$
all $N$ populations are bad and none ever reaches $\de$ under continued
sampling, giving $T(\pi) = \infty$ on that event and hence
$\E[T(\pi)] = \infty$ for every policy $\pi$, showing why an infinite pool is
needed for a finite expected sampling time.

For countably infinitely many populations with heterogeneous priors ordered as
$\al_1 \geq \al_2 \geq \cdots$ on a standard Borel observation space such as
$\mathbb{R}^d$, a maximum posterior exists at every round because the smallest
unsampled index $i_t^*$ maximizes $\al_i$ over all unsampled arms, and the
greedy rule $\pi^*$ with lowest-label tie-breaking remains optimal among all
admissible policies, satisfying
$\E[T(\pi^*)] \leq n_0 (\al_\infty \eta_f)^{-n_0} < \infty$, where
$n_0 = \lceil(\logit \de - \logit \al_\infty)/c\rceil$, whenever
$\al_\infty := \lim_{i \to \infty} \al_i > 0$ and $\al_1 < \de < 1$. Because
relabeling an arm with a smaller prior onto one in $\{1, \ldots, M\}$ with a
larger prior requires coupling their Bayes updates online, Appendix \ref{ec:hetpriors} constructs the corresponding
order-preserving randomized simulation on $\{1, \ldots, M\}$ from Lemma
\ref{lem:stinc} and passes to $M \to \infty$ and $\bet \uparrow 1$.

By contrast, in Problem~2 of Section \ref{sec:reward}, a common reservoir prior
$\al$ is structurally essential both for a time-invariant threshold pair
$(\al, p^*)$ and for never-return optimality from the start (Theorem
\ref{thm:nr}; see Section \ref{sec:nrnum}).

\section{Problem 2: Maximizing Expected Reward}
\label{sec:reward}

Let us now suppose that at any time we can stop and accept a population, earning
a reward $R$ if that population is good. Suppose that when the problem begins no
populations have yet been sampled, so $k = 0$ and all populations start with
prior probability $\al$ of being good, that a cost $1$ is incurred each time we
elect to sample from a population, and that the objective is to maximize the
expected net return. Under Assumption \ref{as:standing}, which requires
$0 < \al < 1$ and $f \neq g$,
we assume throughout this section that $R > 0$. This assumption is used in
Theorem \ref{thm:threshold}, and is not merely a normalization: at $R = 0$ one
has $V \equiv 0$, so $V(p) = Rp$ at every $p$ and the threshold defined there
would be $0$ rather than at least $\al$.

To analyze the preceding as a dynamic-programming model, it would seem that the
state at any stage would be the vector $(p_1, \ldots, p_m)$, recording that $m \geq 0$
distinct populations have been sampled so far and the $i$th has posterior
probability $p_i$ of being good for $i = 1, \ldots, m$, or, by exchangeability,
the unordered multiset $\mathcal S = \{p_1, \ldots, p_m\}$ analyzed in Section
\ref{sec:nr}. However, if there is an
optimal policy that never returns to a discarded population, meaning that once
it moves on from a population it never comes back to sample that population
again and always draws a fresh one instead, then we can reduce the
dynamic-programming state space to the single variable $p$, equal to the probability that the current
population is good. We first solve the problem within this class of never-return policies; Section
\ref{sec:nr} then proves, in Theorem \ref{thm:nr} and Corollary \ref{cor:nr}, that
the resulting two-threshold policy is optimal among all policies, even when
returning to any previously sampled population is permitted.

Letting $V(p)$ denote the maximal expected net return from here on if the current
population is good with probability $p$, and recalling \eqref{eq:update} for the
next state $Y_p$, we have that $V$ satisfies the optimality equation
\begin{equation}
V(p) \;=\; \max\{\, R p, \; V(\al), \; \E[V(Y_p)] - 1 \,\},
\label{eq:opt}
\end{equation}
with
\begin{equation}
V(\al) \;=\; \max\{\, R \al, \; \E[V(Y_{\al})] - 1 \,\} .
\label{eq:optalpha}
\end{equation}
The three terms in \eqref{eq:opt} correspond to accepting the current population,
discarding it in favor of a fresh one, and taking another sample from it; we
refer to these actions as \emph{accept}, \emph{discard}, and \emph{sample}. Note
that $0 \leq V \leq R$, and that $V(1) = R$.

\subsection{The value function and the structure of the optimal policy}
\label{sec:scalar}

Unlike Section \ref{sec:optimal}, no discount factor is introduced here;
instead, we approximate $V$ directly through the undiscounted sampling-horizon
limit $n \to \infty$. Let $V_n(p)$ denote the maximal expected net return when
the current state is
$p$ and at most $n$ further samples may be taken, whether from the current
population or from later ones. With no samples left one accepts the better of
the current and a fresh population, so $V_0(p) = R \max\{p, \al\}$, and for
$n \geq 1$,
\begin{equation}
V_n(p) \;=\; \max\{\, R p, \; V_n(\al), \; \E[V_{n-1}(Y_p)] - 1 \,\},
\label{eq:vn}
\end{equation}
with $V_n(\al) = \max\{R \al, \, \E[V_{n-1}(Y_{\al})] - 1\}$.

\begin{lemma}
\label{lem:increasing}
Each $V_n(p)$ is a nondecreasing function of $p$; $V_n \uparrow V$ pointwise as
$n \to \infty$; and $V(p)$ is a nondecreasing function of $p$ satisfying
\eqref{eq:opt}--\eqref{eq:optalpha}.
\end{lemma}

\begin{proof}{Proof}
$V_0(p) = R \max\{p, \al\}$ is nondecreasing. Assume $V_{n-1}$ is nondecreasing.
By Lemma \ref{lem:stinc}, $Y_p$ is stochastically nondecreasing in $p$, and
therefore $p \mapsto \E[V_{n-1}(Y_p)]$ is nondecreasing. Every term of
\eqref{eq:vn} is then nondecreasing in $p$, and so is their maximum.

Allowing one more sample cannot hurt, so $V_n$ is nondecreasing in $n$; and
$V_n \leq V$, because a policy that takes at most $n$ samples is a policy of the
problem without a limit on the number of samples. For the reverse inequality,
note that a policy whose expected number of samples is infinite has value
$-\infty$, since the reward is at most $R$. Fix any other policy $\pi$, let $N$
be the number of samples it takes before accepting, with $N = \infty$ if it never
accepts, and let $F$ be the posterior probability of the population it accepts,
with $F = 0$ if $N = \infty$. The value of $\pi$ is $R\, \E[F] - \E[N]$: conditional
on the history up to acceptance, the accepted population is good with
probability $F$, so the expected reward is $R$ times $F$, and the expected
sampling cost is $\E[N]$. The policy that follows $\pi$ until either $\pi$
accepts or $n$ samples have been taken, and in the latter case accepts the
better of the current and a fresh population, takes at most $n$ samples; its
fallback reward after forced truncation is nonnegative, so it earns at least
$R\, \E[F\, \mathbf 1\{N \leq n\}] - \E[N \wedge n]$. Hence
$$ V_n(p) \;\geq\; R\, \E[F\, \mathbf 1\{N \leq n\}] - \E[N \wedge n]
   \;\longrightarrow\; R\, \E[F] - \E[N] \qquad (n \to \infty). $$
The two limits hold by monotone convergence: $F\, \mathbf 1\{N \leq n\}$
increases to $F\, \mathbf 1\{N < \infty\} = F$, and $N \wedge n$ increases to
$N$, whose mean is finite for the policies considered. Taking the supremum
over $\pi$ gives $\lim_{n \to \infty} V_n \geq V$. Thus $V_n \uparrow V$
pointwise, and $V$ is nondecreasing, being a limit of nondecreasing functions;
moreover, since $0 \leq V_{n-1} \uparrow V$, monotone convergence gives
$\E[V_{n-1}(Y_p)] \uparrow \E[V(Y_p)]$ for every $p \in [0, 1]$, so letting
$n \to \infty$ in \eqref{eq:vn} verifies \eqref{eq:opt}--\eqref{eq:optalpha}.
\Halmos
\end{proof}

\begin{lemma}
\label{lem:flat}
$(a)$ $V$ and each $V_n$ are constant on $[0, \al]$: $V(p) = V(\al)$ and
$V_n(p) = V_n(\al)$ for $p \leq \al$.

$(b)$ For $p \geq \al$ the discard term in \eqref{eq:opt} is redundant, and
$$ V(p) \;=\; \max\big\{\, Rp,\; \E[V(Y_p)] - 1 \,\big\}
        \;=\; \max\big\{\, Rp,\; \E[V(\max\{Y_p, \al\})] - 1 \,\big\},
   \qquad p \geq \al ; $$
likewise for $V_n$ in \eqref{eq:vn}, $n \geq 1$.

$(c)$ (Option identity.) For every $p$,
\begin{equation}
\E[\max\{Y_p, \al\}] \;=\; p + \E[(\al - Y_p)^+] ,
\label{eq:optionid}
\end{equation}
and $\E[(\al - Y_p)^+]$ is nonincreasing in $p$.
\end{lemma}

\begin{proof}{Proof}
$(a)$ For $p \leq \al$ the optimality equation \eqref{eq:opt} gives
$V(p) \geq V(\al)$, since discarding is always available, and Lemma
\ref{lem:increasing} gives $V(p) \leq V(\al)$. The same two lines apply to
$V_n$, $n \geq 1$, with \eqref{eq:vn} in place of \eqref{eq:opt}, and $V_0$ is
constant on $[0, \al]$ by its definition.

$(b)$ Let $p \geq \al$. By Lemmas \ref{lem:stinc} and \ref{lem:increasing},
$\E[V(Y_p)] \geq \E[V(Y_{\al})]$, and $Rp \geq R\al$; so, by
\eqref{eq:optalpha}, $V(\al) \leq \max\{Rp, \E[V(Y_p)] - 1\}$ and the middle
term of \eqref{eq:opt} may be dropped. The second form follows from $(a)$, since
$V(\max\{y, \al\}) = V(y)$ for every $y$. The argument for $V_n$ is the same.

$(c)$ Since $\max\{y, \al\} = y + (\al - y)^+$ and $\E[Y_p] = p$ by the martingale
identity of Section \ref{sec:model}, \eqref{eq:optionid} follows. Since $Y_p$ is stochastically
nondecreasing in $p$ by Lemma \ref{lem:stinc} and $y \mapsto (\al - y)^+$ is
nonincreasing, $\E[(\al - Y_p)^+]$ is nonincreasing in $p$. \Halmos
\end{proof}

The restriction to $p \geq \al$ in part $(b)$ is needed: at $p = 0$, for
instance, $Y_0 = 0$ and the two-term maximum is $\max\{0, V(\al) - 1\} < V(\al)$.
The second form in $(b)$ records that a fresh population is available whenever
the sampled one disappoints. By \eqref{eq:optionid}, when the alternative is to
accept at once, the gain from taking one more sample and then accepting the
better of the sampled and a fresh population is $R\, \E[(\al - Y_p)^+] - 1$: the
reward $R$ times the value of the option to discard, less the cost of the
sample. In terms of \eqref{eq:vn} with $n = 1$,
\begin{equation}
V_1(p) \;=\; \max\{\, Rp, \; V_1(\al), \;
                      Rp + R\, \E[(\al - Y_p)^+] - 1 \,\},
\label{eq:v1}
\end{equation}
so that sampling once and then accepting is at least as good as accepting
immediately exactly when $R\, \E[(\al - Y_p)^+] \geq 1$, equality included.
Without the option to discard, sampling once and then accepting the sampled
population earns $R\, \E[Y_p] - 1 = Rp - 1$, less than the $Rp$ available by
accepting at once. More generally, since the posterior is a martingale, no
amount of sampling raises the expected reward above $Rp$ absent the discard
option; all of the value of sampling resides in the option to discard an
unfavorable result.

\begin{lemma}
\label{lem:convex}
$V(p)$ is a convex function of $p$.
\end{lemma}

\begin{proof}{Proof}
We first show that each finite-horizon value function $V_n$ is convex. The case
$n = 0$ is immediate, since $V_0(p) = R \max\{p, \al\}$. Fix $n \geq 1$, and let
$\mathcal C_n$ be the class of all admissible, possibly independently
randomized, observation-history rules for the never-return problem with at most
$n$ further samples that never discard an unsampled fresh population. A rule in
$\mathcal C_n$ specifies all actions as functions of the sequence of past
actions, observations, and any independent
randomization, including whether to accept the active population or a fresh one
if the sampling horizon is reached. For $\pi \in \mathcal C_n$, let
$V_n^{\pi}(p)$ denote its expected net return when the current population
initially has posterior probability $p$ of being good. We verify by induction on $n \geq 1$ from \eqref{eq:vn} that
$V_n(p) = \sup_{\pi \in \mathcal C_n} V_n^{\pi}(p)$. On its first action from
$p$, any $\pi \in \mathcal C_n$ either accepts for $Rp$, samples once and
continues from $Y_p$ with $n - 1$ samples left, earning at most
$\E[V_{n-1}(Y_p)] - 1$ directly from $V_0(y) = R\max\{y, \al\}$ when $n = 1$
and by the induction hypothesis when $n \geq 2$, or discards the initial
population for a fresh one at $\al$, where it cannot discard again without
sampling and therefore either accepts for $R\al$ or samples once for at most
$\E[V_{n-1}(Y_{\al})] - 1$, earning at most $V_n(\al)$, with the same bound
under initial randomization; thus $V_n^{\pi}(p) \leq V_n(p)$. Conversely, at
any fixed $p \in [0, 1]$ every subsequent posterior along the run is
determined by $p$ and the observations drawn so far, and at $p = \al$ the
maximizer in $V_n(\al) = \max\{R\al, \E[V_{n-1}(Y_{\al})] - 1\}$ either
accepts or samples, so the backward-induction optimal actions of \eqref{eq:vn}
never discard an unsampled fresh population and define a rule in
$\mathcal C_n$ attaining $V_n(p)$. Hence
$$ V_n(p) \;=\; \sup_{\pi \in \mathcal C_n} V_n^{\pi}(p) . $$
In this representation, the rule $\pi$ is held fixed as $p$ varies: its actions
are functions of the action-observation history, which determines the remaining
horizon, and of any independent randomization, and they do not change with the
numerical value of $p$.

Condition on the type of the current population. Given that it is good, its
successive observations are i.i.d.\ with density $f$; given that it is bad,
they are i.i.d.\ with density $g$. The types and observations of all
subsequently introduced fresh populations have their fixed laws independently of
the current population and of $p$. Consequently, under a fixed rule $\pi$, the
joint conditional law of the entire observation and randomization process and of
the accepted population's type, given the current population's type, is
independent of $p$.

Let $U_{1,n}^{\pi}$ and $U_{0,n}^{\pi}$ denote the expected net returns under
$\pi$ conditional on the current population being good and bad, respectively.
These quantities are independent of $p$. Both are finite, since at most $n$ unit
sampling costs can be incurred and the terminal reward lies between $0$ and $R$.
Because the current population is good with probability $p$,
$$ V_n^{\pi}(p) \;=\; p\, U_{1,n}^{\pi} + (1-p)\, U_{0,n}^{\pi} . $$
Thus $V_n^{\pi}$ is affine in $p$. Therefore $V_n$, the supremum of these
affine functions, is convex on $[0, 1]$.

Finally, Lemma \ref{lem:increasing} gives $V_n(p) \to V(p)$ for every
$p \in [0, 1]$, and a pointwise limit of convex functions is convex.
Explicitly, for $p_1, p_2 \in [0, 1]$ and $0 \leq \lambda \leq 1$, letting
$n \to \infty$ in
$$ V_n\big(\lambda p_1 + (1-\lambda) p_2\big)
   \;\leq\; \lambda\, V_n(p_1) + (1-\lambda)\, V_n(p_2) $$
gives
$$ V\big(\lambda p_1 + (1-\lambda) p_2\big)
   \;\leq\; \lambda\, V(p_1) + (1-\lambda)\, V(p_2) . $$
Hence $V$ is convex. \Halmos
\end{proof}

The next lemma collects the finiteness facts about threshold policies that are
used in the proof of Theorem \ref{thm:threshold} and again in Section
\ref{sec:sim}. For $q \in [\al, 1)$ let $\pi_q$ be the policy that, when the
current population is in state $p$, discards it and draws a fresh population if
$p < \al$, samples again from it if $\al \leq p < q$, and accepts it if
$p \geq q$. The restriction $q \geq \al$ keeps the two instructions from
conflicting. Say that a \emph{cycle} is the stretch of sampling of one
population, ending when that population is discarded or accepted.

\begin{lemma}
\label{lem:cycle}
Let $q \in [\al, 1)$. Under $\pi_q$:
$(a)$ the number $T$ of samples in a cycle has geometrically decaying tails,
uniformly in the state at which the cycle starts, so that all its moments are
finite; and $(b)$ a cycle that starts from a fresh population ends in
acceptance with probability at least $\al\, \eta_f^{\,n} > 0$, where $c$,
$\eta_f$ are as in Remark \ref{rem:finite} and
$n = \lceil (\logit q - \logit \al)/c \rceil$. Consequently
the number $N$ of samples before acceptance satisfies $\E[N] < \infty$.
\end{lemma}

\begin{proof}{Proof}
If $q = \al$, then $T = 0$ and every fresh cycle ends in acceptance
immediately, so $N = 0$ from a fresh start. Suppose therefore that $q > \al$,
so that the continuation region $I_q := [\logit \al, \logit q)$ in log-odds has
finite positive width $w_q := \logit q - \logit \al \in (0, \infty)$, since
$\al > 0$ and $q < 1$.

$(a)$ If a cycle starts at a state $p_0 \notin [\al, q)$, then $\pi_q$ stops
at once without sampling, so $T = 0$. Suppose therefore that $p_0 \in [\al, q)$
and write $x = \logit p_0 \in I_q$. Condition on the population's type
$h \in \{f, g\}$, and let $X_1, X_2, \ldots$ be an infinite sequence of i.i.d.\
draws from density $h$, a single fixed law rather than a mixture of $f$ and
$g$, with i.i.d.\ log-likelihood-ratio increments
$\Lambda_k = \log\{f(X_k)/g(X_k)\}$ for $k \geq 1$. Under $h = f$ one has $f(X_k) > 0$ almost surely and
$\Lambda_k \in (-\infty, +\infty]$, whereas under $h = g$ one has $g(X_k) > 0$
almost surely and $\Lambda_k \in [-\infty, +\infty)$. Because $-\infty$ never
occurs under $f$ and $+\infty$ never occurs under $g$, no $\infty - \infty$ sum
arises, so in either case the unstopped log-odds random walk
$$ L_k \;=\; x + \sum_{i=1}^k \Lambda_i \qquad (k \geq 0, \; L_0 = x) $$
is well defined almost surely. Because the Bayes update \eqref{eq:update} adds
$\Lambda_k$ to the log-odds at each sample, the actual cycle under $\pi_q$
observes
$X_1, \ldots, X_T$ and stops at the first-exit time
$$ T \;=\; \inf\bigl\{\, k \geq 1 : L_k \notin I_q \,\bigr\} , $$
where the draws $X_k$ for $k > T$ are auxiliary variables not sampled by $\pi_q$.

Under type $h$, $\Lambda_1$ is not almost surely zero: were $\log\{f/g\} = 0$
almost surely under $g$, then $f$ and $g$ would agree on $\{g > 0\}$, and since
both integrate to $1$ this would force $f = g$; the same holds under $f$.
Hence there exists $c' > 0$ with $\PR_h(\Lambda_1 > c') > 0$ or
$\PR_h(\Lambda_1 < -c') > 0$. Suppose $\eta := \PR_h(\Lambda_1 > c') > 0$ and
put $m = \lceil w_q/c' \rceil \geq 1$, so that $m c' \geq w_q$. On the
$m$-step run event $E_m := \{\Lambda_1 > c', \ldots, \Lambda_m > c'\}$, every
starting point $x \in I_q$ satisfies
$$ L_m \;=\; x + \sum_{i=1}^m \Lambda_i \;>\; \logit \al + m c'
   \;\geq\; \logit \al + w_q \;=\; \logit q , $$
and thus $L_m \notin I_q$. By definition of $T$ as the first step at which
$L_k$ lies outside $I_q$, having $L_m \notin I_q$ forces $T \leq m$, whether
the walk first exits at step $m$ or had already exited at some earlier step
$k < m$. Hence $E_m \subseteq \{L_m \notin I_q\} \subseteq \{T \leq m\}$ for
every $x \in I_q$; if instead $\eta := \PR_h(\Lambda_1 < -c') > 0$, the
symmetric run event $\{\Lambda_1 < -c', \ldots, \Lambda_m < -c'\}$ gives
$L_m < \logit q - m c' \leq \logit \al$ and therefore the same inclusion into
$\{T \leq m\}$. Because $\Lambda_1, \ldots, \Lambda_m$ are i.i.d.\ under
$\PR_h$ and their law does not depend on $x$,
$$ \inf_{x \in I_q} \; \PR_{h,x}(T \leq m)
   \;\geq\; \eta^m \;>\; 0 . $$
On $\{T > sm\}$ for $s = 0, 1, \ldots$, one has $L_{sm} \in I_q$, so applying
this uniform bound conditionally to the independent block
$\Lambda_{sm+1}, \ldots, \Lambda_{(s+1)m}$ starting from $L_{sm}$ yields
$\PR_{h,x}(T > (s+1)m \mid T > sm) \leq 1 - \eta^m$, and by induction
$\PR_{h,x}(T > sm) \leq (1 - \eta^m)^s$ for all $s \geq 0$ and $x \in I_q$.
Under each type $h \in \{f, g\}$, $T$ is thus stochastically dominated by $m$
times a geometric random variable with success probability $\eta^m$, uniformly
in $x$. Mixing over the two types gives, for every initial state
$p_0 \in [\al, q)$ with $x = \logit p_0$ and every $k \geq 0$,
$$ \PR_{p_0}(T > k)
   \;=\; p_0\, \PR_{f,x}(T > k) + (1 - p_0)\, \PR_{g,x}(T > k)
   \;\leq\; \max_{h \in \{f,g\}} \sup_{y \in I_q} \PR_{h,y}(T > k) , $$
while $\PR_{p_0}(T > k) = 0$ for $p_0 \notin [\al, q)$. Consequently $T$ has
geometrically decaying tails uniformly over all starting states
$p_0 \in [0, 1]$, and $\E[T^r] < \infty$ for every $r \geq 1$. Nondegeneracy,
not a drift condition, is the right hypothesis: the mean increment is
$D_{\mathrm{KL}}(f \parallel g)$ under $f$ and
$-D_{\mathrm{KL}}(g \parallel f)$ under $g$, of opposite sign and possibly
infinite, so there is no usable drift to control.

$(b)$ It suffices that the walk exits upward with positive probability under
$f$ alone, because a fresh population starts at $p_0 = \al$, with
$L_0 = \logit \al$, and is good with probability $\al > 0$. On the event
$\{\Lambda_1 > c, \ldots, \Lambda_n > c\}$ every increment is positive since
$c > 0$, so $L_k > \logit \al$ for all $1 \leq k \leq n$, precluding any
earlier downward exit, while $L_n > \logit \al + n c \geq \logit q$; thus
$T \leq n$ and $L_T \geq \logit q$, so the cycle ends in acceptance. Under $f$
this run has probability at least $\eta_f^{\,n}$, giving
$$ \PR(\mbox{a cycle ends in acceptance}) \;\geq\; \al\, \eta_f^{\,n}
   \;>\; 0 . $$
Only the bound under $f$ is used here: under $g$, $\log\{f(Z)/g(Z)\} \leq 0$
almost surely whenever $g = 0$ $\mu$-almost everywhere on $\{f > g\}$, so no
upward-run bound holds in general, and none is needed.

Finally, each discard starts a new cycle from a fresh population, the cycles
are independent, and each ends in acceptance with probability at least
$\al\, \eta_f^{\,n}$, so the number $K$ of cycles is stochastically dominated by a
geometric random variable and $\E[K] < \infty$. From a fresh start the cycles
are i.i.d.; the event $\{K \geq i\}$ depends only on cycles before the $i$th,
so it is independent of the length of cycle $i$, and Wald's equation with $(a)$
gives $\E[N] = \E[K]\, \E[T] < \infty$. From an arbitrary initial state the
first cycle may differ from the rest, but its length also has geometrically
decaying tails by $(a)$, which is uniform in the starting state, so again
$\E[N] < \infty$. \Halmos
\end{proof}

The following theorem yields the structure of the optimal policy.

\begin{theorem}
\label{thm:threshold}
Let $p^* = \min\{p \in [0,1] : V(p) = Rp\}$, and put
$b(v) = \max\{v/R,\, 1 - 1/v\}$ for $v > 0$. Then $p^*$ is well defined,
$$ \al \;\leq\; p^* \;\leq\; b(V(\al)) \;=\; \max\Big\{ \frac{V(\al)}{R},\; 1 - \frac{1}{V(\al)} \Big\} \;<\; 1 , $$
and if the current state is $p$, then it is optimal to discard that population
if $p < \al$; to sample from it if $\al \leq p < p^*$; or to accept it if
$p \geq p^*$.
\end{theorem}

\begin{proof}{Proof}
\emph{Discard region.} For $p \leq \al$, $V(p) = V(\al)$ by Lemma
\ref{lem:flat}$(a)$, so discarding is optimal. In particular, for $p < \al$ we
have $V(p) = V(\al) \geq R\al > Rp$, so that
$A := \{p : V(p) = Rp\} \subseteq [\al, 1]$.

\emph{$p^*$ is well defined and $\al \leq p^* < 1$.} Since $V$ is convex by Lemma
\ref{lem:convex}, with $V(1) = R$ and $V(0) = V(\al)$ by Lemma
\ref{lem:flat}$(a)$, we have $V(y) \leq yR + (1-y)V(\al)$ for $0 \leq y \leq 1$,
and so, since $\E[Y_p] = p$,
$$ \E[V(Y_p)] - 1 \;\leq\; pR + (1-p)\, V(\al) - 1 . $$
By \eqref{eq:optalpha}, $V \leq R$, and $\al < 1$, we have
$0 < R\al \leq V(\al) \leq \max\{R\al,\, R - 1\} < R$. Set
$p_0 = b(V(\al)) = \max\{V(\al)/R,\, 1 - 1/V(\al)\}$, so that $p_0 < 1$: when
$V(\al) \leq 1$, $1 - 1/V(\al) \leq 0$ and the positive term $V(\al)/R$
dominates the maximum. Let $p \geq p_0$.
Since $p \geq V(\al)/R$, the discard term satisfies $V(\al) \leq Rp$; since
$p \geq 1 - 1/V(\al)$, also $(1-p)V(\al) \leq 1$, and so the sample term
satisfies
$$ \E[V(Y_p)] - 1 \;\leq\; pR + (1-p)V(\al) - 1 \;\leq\; Rp . $$
Every term of \eqref{eq:opt} is therefore at most $Rp$, and $V(p) = Rp$. Thus
$[p_0, 1] \subseteq A \subseteq [\al, 1]$, and $\inf A \in [\al, p_0]$. Since
$\al > 0$ and $p_0 < 1$, $\inf A$ lies strictly inside $(0,1)$, so possible
discontinuities of the convex function $V$ at $0$ or $1$ are irrelevant: being
convex, $V$ is continuous on $(0,1)$, and the limit of a sequence in $A$ that
decreases to $\inf A$ belongs to $A$. The infimum is therefore attained, and $\al \leq p^* = \min A \leq p_0 < 1$.

\emph{Accept region.} Recall $V(1) = R$. For $p^* < p < 1$, let
$0 < \lambda < 1$ be such that $p = \lambda p^* + 1 - \lambda$. By convexity,
$$ V(p) \;\leq\; \lambda V(p^*) + (1-\lambda) V(1)
   \;=\; \lambda R p^* + (1-\lambda) R \;=\; Rp .$$
 Because the optimality equation implies $V(p) \geq Rp$, it follows that
$V(p) = Rp$, so accepting is optimal. At $p = p^*$ itself $V(p^*) = Rp^*$ by the
definition of $p^*$, so accepting is optimal there too; the accept region is thus
$[p^*, 1]$.

\emph{Sample region.} Suppose $p^* > \al$, as otherwise the interval
$[\al, p^*)$ is empty. Then $V(\al) > R\al$, so the maximum in
\eqref{eq:optalpha} is attained by the second term, giving
$\E[V(Y_{\al})] - 1 = V(\al)$. Fix $p \in (\al, p^*)$. By Lemma
\ref{lem:stinc}, $Y_{\al} \lst Y_p$, and $V$ is nondecreasing by Lemma
\ref{lem:increasing}, so
\begin{equation}
\E[V(Y_p)] - 1 \;\geq\; \E[V(Y_{\al})] - 1 \;=\; V(\al) .
\label{eq:sampledom}
\end{equation}
Since $p < p^*$ we have $V(p) > Rp$, so the first term of \eqref{eq:opt} does not
attain the maximum, and by \eqref{eq:sampledom} the third term dominates the
second. Hence $V(p) = \E[V(Y_p)] - 1$, that is, sampling is optimal on
$(\al, p^*)$; and at $p = \al$ sampling is optimal as well, by the display above.

\emph{The two-threshold policy attains $V$.} When $p^* = \al$, the policy takes
zero samples, accepting at once for $Rp = V(p)$ if $p \geq \al$, or discarding
$p$ and accepting a fresh population at $\al$ for $R\al = V(\al) = V(p)$ if
$p < \al$. Suppose therefore that $p^* > \al$. Let $N$ be the number of samples
the policy takes before accepting, $F$ the posterior probability of the
population it accepts, and $S_j$ the state of the population in use after $j$
samples, with $S_0 = p$. Since $p^* \in [\al, 1)$, Lemma
\ref{lem:cycle} applies with $q = p^*$ and gives $\E[N] < \infty$. Write $H_j$
for the history of the first $j$ samples, so that $\{N = j\}$ and $\{N > j\}$
are determined by $H_j$. Along the policy, $V(S_j) = R S_j = R F$ on
$\{N = j\}$, whereas on $\{N > j\}$ the Markov property and the optimality of
sampling on $[\al, p^*)$ give
$V(S_j) = \E[V(S_{j+1}) \mid S_j] - 1 = \E[V(S_{j+1}) \mid H_j] - 1$, any state
$S_j < \al$ being discarded at once and followed by a sample from a fresh
population at $\al$, where $V(S_j) = V(\al) = \E[V(Y_{\al})] - 1$. Multiplying
by $\mathbf 1\{N > j\}$, taking expectations, and splitting
$\mathbf 1\{N \geq j\} = \mathbf 1\{N = j\} + \mathbf 1\{N > j\}$, using
$\{N > j\} = \{N \geq j + 1\}$, gives, for every $j \geq 0$,
$$ \E\big[V(S_j)\, \mathbf 1\{N \geq j\}\big]
   \;=\; R\, \E\big[F\, \mathbf 1\{N = j\}\big]
   + \E\big[V(S_{j+1})\, \mathbf 1\{N \geq j + 1\}\big] - \PR(N > j) . $$
Summing over $j = 0, \ldots, n - 1$, canceling the telescoping terms, and
splitting $\E[V(S_n)\, \mathbf 1\{N \geq n\}] = R\, \E[F\, \mathbf 1\{N = n\}]
+ \E[V(S_n)\, \mathbf 1\{N > n\}]$, using
$\sum_{j=0}^{n-1} \PR(N > j) = \E[N \wedge n]$, yields
$$ V(p) \;=\; R\, \E[F\, \mathbf 1\{N \leq n\}] - \E[N \wedge n]
   + \E[V(S_n)\, \mathbf 1\{N > n\}] . $$
Since $0 \leq V \leq R$, the last term is at most $R\, \PR(N > n)$, which tends
to $0$ because $N < \infty$ almost surely; and the first two terms converge, by
monotone convergence as in Lemma \ref{lem:increasing}, to $R\, \E[F] - \E[N]$,
the expected net return of the policy. Hence the policy earns $V(p)$ and is optimal. \Halmos
\end{proof}

The finite-horizon problems have the same structure, and their thresholds bound
$p^*$ from below.

\begin{lemma}
\label{lem:finiten}
Let $V_n(p)$ be as in \eqref{eq:vn}: the maximal
expected net return when the current state is $p$ and at most $n$ further
samples may be taken. Then $V_n(p)$ is a nondecreasing, convex function of $p$.
Moreover, there is a nondecreasing sequence $p^*_1 \leq p^*_2 \leq \cdots$, with
$p^*_n \uparrow p^*$, such
that if the current state is $p$ and at most $n$ further samples may be taken,
then it is optimal to discard that population if $p < \al$; to sample from it if
$\al \leq p < p^*_n$; or to accept it if $p \geq p^*_n$.
\end{lemma}
\begin{proof}{Proof}
That $V_n$ is nondecreasing was shown in Lemma \ref{lem:increasing}, and that
it is convex was shown in the proof of Lemma \ref{lem:convex}. For $n \geq 1$, convexity of $V_{n-1}$ with $V_{n-1}(1) = R$ and
$V_{n-1}(0) = V_{n-1}(\al) \leq V_n(\al)$ gives
$\E[V_{n-1}(Y_p)] - 1 \leq pR + (1-p)V_{n-1}(\al) - 1 \leq
pR + (1-p)V_n(\al) - 1$; since $V_n$ is also nondecreasing and convex with
$V_n(0) = V_n(\al)$, $V_n(1) = R$, and
$0 < R\al \leq V_n(\al) \leq \max\{R\al, R - 1\} < R$, the proof of Theorem
\ref{thm:threshold} applied to \eqref{eq:vn} with $p_0 = b(V_n(\al)) < 1$
shows that $p^*_n = \min\{p \in [0, 1] : V_n(p) = Rp\}$ is attained in
$[\al, 1)$ and that the stated two-threshold form is optimal when at most $n$
samples remain.
Next, $p^*_n$ is nondecreasing in $n$.
Allowing one more sample cannot hurt, so $V_n \geq V_{n-1}$ pointwise, while
$V_m(p) \geq Rp$ for every $m$ and $p$. Hence if $V_n(p) = Rp$ then
$Rp \leq V_{n-1}(p) \leq V_n(p) = Rp$, so $V_{n-1}(p) = Rp$ as well: the accept
set $\{p : V_n(p) = Rp\}$ shrinks with $n$. Its minimum can only rise, so
$p^*_n \geq p^*_{n-1}$.

Finally, the same argument with $V$ in place of $V_n$ gives $p^*_n \leq p^*$, so
$\tilde p := \lim_{n \to \infty} p^*_n \leq p^*$. For every $n$ the accept region
$[p^*_n, 1]$ contains $\tilde p$, so $V_n(\tilde p) = R \tilde p$; letting
$n \to \infty$ and using $V_n \uparrow V$ from Lemma \ref{lem:increasing} gives
$V(\tilde p) = R \tilde p$, hence $\tilde p \geq p^*$. \Halmos
\end{proof}

Because any population with $p < \al$ is discarded immediately in favor of a
fresh population at $\al$, states relevant to deciding between sampling and
accepting lie in $[\al, 1]$, which is why part $(b)$ below restricts attention
to $p \geq \al$.

\begin{corollary}
\label{cor:pstar}
$(a)$ $p^* = \al$ if and only if
\begin{equation}
R\, \E[(\al - Y_{\al})^+] \;\leq\; 1,
\label{eq:c1}
\end{equation}
equivalently $R\al \geq R\, \E[\max\{Y_{\al}, \al\}] - 1$. That is, $p^* = \al$ if
and only if immediately accepting a population in state $\al$ is at least as good
as sampling it once and then accepting: the sampled population if it lands above
$\al$, a fresh one otherwise. Equivalently, sampling strictly improves on
immediate acceptance at $\al$ if and only if \eqref{eq:c1} fails; at equality
in \eqref{eq:c1} accepting and sampling are both optimal.

$(b)$ Suppose $p^* > \al$. If
\begin{equation}
R\, \E[(\al - Y_p)^+] \;\geq\; 1,
\label{eq:c2}
\end{equation}
equivalently $Rp \leq R\, \E[\max\{Y_p, \al\}] - 1$, then $p < p^*$. The set of
$p \geq \al$ satisfying \eqref{eq:c2} is a closed interval $[\al, \bar p\,]$,
and $\bar p < p^*$, so $\bar p$ is a strict lower bound on the threshold.
Without the proviso $p^* > \al$, the conclusion $p < p^*$ still holds under
\eqref{eq:c2} with strict inequality. When $p^* = \al$, however, no $p \geq \al$
satisfies \eqref{eq:c2} strictly, so the bound is vacuous in that case; the
strict form has content only when $p^* > \al$.
\end{corollary}

\begin{proof}{Proof}
Both equivalences follow from the option identity \eqref{eq:optionid},
$R\, \E[\max\{Y_p, \al\}] - 1 = Rp + R\, \E[(\al - Y_p)^+] - 1$.

$(a)$ By \eqref{eq:vn} with $n = 1$ and \eqref{eq:optionid},
$V_1(\al) = \max\{R\al,\, R\al + R\,\E[(\al - Y_{\al})^+] - 1\}$.

\emph{Only if.} If $p^* = \al$, then $R\al \leq V_1(\al) \leq V(\al) = R\al$
by Lemma \ref{lem:increasing}, so $V_1(\al) = R\al$, which gives
\eqref{eq:c1}.

\emph{If.} Suppose \eqref{eq:c1} holds, so that $V_1(\al) = R\al$. For
$p \geq \al$, Lemma \ref{lem:flat}$(c)$ and \eqref{eq:c1} give
$R\,\E[(\al - Y_p)^+] \leq R\,\E[(\al - Y_{\al})^+] \leq 1$, so the third term
of \eqref{eq:v1} is at most $Rp$ and it reduces to
$V_1(p) = \max\{Rp, R\al\} = Rp = V_0(p)$; for $p < \al$, Lemma
\ref{lem:flat}$(a)$ gives $V_1(p) = V_1(\al) = R\al = V_0(p)$. Thus
$V_1 = V_0$ on $[0, 1]$. Whenever $V_{n-1} = V_0$, the right-hand side of
\eqref{eq:vn} coincides with that for $n = 1$, giving $V_n = V_1 = V_0$; hence
$V_n = V_0$ for every $n \geq 0$ by induction, and $V_n \uparrow V$ from Lemma
\ref{lem:increasing} yields $V(p) = V_0(p) = R\max\{p, \al\}$ for all
$p \in [0, 1]$. In particular,
$V(\al) = R\al$ and $p^* = \al$.

$(b)$ Suppose $p^* > \al$, so $V(\al) > R\al$. Consider sampling a population in
state $p$ once and then accepting it if $Y_p \geq \al$, and otherwise
discarding it and continuing optimally from a fresh population, worth
$V(\al)$. Its value is displayed below, split into two parts: the value
$R\,\E[\max\{Y_p, \al\}] - 1$ of the simple accept-or-discard action, in which a
discard is followed by accepting a fresh population at once for $R\al$, and
the additional value $(V(\al) - R\al)\, \PR(Y_p < \al)$ of continuing optimally
after a discard instead:
\begin{align*}
R\,\E[\,Y_p\, \mathbf 1\{Y_p \geq \al\}\,] + V(\al)\, \PR(Y_p < \al) - 1
   &= R\,\E[\max\{Y_p, \al\}] - 1
      + \bigl( V(\al) - R\al \bigr)\, \PR(Y_p < \al) \\
   &> R\,\E[\max\{Y_p, \al\}] - 1 \;\geq\; Rp .
\end{align*}
Here the strict inequality uses $V(\al) > R\al$ together with
$\PR(Y_p < \al) > 0$, which \eqref{eq:c2} itself forces because
$\PR(Y_p < \al) = 0$ would give $\E[(\al - Y_p)^+] = 0$ and make \eqref{eq:c2}
read $0 \geq 1$, while the final inequality is \eqref{eq:c2} via the option
identity. Since $V(p)$ is at least the value of this policy,
$V(p) > Rp$ and $p < p^*$. The same conclusion holds under \eqref{eq:c2} with
strict inequality even without the proviso: the last comparison in the display
is then strict, and the middle one is not needed.

The map $p \mapsto \E[(\al - Y_p)^+]$ is nonincreasing by Lemma \ref{lem:flat}
and continuous. Indeed, writing $y_p = p f / h_p$ for the posterior as a function of the
observation, read as $0$ where $h_p = 0$ because both $h_p$ and $p f$ vanish
there, nonnegativity of $h_p$ gives $(\al - y_p)^+\, h_p = (\al\, h_p - p f)^+$,
and
substituting $h_p = p f + (1-p) g$ gives
\begin{equation}
\E[(\al - Y_p)^+] \;=\; \int (\al - y_p)^+\, h_p\, d\mu
   \;=\; \int (\al\, h_p - p f)^+\, d\mu
   \;=\; \int \big( (1-p)\al\, g - p(1-\al) f \big)^+ d\mu .
\label{eq:optint}
\end{equation}
Because $|u^+ - v^+| \leq |u - v|$ for all real $u, v$ and
$\int f\, d\mu = \int g\, d\mu = 1$, for any $p_1, p_2 \in [0, 1]$,
$$ \big|\, \E[(\al - Y_{p_1})^+] - \E[(\al - Y_{p_2})^+] \,\big|
   \;\leq\; |p_1 - p_2| \int \big(\al g + (1-\al) f\big)\, d\mu
   \;=\; |p_1 - p_2| , $$
so $p \mapsto \E[(\al - Y_p)^+]$ is $1$-Lipschitz and hence continuous on
$[0, 1]$. Moreover, writing the expression inside $(\cdot)^+$ in
\eqref{eq:optint} as $\al g - p\,(\al g + (1-\al) f)$, we have
$\al g + (1-\al) f > 0$ wherever that expression is positive; so for
$p_1 < p_2$ the integrand at $p_2$ is at most that at $p_1$ everywhere, and
strictly smaller on the set where the latter is positive, a set of positive
$\mu$-measure whenever the integral at $p_1$ is positive. Thus
$\E[(\al - Y_p)^+]$ is strictly decreasing in $p$ on the range where it is
positive.
When $p^* > \al$, \eqref{eq:c2} holds at $\al$ by part $(a)$, so on $[\al, 1]$
the set satisfying \eqref{eq:c2} is a closed interval $[\al, \bar p\,]$, where
$\bar p$ is the unique root in $[\al, 1)$ of $R\, \E[(\al - Y_p)^+] = 1$; and
the argument above gives $\bar p < p^*$. \Halmos
\end{proof}

Part $(a)$ is thus a checkable test for the proviso $p^* > \al$ that part $(b)$
requires: when \eqref{eq:c1} fails, $p^* > \al$ and the weak form of
\eqref{eq:c2} already gives $p < p^*$; when \eqref{eq:c1} holds,
$p^* = \al$ and only the strict form has content. The two parts are
complementary in this sense.

\begin{remark}
\label{rem:tv}
Condition \eqref{eq:c1} has a closed form in terms of $d_{\mathrm{TV}}(f, g)$.
Since $f$ and $g$ both integrate to $1$, $\int (g - f)\, d\mu = 0$, so
$\int (g - f)^+ \, d\mu = \int (f - g)^+ \, d\mu$, and adding the two via
$(g - f)^+ + (f - g)^+ = |f - g|$ gives
$\int (g - f)^+ \, d\mu = \frac{1}{2} \int |f - g| \, d\mu = d_{\mathrm{TV}}(f, g)$.
Setting $p = \al$ in \eqref{eq:optint} therefore yields
$$ \E[(\al - Y_{\al})^+] \;=\; \al(1-\al) \int (g - f)^+ \, d\mu
   \;=\; \al(1-\al)\, d_{\mathrm{TV}}(f, g) . $$
Hence
$p^* = \al$ if and only if $R\, \al(1-\al)\, d_{\mathrm{TV}}(f, g) \leq 1$:
sampling strictly improves on immediate acceptance if and only if the reward
exceeds the break-even value
$1/\{\al(1-\al)\, d_{\mathrm{TV}}(f, g)\}$, which is smallest at $\al = 1/2$ and
grows without bound as $\al \to 0$ or $\al \to 1$. At equality, accepting and
sampling are both optimal at $\al$.

Corollary \ref{cor:pstar} is also the first step of Lemma \ref{lem:finiten}. By
\eqref{eq:v1}, condition \eqref{eq:c1} says exactly that $p^*_1 = \al$, so part
$(a)$ reads: $p^* = \al$ if and only if $p^*_1 = \al$. When $p^* > \al$,
\eqref{eq:v1} and the strict monotonicity of $\E[(\al - Y_p)^+]$ give
$V_1(p) > Rp$ on $[\al, \bar p)$, so that
$\bar p \leq p^*_1 \leq p^*_n \uparrow p^*$. The finite-horizon thresholds thus
form a sequence of lower bounds increasing to $p^*$, the first of which is at
least $\bar p$; an upper bound is given in Theorem \ref{thm:threshold}.
\end{remark}

\begin{remark}
\label{rem:Rmono}
The threshold $p^*$ is nondecreasing in $R$. Write $V_R$ and $p^*(R)$ to show
the dependence, and let $0 < R_1 < R_2$. Every policy with finite expected
number of samples has value $R\,\E[F] - \E[N]$, so $V_R(p)/R$ is the supremum
over policies of $\E[F] - \E[N]/R$, which is nondecreasing in $R$ for each
policy; hence $V_{R_1}(p)/R_1 \leq V_{R_2}(p)/R_2$ for every $p$. Moreover
$V_R(p) \geq Rp$ always. If $V_{R_2}(p) = R_2 p$, then
$$ p \;\leq\; \frac{V_{R_1}(p)}{R_1} \;\leq\; \frac{V_{R_2}(p)}{R_2} \;=\; p , $$
so $V_{R_1}(p) = R_1 p$. The accept set $\{p : V_R(p) = Rp\}$ therefore shrinks
as $R$ grows, and its minimum $p^*(R)$ can only rise. Strict increase is not
claimed in general; in the examples of Figure \ref{fig:policy}(b), $p^*$
increases with $R$ once it leaves $\al$.
\end{remark}

\subsection{Optimality of never returning to a discarded population}
\label{sec:nr}

The scalar optimality equation \eqref{eq:opt}, together with
\eqref{eq:optalpha}, is a restart-in-$\al$ equation with three actions available
at each state: accept, at value $Rp$; discard, that is, restart with a fresh
population, at value $V(\al)$; or continue sampling, at cost $1$. It has the
shape of the restart equation \eqref{eq:restart},
with one extra action, the option to accept, and with \eqref{eq:optalpha} fixing
the value at the restart state as a functional of $V$ (compare Remark
\ref{rem:functional}). Restricting attention to policies that never
return to a discarded population is precisely the restriction to the single
restart state $\al$. Permitting returns gives the
\emph{multiple-restart-state problem}: the state is the multiset of posterior
probabilities of all populations sampled so far, and every retained population
is an available restart state. Section \ref{sec:nrnum} analyzes the smallest
nontrivial case, one retained population, analytically and by exact finite-state
dynamic programming.

We now prove that never returning to a discarded population is optimal from the
start of the problem among all policies, in three steps: a functional $\Phi$ of the
full state that dominates the unrestricted value everywhere (Lemma
\ref{lem:super}); the agreement $\Phi = V$ on every state with at most one
population above $\al$, the start included, which pins the unrestricted value
down there (Theorem \ref{thm:nr}); and the conclusion that the two-threshold
policy of Theorem \ref{thm:threshold}, which never returns, attains that value
and is therefore optimal among all policies (Corollary \ref{cor:nr}).

Write $\mathcal S$ for a finite multiset of posterior probabilities, one for
each population sampled so far, and $W(\mathcal S)$ for the supremum of the
expected net return from $\mathcal S$ over \emph{all} admissible
history-dependent, possibly randomized policies of Section \ref{sec:model},
returns included. Four actions are
available at $\mathcal S$: accept a population $p \in \mathcal S$, for $Rp$, and
stop; accept a fresh population, for $R\al$, and stop; sample a population
$p \in \mathcal S$, at cost $1$, replacing $p$ by $Y_p$; or sample a fresh
population, at cost $1$, adjoining $Y_{\al}$ to $\mathcal S$. There is no
discard action: a population is discarded by never being selected again, and it
costs nothing to leave it in $\mathcal S$. Every action other than accepting
therefore costs $1$, which is what makes the finite-horizon values below well
defined.

That permitting returns cannot raise the value is not obvious. A population at
or below $\al$ is no better than a fresh one by Lemma \ref{lem:flat}, so
retaining it cannot help. The difficulty is a policy that samples a population
to a state $p > \al$, retains it, and turns to another, holding the first as a
fallback. Such a reserve can have value (Section \ref{sec:nrnum}); what must be
shown is that building it never pays from a fresh start. The functional defined
below assigns each multiset a value that no action of the dynamic program can
increase in expectation, so it dominates the value of every policy.

The proof rests on a single functional. For $\mathcal S$ as above put
\begin{equation}
\Phi(\mathcal S) \;=\; V(\al) \;+\;
   \sum_{p \in \mathcal S \,:\, p > \al} \big[\, V(p) - V(\al) \,\big],
\label{eq:phi}
\end{equation}
the sum being over populations strictly above $\al$, counted with multiplicity.
In words: start from the value of a fresh population and credit each population
above $\al$ with the improvement its restart value offers over a fresh restart.
Because $V$ is nondecreasing by Lemma \ref{lem:increasing}, every summand is
nonnegative, so $\Phi(\mathcal S) \geq V(\al)$, with equality when no population
is above $\al$. It is convenient to write
\begin{align*}
u(p) &= [\, V(p) - V(\al) \,]^+ , \\
\Phi(\mathcal S) &= V(\al) + \sum_{p \in \mathcal S} u(p) ,
\end{align*}
the sum now over all of $\mathcal S$, since Lemma \ref{lem:flat}$(a)$ gives
$V(p) = V(\al)$ and hence $u(p) = 0$ for $p \leq \al$, while
$u(p) = V(p) - V(\al)$ for $p > \al$. Flatness also gives
\begin{equation}
\E[u(Y_p)] \;=\; \E[V(\max\{Y_p, \al\})] - V(\al) \;=\; \E[V(Y_p)] - V(\al) .
\label{eq:uY}
\end{equation}

\begin{lemma}
\label{lem:super}
$W(\mathcal S) \leq \Phi(\mathcal S)$ for every finite multiset $\mathcal S$.
\end{lemma}

\begin{proof}{Proof}
Let $\mathcal T$ denote the dynamic-programming operator of the unrestricted problem, so
that $\mathcal T\Psi(\mathcal S)$ is the maximum, over the four actions above, of the
immediate return plus the expected value of $\Psi$ at the resulting state. We claim $\mathcal T\Phi \leq \Phi$.
Each action gives one inequality, and each reduces to the scalar optimality
equation \eqref{eq:opt} applied to a single population.

\emph{Accept.} If $p \in \mathcal S$ has $p > \al$ then, by \eqref{eq:opt},
$Rp \leq V(p) = V(\al) + [V(p) - V(\al)] \leq \Phi(\mathcal S)$, the remaining
summands being nonnegative; if $p \leq \al$ then
$Rp \leq R\al \leq V(\al) \leq \Phi(\mathcal S)$ by \eqref{eq:optalpha}. The same
bound covers accepting a fresh population.

\emph{Sample $p \in \mathcal S$.} Replacing $p$ by $Y_p$ changes only the summand
$u(p)$, so by \eqref{eq:uY}
$$ \E\big[\Phi(\mathcal S \mbox{ with } p \to Y_p)\big] - 1
   \;=\; \Phi(\mathcal S) - u(p) + \E[u(Y_p)] - 1
   \;=\; \Phi(\mathcal S) + \E[V(Y_p)] - V(p) - 1
   \;\leq\; \Phi(\mathcal S). $$
The second equality uses $u(p) = V(p) - V(\al)$ when $p > \al$, and $u(p) = 0$
with $V(p) = V(\al)$ when $p \leq \al$; in both cases
$-u(p) - V(\al) = -V(p)$. The inequality is $\E[V(Y_p)] - 1 \leq V(p)$, which is
\eqref{eq:opt}.

\emph{Sample a fresh population.} Adjoining $Y_{\al}$ adds the summand
$u(Y_{\al})$, so by \eqref{eq:uY}
$$ \E\big[\Phi(\mathcal S \mbox{ with } Y_{\al} \mbox{ adjoined})\big] - 1
   \;=\; \Phi(\mathcal S) + \E[V(Y_{\al})] - V(\al) - 1
   \;\leq\; \Phi(\mathcal S), $$
by \eqref{eq:optalpha}. Note that it is the additivity of $\Phi$ across
populations that makes the other summands cancel here and in the previous case;
this is where the independence of the populations, assumed throughout, is used.

Hence $\mathcal T\Phi \leq \Phi$. Now let $W_n(\mathcal S)$ be the supremum of
expected net returns from $\mathcal S$ when at most $n$ samples may be taken.
Indexing any multiset of size $m \geq 0$ by its arrival-ordered tuple
$(p_1, \ldots, p_m) \in [0, 1]^m$, we prove by induction on $n \geq 0$ that
$W_0(\mathcal S) = R \max\{\max_{p \in \mathcal S} p, \al\}$, that
$W_{n+1} = \mathcal T W_n$ for every $n \geq 0$, and that for each $n \geq 0$
and $m \geq 0$, $W_n$ is Borel-measurable on $[0, 1]^m$ and attained from every
$\mathcal S$ by a single Borel-measurable $n$-sample backward-induction rule
$\pi_n^*$. At $n = 0$ no samples may be taken, so any policy must accept either
a retained population in $\mathcal S$ or a fresh one at $\al$; accepting the
earliest-indexed retained population achieving $\max_{1 \leq r \leq m} p_r$ when
that maximum exceeds $\al$, and the lowest-labeled fresh population otherwise,
defines a Borel-measurable rule attaining the continuous function
$W_0(\mathcal S) = R \max\{\max_{p \in \mathcal S} p, \al\}$. Suppose now that
the induction hypothesis holds at horizon $n \geq 0$, and fix
$\mathcal S = \{p_1, \ldots, p_m\}$. Under any admissible $(n + 1)$-sample
policy, the first decision either accepts a population at once, earning at most
$W_0(\mathcal S) \leq (\mathcal T W_n)(\mathcal S)$, or takes one paid sample
from some $p_r \in \mathcal S$ or a fresh population at $\al$, after which
posterior sufficiency from Section \ref{sec:model} and conditioning on that
first observation bound the remaining $n$-sample continuation by $W_n$ at the
updated multiset; taking the supremum over policies gives
$W_{n+1}(\mathcal S) \leq (\mathcal T W_n)(\mathcal S)$. Conversely, because
$W_n$ is nonnegative and Borel-measurable on $[0, 1]^m$ and $[0, 1]^{m+1}$ and
the Bayes map \eqref{eq:update} is Borel-measurable, Tonelli's theorem implies
that each of the $m + 2$ action-branch values at $\mathcal S$ in
$(\mathcal T W_n)(\mathcal S)$ is Borel-measurable on $[0, 1]^m$, and so is
their finite maximum $\mathcal T W_n$. Fix the deterministic priority order over
those $m + 2$ first actions: $(0)$ accept immediately to earn $W_0(\mathcal S)$,
$(r)$ sample retained population $p_r$, for $1 \leq r \leq m$, and after
observing $Y_{p_r}$ follow the Borel-measurable $n$-sample rule $\pi_n^*$ from
$\mathcal S$ with $p_r$ replaced by $Y_{p_r}$, or $(m + 1)$ sample the
lowest-labeled fresh population and after observing $Y_{\al}$ follow $\pi_n^*$
from $\mathcal S \cup \{Y_{\al}\}$. Each of these $m + 2$ composite
$(n + 1)$-sample rules is jointly measurable in the observations, hence
admissible, and achieves the corresponding branch of
$(\mathcal T W_n)(\mathcal S)$, giving
$W_{n+1}(\mathcal S) \geq (\mathcal T W_n)(\mathcal S)$ and
$W_{n+1} = \mathcal T W_n$; moreover, selecting the first action in
$\{0, \ldots, m + 1\}$ that attains $(\mathcal T W_n)(\mathcal S)$ is
Borel-measurable and defines $\pi_{n+1}^*$, completing the induction.

The accept inequality above gives $W_0 \leq \Phi$, and if $W_n \leq \Phi$ then,
$\mathcal T$ being monotone,
$W_{n+1} = \mathcal T W_n \leq \mathcal T \Phi \leq \Phi$; so
$W_n \leq \Phi$ for every $n$. Finally $W_n \uparrow W$, by the truncation
argument in the proof of Lemma \ref{lem:increasing}, which applies verbatim to
the unrestricted problem: a policy with a finite expected number of samples,
stopped after $n$ samples by accepting the best population then available,
earns at least its reward on the event that it has accepted by then, less the
samples taken up to that point. Since $W_n \leq \Phi$ for every $n$,
$W \leq \Phi$. \Halmos
\end{proof}

\begin{remark}
\label{rem:measurability}
Because the induction above selects at each finite-horizon stage among at most
$m + 2$ branches in a fixed deterministic tie-breaking order, attaining
$n$-sample policies are constructed explicitly without invoking a
measurable-selection theorem, while all infinite-horizon existence content is
carried by the scalar value function $V$ of Section \ref{sec:scalar} (Lemma
\ref{lem:increasing} and Theorem \ref{thm:threshold}; compare \citealt{ross},
and \citealt{bshreve} for general Borel-space dynamic programming).
\end{remark}

Returning to a retained population can have value only at states with two or
more populations above $\al$, and those states are never reached from a fresh
start under the two-threshold policy. The following makes this precise.

\begin{theorem}
\label{thm:nr}
Suppose at most one population is strictly above $\al$, and let
$q = \max\{\al,\ \max_{p \in \mathcal S} p\}$, the larger of $\al$ and the
greatest posterior in $\mathcal S$, taking $q = \al$ when $\mathcal S = \emptyset$.
Then $W(\mathcal S) = V(q)$; in particular $W(\emptyset) = V(\al)$ at the start.
\end{theorem}

\begin{proof}{Proof}
\emph{Upper bound.} If no population of $\mathcal S$ is above $\al$ then every
summand in \eqref{eq:phi} vanishes, so $\Phi(\mathcal S) = V(\al) = V(q)$. If
exactly one population is above $\al$, with posterior $p$, then $p = q$ and
$\Phi(\mathcal S) = V(\al) + [V(p) - V(\al)] = V(q)$. In both cases Lemma
\ref{lem:super} gives $W(\mathcal S) \leq \Phi(\mathcal S) = V(q)$.

\emph{Lower bound.} The following never-return policy is available in the
unrestricted problem: ignore every population of $\mathcal S$ except one at
state $q$, or draw a fresh population if $q = \al$, and thereafter follow the
two-threshold policy of Theorem \ref{thm:threshold} in Section \ref{sec:scalar},
never selecting a set-aside population again. This policy earns $V(q)$, so $W(\mathcal S) \geq V(q)$.

Combining, $W(\mathcal S) = V(q)$. At the start $\mathcal S = \emptyset$, so
$q = \al$ and $W(\emptyset) = V(\al)$. \Halmos
\end{proof}

\begin{corollary}
\label{cor:nr}
The two-threshold policy of Theorem \ref{thm:threshold} is optimal among all
policies for the unrestricted problem, whether or not returns to discarded
populations are permitted.
\end{corollary}

\begin{proof}{Proof}
The two-threshold policy never returns to a discarded population, so it is one
of the policies available in the unrestricted problem, and by Theorem
\ref{thm:threshold} it earns $V(\al)$ from the start. By Theorem \ref{thm:nr},
$V(\al) = W(\emptyset)$, the supremum of the expected net return over all
policies. The two-threshold policy therefore attains that supremum and is
optimal among all policies: no policy that returns to previously sampled
populations can achieve a higher expected net return from a fresh start, even
though alternative policies can tie at knife-edge posteriors such as $\al$.
Unrestricted optimality thus follows from equality of the two values at the
initial state alone, not from equality at every state. \Halmos
\end{proof}

Three observations clarify the scope of Theorem \ref{thm:nr}.

First, at any multiset $\mathcal S$ with
$q = \max\{\al,\, \max_{p \in \mathcal S} p\}$, ignoring all reserves to follow
the scalar rule from $q$ and applying Lemma \ref{lem:super} yield the general
sandwich
$$ V(q) \;\leq\; W(\mathcal S) \;\leq\; \Phi(\mathcal S) . $$
When at most one population exceeds $\al$, including at the fresh start,
$\Phi(\mathcal S) = V(q)$ forces equality. When two or more populations exceed
$\al$, $\Phi(\mathcal S)$ adds each extra candidate's surplus above $V(\al)$ and
can strictly exceed $V(q)$, so Theorem \ref{thm:nr} neither asserts
$W(\mathcal S) = V(q)$ nor claims that returning is always optimal there: in
Section \ref{sec:nrnum}, $W(\mathcal S) = V(q)$ still holds for small $R$,
whereas at larger $R$ two populations at $p > \al$ are worth strictly more than
one and returning to a reserve can be strictly optimal.

Second, the bound of Lemma \ref{lem:super} is tight there: equality holds in the
sampling step exactly when sampling is optimal at the population concerned.

Third, states with two or more populations above $\al$ are never reached under
the two-threshold policy from a fresh start. That policy samples the current
population while its state lies in $[\al, p^*)$ and discards it below $\al$; its
replacement, a fresh population, then sits at $\al$, not above it, so a second
population above $\al$ never arises. A suboptimal policy can create such a
state, but this cannot raise the value, since the bound
$W(\emptyset) \leq V(\al)$ covers every policy. The value of the unrestricted
problem at these states is not determined here, and is of interest in its own
right.

\subsection{Computing the optimal policy by simulation}
\label{sec:sim}

By Theorem \ref{thm:threshold} the optimal policy accepts a population once its
state reaches $p^*$, so $p^*$ may be approximated by evaluating the expected
return of threshold policies over a grid of thresholds. Recall the threshold policies $\pi_q$ for $q \in [\al, 1)$ defined before Lemma
\ref{lem:cycle}, whose action regions match those of Theorem
\ref{thm:threshold}: for discrete $f$ and $g$ the region boundaries are
attainable, so both the weak inequality at $\al$ and the use of exact lattice
states for $q$ matter (Remark \ref{rem:simboundary} in Appendix \ref{ec:simdetails}); in particular,
$\pi_{\al}$ accepts a fresh population immediately, since its sample region
$[\al, \al)$ is empty. Let $J(q)$ be the expected net return from the initial
state $\al$ when policy $\pi_q$ is used throughout. To determine
$J(q)$, recall that a cycle ends when a population is either discarded or
accepted. Supposing that we continue using policy $\pi_q$ even after a
population is accepted, so that the cycles are independent and identically
distributed, let $T(i)$ be the number of samples in cycle $i$ and write $T$ for
a generic cycle length, so that $\E[T] = \E[T(i)]$ for every $i$. Let $K$ be the
number of cycles until a population is first accepted, and
$N = \sum_{i=1}^K T(i)$ the total number of samples until acceptance. By Lemma
\ref{lem:cycle}, for every $q \in [\al, 1)$,
\begin{align*}
\PR(\mbox{a cycle ends in acceptance}) &> 0 , \\
\E[T] &< \infty .
\end{align*}
Thus $K$ is geometric with mean
$$ \E[K] \;=\; \frac{1}{\PR(\mbox{a cycle ends in acceptance})} , $$
and Wald's equation, applied as in the proof of Lemma \ref{lem:cycle}, gives
\begin{align*}
\E[N] &= \E[T]\, \E[K] \\
      &= \frac{\E[T]}{\PR(\mbox{a cycle ends in acceptance})} .
\end{align*}
Letting $F$ be the posterior probability that the accepted population is good
when using $\pi_q$, it follows that
$$ J(q) \;=\; R\, \E[F] - \frac{\E[T]}{\PR(\mbox{a cycle ends in acceptance})} . $$
We now show how we can use simulation to simultaneously estimate
$J(q_1), \ldots, J(q_G)$, where $q_1 < q_2 < \cdots < q_G$. We simulate
successive cycles, where a cycle is simulated as follows.

\begin{itemize}
\item Generate $U \sim \mathrm{Unif}(0, 1)$ independently. If $U < \al$, the
random variables $X_n,\, n \geq 1$, below are drawn i.i.d.\ from density $f$; if
$U \geq \al$, they are drawn i.i.d.\ from density $g$.

\item Starting in state $\al$, take $X_1, X_2, \ldots$ to be the successive
sampled values from the initial population, and let $S_1, S_2, \ldots$ be the
successive states based on these values; that is, with $S_0 = \al$,
$$ S_n \;=\; \frac{S_{n-1} f(X_n)}{S_{n-1} f(X_n) + (1 - S_{n-1}) g(X_n)} . $$
This matches \eqref{eq:update}: while $S_{n-1} \in [\al, q_G) \subset (0, 1)$,
both $S_{n-1}$ and $1 - S_{n-1}$ are strictly positive, so the denominator is
strictly positive almost surely under either $f$ or $g$ by Lemma \ref{lem:lr},
and if $g(X_n) = 0 < f(X_n)$ then $S_n = 1 \geq q_G$ terminates the cycle at
step $n$ below.

\item Generate the $X_n$ in sequence, stopping as soon as the state of the
initial population lies outside the interval $[\al, q_G)$. Note that the test
includes $S_0 = \al$ itself, so a cycle may end at step zero, which is exactly
what $\pi_q$ prescribes when $q = \al$.

\item For $j = 1, \ldots, G$, let $T_j$ be the number of $X_n$ generated until
the state first lies outside the interval $[\al, q_j)$, let $F_j = S_{T_j}$ be
that first outside state, and let $I_j = \mathbf 1\{F_j \geq q_j\}$. Note that
$T_j \leq T_{j+1}$ and $I_j \geq I_{j+1}$.

\item Repeat the preceding $M$ times, letting $T_j^{(m)}, F_j^{(m)}, I_j^{(m)},\,
m = 1, \ldots, M$, be the successive values of $T_j, F_j$, and $I_j$, and take
$$ \widehat{J}(q_j) \;=\;
   R\, \frac{\sum_{m=1}^M F_j^{(m)} I_j^{(m)}}{\sum_{m=1}^M I_j^{(m)}}
   \;-\; \frac{\sum_{m=1}^M T_j^{(m)}}{\sum_{m=1}^M I_j^{(m)}} $$
as the estimated value of $J(q_j),\, j = 1, \ldots, G$. This fixed-$M$ ratio
estimator is defined when $\sum_{m=1}^M I_j^{(m)} > 0$. With
$n_j = \lceil (\logit q_j - \logit \al)/c \rceil$, the event that no cycle ends
in acceptance at threshold $q_j$ has probability at most
$(1 - \al \eta_f^{\,n_j})^M$ by Lemma \ref{lem:cycle}$(b)$, exponentially small
in $M$, and does not affect the asymptotic bias and variance formulas below;
any fixed value may be assigned to the estimator on that event.
\end{itemize}

Because the grid is nested, one set of cycles serves every $q_j$, and the common
random numbers typically reduce the variability of the differences
$\widehat{J}(q_j) - \widehat{J}(q_{j'})$ relative to the levels.
They do not, however, force the estimates to be monotone in $j$, although
$T_j$ is monotone by construction. Both terms of $\widehat J(q_j)$ are ratio
estimators: consistent, but biased at finite $M$, with bias of order $1/M$.
Writing, for one cycle at threshold $q_j$, $T$ for its length and $I$ for the
indicator that it ends in acceptance, put $\mu_T = \E[T]$,
$\mu_I = \E[I] = \PR(\mbox{a cycle ends in acceptance})$, $r = \mu_T/\mu_I$,
$\si_T^2 = \mathrm{var}(T)$, $\si_I^2 = \mathrm{var}(I) = \mu_I(1-\mu_I)$, and
$\si_{TI} = \mathrm{cov}(T, I)$, and write $\bar T$, $\bar I$ for the averages
over the $M$ cycles. These moments are finite because the cycle length has
geometrically decaying tails by Lemma \ref{lem:cycle}$(a)$, which supplies the
second moments the delta method needs. It gives
\begin{equation}
\begin{aligned}
\mathrm{bias}\Big( \frac{\bar T}{\bar I} \Big) &\approx
   \frac{r \si_I^2 - \si_{TI}}{M \mu_I^2}, \\
\mathrm{var}\Big( \frac{\bar T}{\bar I} \Big) &\approx
   \frac{\si_T^2 - 2 r \si_{TI} + r^2 \si_I^2}{M \mu_I^2},
\end{aligned}
\label{eq:delta}
\end{equation}
from which asymptotic delta-method confidence intervals for the cost ratio
$\bar T/\bar I$ may be formed. When the overshoot posterior $F$ upon acceptance
is random, forming an asymptotic interval for $\widehat J(q_j)$ itself applies
the joint delta method to $(\overline{FI}, \bar I, \bar T)$ (Appendix \ref{ec:simdetails}), reducing directly to
\eqref{eq:delta} whenever $F$ is deterministic on acceptance as in Section
\ref{sec:estimator}.

\subsection{Two-sided monotone bounds and other computational routes}
\label{sec:lp}

Finite-horizon approximation from $V_0(p) = R\max\{p, \al\}$ gives monotone
lower bounds $V_n \uparrow V$ (Lemma \ref{lem:increasing}) and
$p^*_n \uparrow p^*$ (Lemma \ref{lem:finiten}). We now construct matching
monotone upper sequences for both $V$ and $p^*$, without discounting, by
adapting the upper/lower dynamic-programming principle of \citet{kd} to the
recursion \eqref{eq:vn}.

\emph{An explicit upper bound for $p^*$ and a geometric tail bound.} Recall from
Theorem \ref{thm:threshold} the nondecreasing map $b(v) = \max\{v/R,\, 1 - 1/v\}$
for $v > 0$, and put $\bar v = \max\{R\al,\, R-1\}$. Notice that
$\bar v^2 - R\bar v + R$ equals $1 > 0$ when $\bar v = R - 1$ and equals
$R[1 - R\al(1 - \al)] > R(1 - \al) > 0$ when $\bar v = R\al > R - 1$, so
$\bar v / R > 1 - 1/\bar v$ always and
$b(\bar v) = \bar v / R = \max\{\al,\, 1 - 1/R\}$. By
\eqref{eq:opt}--\eqref{eq:optalpha}, $R\al \leq V(\al) \leq \bar v < R$, so
Theorem \ref{thm:threshold} gives
$$ p^* \;\leq\; b(V(\al)) \;\leq\; b(\bar v) \;=\; \frac{\bar v}{R}
   \;=\; \max\Big\{\al,\; 1 - \frac{1}{R}\Big\} \;=:\; \bar q \;<\; 1 , $$
a bound that does not require $V(\al)$. Next, choose $c > 0$ and $\eta_f > 0$
as in Remark \ref{rem:finite}, so that under density $f$ one has
$\PR(\log\{f(X)/g(X)\} > c) \geq \eta_f$, and put
\begin{align*}
\eta_0 &= \al\, \eta_f, \\
m &= \max\big\{1,\, \lceil (\logit \bar q - \logit \al)/c \rceil\big\}, \\
\rho &= 1 - \eta_0^{\,m} .
\end{align*}
Let $N$ be the number of samples taken by the two-threshold policy of Theorem
\ref{thm:threshold}. Whenever it samples, the active posterior lies in
$[\al, p^*) \subseteq [\al, \bar q)$, so by the $m$-step upward-run argument
of Remark \ref{rem:finite} and Lemma \ref{lem:cycle}$(b)$, each block of $m$
steps ends in acceptance at or before the end of the block with conditional
probability at least $\eta_0^{\,m} = 1 - \rho$, whatever the past. Iterating
over successive blocks gives $\PR(N > rm) \leq \rho^r$, and hence
\begin{equation}
\PR(N > n) \;\leq\; \rho^{\lfloor n/m \rfloor} ,
\label{eq:Ntail}
\end{equation}
from every initial state, a population below $\al$ being discarded at no cost
before sampling begins. Because the terminal reward never exceeds $R$, truncating the optimal policy
after $n$ samples yields
$V(p) - V_n(p) \leq R\,\PR(N > n)$, and hence the a priori bracket
\begin{equation}
\begin{gathered}
V_n(p) \;\leq\; V(p) \;\leq\; V_n(p) + \varepsilon_n , \\
\varepsilon_n \;=\; R\, \rho^{\lfloor n/m \rfloor} .
\end{gathered}
\label{eq:bracket}
\end{equation}

Although \eqref{eq:bracket} converges as $n \to \infty$, adding the positive
constant $\varepsilon_n$ lifts $V_n + \varepsilon_n$ strictly above $Rp$
everywhere, so \eqref{eq:bracket} yields no convergent upper bound for $p^*$:
evaluating $b(\cdot)$ at an upper bound $U$ for $V(\al)$ converges only to
$b(V(\al))$, which in general strictly exceeds $p^*$, and $\varepsilon_n$ can
be conservative in practice. In the discounted index problem, \citet{kd} obtain
tight a posteriori brackets by iterating the Bellman operator from a
deterministic reward ceiling as well as from a suboptimal floor. The same idea
succeeds here without discounting when applied to the horizon operator of
\eqref{eq:vn}. Set $U_0(p) = R$ for all $p \in [0, 1]$, corresponding to a
terminal reward of $R$ if $n$ samples are exhausted without prior acceptance,
and for $n \geq 1$ define
\begin{equation}
\begin{aligned}
U_n(p) &= \max\{\, Rp,\; U_n(\al),\; \E[U_{n-1}(Y_p)] - 1 \,\}, \\
U_n(\al) &= \max\{\, R\al,\; \E[U_{n-1}(Y_\al)] - 1 \,\}.
\end{aligned}
\label{eq:un}
\end{equation}
Writing the discard term through $U_n(\al)$ rather than $U_{n-1}(\al)$ prevents
a zero-cost discard loop at the ceiling $R$ (compare Remark
\ref{rem:functional}): every non-accepting step incurs the unit sampling cost,
so $U_1(\al) = \max\{R\al, R-1\} = \bar v < R$ and
$U_1(p) = \max\{Rp, \bar v\} \leq U_0(p)$.

\begin{proposition}
\label{prop:upper}
Let $U_n$ be defined by \eqref{eq:un} with $U_0 \equiv R$, and let
$\|w\|_\infty = \sup_{p \in [0,1]} |w(p)|$.
\begin{enumerate}
\item[$(a)$] For each $n \geq 1$, $U_n$ is constant on $[0, \al]$,
nondecreasing and convex on $[0, 1]$, with $U_n(1) = R$ and
$V_n(p) \leq V(p) \leq U_{n+1}(p) \leq U_n(p)$ for all $p \in [0, 1]$.
Moreover, $U_n \downarrow V$ uniformly on $[0, 1]$, with
\begin{equation}
0 \;\leq\; U_n(p) - V_n(p) \;\leq\;
\min\Big\{\, \frac{R^2 (1-\al)^2}{n},\;
R(1-\al)\, \rho^{\lfloor (n-1)/m \rfloor} \,\Big\}
\qquad (p \in [0, 1],\; n \geq 1).
\label{eq:ubracket}
\end{equation}
\item[$(b)$] For each $n \geq 1$, let
$q^*_n = \min\{p \in [0, 1] : U_n(p) = Rp\}$. Then $q^*_n$ is well defined,
the optimal $n$-horizon policy for $U_n$ discards below $\al$, samples on
$[\al, q^*_n)$, and accepts on $[q^*_n, 1]$, and
$$ \al \;\leq\; p^*_n \;\leq\; p^* \;\leq\; q^*_{n+1} \;\leq\; q^*_n
   \;\leq\; q^*_1 \;=\; \frac{\bar v}{R} \;=\; \bar q \;<\; 1 . $$
Moreover, $q^*_n \downarrow p^*$ as $n \to \infty$, with the a posteriori
threshold bound
\begin{equation}
0 \;\leq\; q^*_n - p^* \;\leq\;
\max\Big\{\, 1 - p^*,\; \frac{1}{R} \,\Big\}\, \|U_{n-1} - V_{n-1}\|_\infty
\qquad (n \geq 1).
\label{eq:qstarbound}
\end{equation}
\end{enumerate}
\end{proposition}

\begin{proof}{Proof}
$(a)$ Write $\widehat{\mathcal T}$ for the one-step operator mapping $U_{n-1}$
to $U_n$ in \eqref{eq:un} and $V_{n-1}$ to $V_n$ in \eqref{eq:vn}. By Lemma
\ref{lem:stinc}, $\widehat{\mathcal T}$ preserves nondecreasing functions and
is order-preserving, so $w_1 \leq w_2$ implies $\widehat{\mathcal T} w_1 \leq
\widehat{\mathcal T} w_2$, with $\widehat{\mathcal T} V = V$. Since $U_0 \equiv R$
is nondecreasing and $V \leq U_1 \leq U_0$, induction gives that each $U_n$ is
nondecreasing and $V_n \leq V \leq U_{n+1} \leq U_n$. For $n \geq 1$, $U_n$ is
constant on $[0, \al]$ by the argument of Lemma \ref{lem:flat}$(a)$, and
$U_n(1) = \max\{R, U_n(\al), R - 1\} = R$ because $Y_1 = 1$ almost surely and
$U_n(\al) \leq \bar v < R$.

For convexity of $U_n$, the case $n = 0$ is immediate from $U_0 \equiv R$. For
$n \geq 1$, modify the $n$-sample never-return problem in the proof of Lemma
\ref{lem:convex} only by awarding deterministic terminal reward $U_0 \equiv R$
whenever all $n$ samples are used without prior acceptance, while pre-horizon
acceptance still earns $R$ if the accepted population is good and $0$ if it is
bad. Over the corresponding class $\widetilde{\mathcal C}_n$ of admissible,
possibly independently randomized, observation-history rules that never discard
an unsampled fresh population, induction on $n$ from \eqref{eq:un} gives
$U_n(p) = \sup_{\pi \in \widetilde{\mathcal C}_n} U_n^{\pi}(p)$ on $[0, 1]$.
Under each fixed $\pi \in \widetilde{\mathcal C}_n$, conditioning on the
current population's type shows as in Lemma \ref{lem:convex} that the expected
net return $U_n^{\pi}(p)$ is affine in $p$, since the deterministic
horizon-exhaustion reward $R$ also does not depend on $p$; hence $U_n$ is
convex on $[0, 1]$. The convergence bounds in \eqref{eq:ubracket} are
established after verifying the threshold structure in $(b)$.

$(b)$ At $n = 1$, $U_1(p) = \max\{Rp, \bar v\}$ equals $Rp$ if and only if
$p \geq \bar v / R$, so $q^*_1 = \bar v / R = \max\{\al, 1 - 1/R\} = \bar q < 1$. Because
$Rp \leq V(p) \leq U_{n+1}(p) \leq U_n(p)$, the equality $U_n(p) = Rp$ forces
$U_{n+1}(p) = V(p) = Rp$; thus the accept sets expand with $n$,
$$ [q^*_1, 1] \;\subseteq\; \{p : U_n(p) = Rp\} \;\subseteq\;
   \{p : U_{n+1}(p) = Rp\} \;\subseteq\; [p^*, 1] \;\subseteq\; [\al, 1] . $$
Since $U_n$ is convex on $[0, 1]$ with $U_n(1) = R$, it is continuous on
$(0, 1)$, so $q^*_n := \min\{p : U_n(p) = Rp\}$ is attained in $[\al, q^*_1]$
and convexity between $q^*_n$ and $1$ gives $\{p : U_n(p) = Rp\} = [q^*_n, 1]$,
with $p^* \leq q^*_{n+1} \leq q^*_n \leq q^*_1 = \bar q < 1$. Moreover, if
$q^*_n > \al$ then $U_n(\al) > R\al$, so \eqref{eq:un} gives
$U_n(\al) = \E[U_{n-1}(Y_\al)] - 1 \leq \E[U_{n-1}(Y_p)] - 1$ for every
$p \in [\al, q^*_n)$ by Lemma \ref{lem:stinc} and monotonicity of $U_{n-1}$,
while $U_n(p) > Rp$; hence the sample branch attains $U_n(p)$ on
$[\al, q^*_n)$, and backward induction confirms that the stated two-threshold
rule $\pi^{(n)}$, using threshold $q^*_k$ when $k \in \{1, \ldots, n\}$ samples
remain, attains $U_n$ in the $n$-sample problem with terminal reward
$U_0 \equiv R$.

We now prove \eqref{eq:ubracket}. Fix $n \geq 1$ and initial state $p$, let
$N \in \{0, 1, \ldots, n\}$ be the number of samples $\pi^{(n)}$ takes, and let
$F$ be the posterior of the population accepted on $\{N < n\}$ and $S_n$ the
state if $N = n$. Backward induction along $\pi^{(n)}$ gives
$$ U_n(p) \;=\; R\,\E_{\pi^{(n)}}[F\,\mathbf 1\{N < n\}]
   + R\,\PR_{\pi^{(n)}}(N = n) - \E_{\pi^{(n)}}[N] , $$
whereas applying the same decisions in the $V_n$-problem and accepting the
better of $S_n$ and a fresh population if $N = n$, worth
$R\max\{S_n, \al\} \geq R\al$, is feasible for $V_n$, so
$$ V_n(p) \;\geq\; R\,\E_{\pi^{(n)}}[F\,\mathbf 1\{N < n\}]
   + R\,\E_{\pi^{(n)}}[\max\{S_n, \al\}\,\mathbf 1\{N = n\}]
   - \E_{\pi^{(n)}}[N] . $$
Subtracting the second display from the first gives
$$ 0 \;\leq\; U_n(p) - V_n(p) \;\leq\; R(1-\al)\, \PR_{\pi^{(n)}}(N = n) . $$
First, because every sample costs $1$ and the gross reward in $U_n$ never
exceeds $R$, $R\al \leq V_n(p) \leq U_n(p) \leq R - \E_{\pi^{(n)}}[N]$, so
$\E_{\pi^{(n)}}[N] \leq R(1-\al)$ and Markov's inequality gives
$\PR_{\pi^{(n)}}(N = n) \leq \E_{\pi^{(n)}}[N]/n \leq R(1-\al)/n$. Second, at
every step before horizon $0$, when $k \geq 1$ samples remain, $\pi^{(n)}$
samples only when the active population lies in $[\al, q^*_k) \subseteq
[\al, \bar q)$, so over the first $n - 1$ steps each block of $m$ steps leads
to acceptance with conditional probability at least $\eta_0^{\,m} = 1 - \rho$
just as in \eqref{eq:Ntail}, giving
$\PR_{\pi^{(n)}}(N = n) \leq \rho^{\lfloor (n-1)/m \rfloor}$. Combining the two
estimates proves \eqref{eq:ubracket}, and therefore $U_n \downarrow V$
uniformly.

Finally, to establish \eqref{eq:qstarbound} and $q^*_n \downarrow p^*$, let
$\mathcal C_n^{(1)} \subseteq \mathcal C_n$ for $n \geq 1$ be the subset of
rules in the proof of Lemma \ref{lem:convex} whose first action samples the
current population. That first sample incurs cost $1$ and updates the state to
$Y_p$, after which $n - 1$ samples remain and any $(n-1)$-sample continuation
rule, including discarding that now-sampled population or choosing between it
and a fresh one when $n = 1$, is available in $\mathcal C_n^{(1)}$; conditioning
on the first observation as in Lemma \ref{lem:convex} therefore gives
$\E[V_{n-1}(Y_p)] - 1 = \sup_{\pi \in \mathcal C_n^{(1)}} V_n^{\pi}(p)$ on
$[0, 1]$, which is convex as a supremum of affine functions of $p$. Letting
$n \to \infty$ via $V_{n-1} \uparrow V$ from Lemma \ref{lem:increasing} and
monotone convergence shows that $p \mapsto \E[V(Y_p)] - 1$ and hence the
sampling-indifference function $d(p) = \E[V(Y_p)] - 1 - Rp$ are convex on
$[0, 1]$, with $d(p^*) \leq V(p^*) - Rp^* = 0$ and
$d(1) = V(1) - 1 - R = -1$. For any $p \in (p^*, 1]$, writing
$p = (1-\lambda) p^* + \lambda$ with $\lambda = (p - p^*)/(1 - p^*)$ yields
$$ \E[V(Y_p)] - 1 - Rp \;=\; d(p) \;\leq\; (1-\lambda) d(p^*) + \lambda d(1)
   \;\leq\; -\frac{p - p^*}{1 - p^*} , $$
while $V(\al) - Rp \leq V(p^*) - Rp = -R(p - p^*)$. Put
$e_{n-1} = \|U_{n-1} - V_{n-1}\|_\infty$, which satisfies
$\|U_{n-1} - V\|_\infty \leq e_{n-1}$ since $V_{n-1} \leq V \leq U_{n-1}$
pointwise on $[0, 1]$ by part $(a)$, and note from \eqref{eq:optalpha} and
\eqref{eq:un} that
$U_n(\al) - V(\al) \leq \E[U_{n-1}(Y_\al) - V(Y_\al)] \leq e_{n-1}$. Thus,
for every $p \in (p^*, 1]$,
\begin{align*}
\E[U_{n-1}(Y_p)] - 1 - Rp &\leq -\frac{p - p^*}{1 - p^*} + e_{n-1}, \\
U_n(\al) - Rp &\leq -R(p - p^*) + e_{n-1} .
\end{align*}
Set $\hat p = p^* + \max\{1 - p^*,\, 1/R\}\, e_{n-1}$. If $e_{n-1} = 0$
then $U_{n-1} = V$, so $U_n = V$ and $q^*_n = p^*$. If $e_{n-1} > 0$ and
$\hat p \leq 1$, both right-hand sides above are nonpositive at $p = \hat p$,
so $U_n(\hat p) = R\hat p$ and $q^*_n \leq \hat p$; if instead $\hat p > 1$,
then $q^*_n < 1 < \hat p$. Thus $q^*_n \leq \hat p$ in all cases, proving
\eqref{eq:qstarbound}, and \eqref{eq:ubracket} gives $q^*_n \downarrow p^*$. \Halmos
\end{proof}

Note that for $n \geq 2$, both $U_{n-1}$ and $V_{n-1}$ are constant on
$[0, \al]$ and equal to $Rp$ on $[\bar q, 1]$ since $q^*_{n-1} \leq \bar q$,
so $\|U_{n-1} - V_{n-1}\|_\infty = \sup_{p \in [\al, \bar q)}
[U_{n-1}(p) - V_{n-1}(p)]$: the active computation is confined to the compact
band $[\al, \bar q)$. As in \citet{kd}, one may therefore iterate $V_n$ and
$U_n$ simultaneously and stop as soon as the observed a posteriori widths
$\|U_n - V_n\|_\infty$ and $q^*_n - p^*_n$ fall below a prescribed tolerance,
or as soon as the value brackets of competing actions cease to overlap.

When $V_n$ and $U_n$ are evaluated on a discrete lattice, as in Section
\ref{sec:num2}, all quantities at rational lattice states are exact. On a
continuous state space discretized to a grid, Remark \ref{rem:gridbracket} in
Section \ref{sec:normal} shows how to combine $(V_n, U_n)$ with downward and
upward transition rounding so that the computed brackets remain rigorous on the
continuum uniformly in $n$. For the discounted index problem
\eqref{eq:restart}--\eqref{eq:kv}, contraction-based successive approximation
and state truncation of \citet{kd} apply directly on countable state spaces,
though they are unnecessary for implementing Corollary \ref{cor:greedy}, which
compares posterior probabilities directly. A third route for Problem 2 is
linear programming, which on general state spaces requires either discretization
or an occupation-measure formulation; we do not pursue it here.

\section{Numerical Illustrations}
\label{sec:numerics}

Throughout this section the Bernoulli case is good $= \mathrm{Bern}(0.7)$,
bad $= \mathrm{Bern}(0.3)$, $\al = 1/2$, with unit sampling cost and,
unless stated otherwise, $R = 20$. Because the two success probabilities sum to
$1$ and $\al = 1/2$, the posterior probability depends on the data only through
the
net count $d = (\mbox{successes}) - (\mbox{failures})$, with
$$ p(d) = \frac{\kappa^d}{\kappa^d + 1}, $$
for $\kappa = 7/3$, so that every exact Bernoulli quantity starting from $\al$
below is computed on a one-dimensional integer lattice. Although the net-count lattice is countable, the dynamic programs on it reduce
without spatial truncation error to a small finite set of states. Any count
$d \leq 0$ has $p(d) \leq \al$ and collapses to the restart state $d = 0$. Above
$0$, because every value function is bounded by $R$, any action taking at least
one further sample earns at most $R - 1$, so immediate acceptance is optimal
whenever $p(d) \geq \bar q = \max\{\al, 1 - 1/R\}$; at $\al = 1/2$,
$p(d) \geq 1 - 1/R$ is $\kappa^d \geq R - 1$, which holds for all
$d \geq D_{\max}(R) := \lceil \log\max\{1, R-1\}/\log\kappa \rceil$, with
$D_{\max}(R) = 0$ for $R \leq 2$. Where a
smaller cap $D < D_{\max}(R)$ is imposed, pinning boundary states $d > D$ below
to immediate acceptance and above to $R$ after \citet{kd} supplies certified
finite-state lower and upper brackets.

\subsection{Problem 2: the two thresholds}
\label{sec:num2}

\begin{figure}[htbp]
\centering
\includegraphics[width=\textwidth]{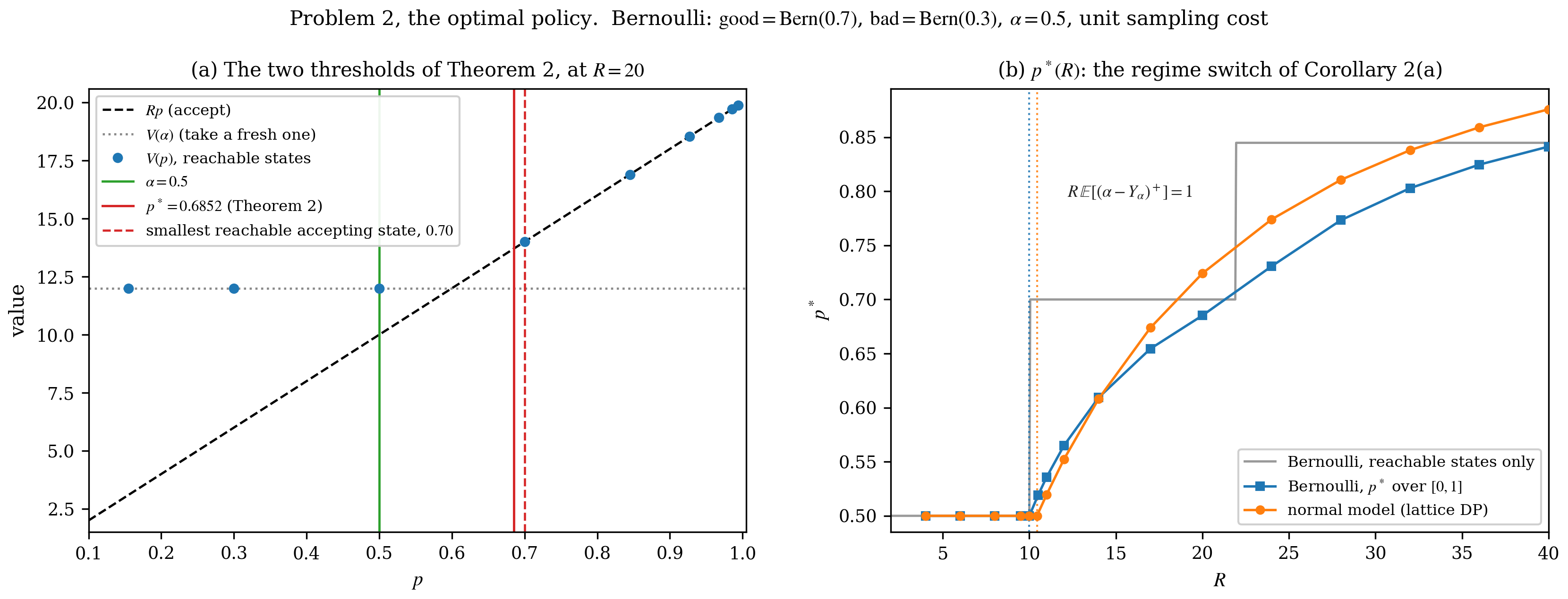}
\caption{Problem 2, the optimal policy. (a) The Bernoulli value function on the
reachable states, against $Rp$ and $V(\al)$: the solid vertical line marks the
threshold $p^* = 37/54$ of Theorem \ref{thm:threshold}, the dashed line the
smallest reachable accepting state $p(1) = 0.70$, and the third line $\al$. (b)
The accept threshold $p^*$ against the reward $R$, for the Bernoulli and normal
models, computed numerically; Corollary \ref{cor:pstar}$(a)$ locates the regime
switch from $p^* = \al$, and Remark \ref{rem:Rmono} shows the curves are
nondecreasing. The grey step function is the reachable-state approximation of
Section \ref{sec:num2}.}
\label{fig:policy}
\end{figure}

Here $V(\al) = 12$. Under the optimal policy, which accepts after one net
success and discards after one net failure, a cycle consists of one sample and ends in
acceptance with probability
$$ \tfrac12 (0.7) + \tfrac12 (0.3) \;=\; \tfrac12 , $$
so the expected number of cycles, and of samples, is $2$, and an accepted
population sits at posterior $0.7$. Therefore
$V(\al) = 20 \cdot 0.7 - 2 = 12$. From an arbitrary $p$ the states reachable by Bayes updating form a single
coset $\{p\,\kappa^d/(p\,\kappa^d + 1 - p)\}$ of the log-odds lattice, and the
value at $p$ is determined by the optimality equation along that coset together
with the value at the restart state $V(\al)$ already computed. The threshold can be
found exactly. Let $s(p) = \PR(\mbox{success} \mid p) = 0.3 + 0.4p$. Near the
candidate threshold, a success leads to acceptance and a failure to a discard;
the posterior after a success is $0.7p/s(p)$, so the value of sampling once is
$$ s(p)\, R\, \frac{0.7p}{s(p)} + [1 - s(p)]\, V(\al) - 1
   \;=\; 0.7Rp + (0.7 - 0.4p)\, V(\al) - 1 . $$
Equating this to the value $Rp$ of immediate acceptance gives
$$ p \;=\; \frac{0.7\, V(\al) - 1}{0.3R + 0.4\, V(\al)} , $$
and at $R = 20$, $V(\al) = 12$,
$$ p^* \;=\; \frac{7.4}{10.8} \;=\; \frac{37}{54} \;=\; 0.685185\ldots . $$
The action regions assumed in this calculation hold: at $p = 37/54$ the
successor posteriors are
\begin{align*}
p_+ &= \tfrac{259}{310} \approx 0.83548 \;>\; p^* , \\
p_- &= \tfrac{111}{230} \approx 0.48261 \;<\; \al ,
\end{align*}
so a success does lead to acceptance and a failure to a discard. A population started at $\al$, however, only ever visits the lattice
$\{p(d)\}$, whose smallest point at or above $p^*$ is $p(1) = 0.70$. The optimal
policy is therefore ``accept after one net success'' either way, and the two
numbers never disagree about an action. But $0.70$ is the smallest
\emph{reachable} accepting state, not the threshold of Theorem
\ref{thm:threshold}. Figure \ref{fig:policy}(a) marks both.

Figure \ref{fig:policy}(b) illustrates Corollary \ref{cor:pstar}$(a)$, which
identifies the regime switch; the rest of each curve is computed numerically.
Here
$\E[(\al - Y_{\al})^+] = 0.1$, so \eqref{eq:c1} predicts the switch away from
$p^* = \al$ at $R = 10$; the computed $p^*$ equals $\al$ at $R = 10$ and equals
$\tfrac{299}{558} = 0.535842\ldots$ at $R = 11$, the fraction coming from the
same indifference equation as $\tfrac{37}{54}$ above, now with $V(\al) = 5.7$:
$p = (0.7 \cdot 5.7 - 1)/(0.3 \cdot 11 + 0.4 \cdot 5.7) = 2.99/5.58 = 299/558$.
Here $V(\al) = 5.7$ solves $V(\al) = \tfrac12 (11 \cdot 0.7) + \tfrac12 V(\al) - 1$,
and the successor posteriors $0.729$ and $0.331$ again lie in the accept and
discard regions. The values $37/54$ and $299/558$ are exact rational results;
the Gaussian threshold $0.7241$ of Section \ref{sec:normal} and the simulation
estimates of Section \ref{sec:estimator} are numerical approximations.
The switch is located exactly where the corollary puts
it. Note that $R = 10$ is the knife-edge case of Corollary \ref{cor:pstar}$(b)$,
the one regime in which the weak form of \eqref{eq:c2} is not enough. At
$R = 20$ the lower bound of Corollary \ref{cor:pstar}$(b)$ is $\bar p = 0.6$ and
the upper bound of Theorem \ref{thm:threshold} is $b(V(\al)) = 11/12 \approx 0.917$,
against $p^* = 37/54 \approx 0.685$.

Proposition \ref{prop:upper} closes both value and threshold gaps rapidly
without using the closed-form solution. Here
$D_{\max}(20) = 4$, so the lattice calculation involves only the five states
$d \in \{0, 1, 2, 3, 4\}$. At horizon $n = 25$, where the a priori tail term
in \eqref{eq:bracket} is still $\varepsilon_{25} = 18.27$, with $m = 4$ and
$\rho = 1 - 0.35^4 \approx 0.9850$ requiring $n = 3{,}240$ to fall below
$10^{-4}$, exact iteration gives $[V_{25}(\al), U_{25}(\al)] =
[11.99999994, 12.00003679]$, bracketing $V(\al) = 12$ within
$3.68 \times 10^{-5}$, while evaluating \eqref{eq:vn} and \eqref{eq:un} along
cosets gives $[p^*_{25}, q^*_{25}] = [0.685185, 0.685188]$, bracketing
$p^* = 37/54 \approx 0.685185$ to width $2.91 \times 10^{-6}$.

\subsection{Problem 1: the greedy rule against stubborn alternatives}
\label{sec:num1}

To illustrate Corollary \ref{cor:greedy}, embed the greedy rule in the
Problem~1 family $\pi_m$, $m = 0, 1, 2, \ldots$, distinct from the Problem~2
threshold policies $\pi_q$ of Section \ref{sec:reward}: policy $\pi_m$
permanently abandons the active population for a fresh one once $d < -m$, so
larger $m$ is more stubborn, and we compare the expected number of samples each
needs to raise some posterior probability to $\de = p(j)$. From a fresh start
with infinitely many unsampled populations at $d = 0$, the maximal available
posterior is always at least $p(0) = \al$, so the greedy policy $\pi^*$ never
revisits a suspended population once $d < 0$ and coincides pathwise with
$\pi_0$. For a single cycle on $\{-(m+1), \ldots, j\}$ started at $d = 0$, the net count
steps by $\pm 1$ with probabilities $(0.7, 0.3)$ and drift $+0.4$ under $f$,
and with probabilities $(0.3, 0.7)$ and drift $-0.4$ under $g$. By gambler's
ruin, the probabilities $h_f$ and $h_g$ of hitting $j$ before $-(m+1)$ satisfy
$h_g = (3/7)^j h_f$, while equating mean net displacement to drift times
expected cycle length $T_{\mathrm{cyc}}$ gives
$0.4\, \E_f[T_{\mathrm{cyc}}] = (j + m + 1) h_f - (m + 1)$ and
$-0.4\, \E_g[T_{\mathrm{cyc}}] = (j + m + 1) h_g - (m + 1)$. Averaging at
$\al = 1/2$ cancels the $\pm(m + 1)$ terms to give
$\E[T_{\mathrm{cyc}}] = \frac{5}{4}(j + m + 1)(h_f - h_g)$, and dividing by
the cycle success probability $\tfrac12(h_f + h_g)$ cancels $h_f$, yielding
$$ \E[T(\pi_m)] \;=\; \frac{5}{2} \cdot \frac{7^j - 3^j}{7^j + 3^j}\, (j + m + 1) . $$
The greedy rule $m = 0$ is best at every $\de$, as Corollary \ref{cor:greedy} requires,
and the penalty for stubbornness is therefore exactly linear in $m$ for every
$j$: each extra unit of $m$ costs $\frac{5}{2}(7^j - 3^j)/(7^j + 3^j)$ samples,
increasing in $\de$ from $1$ at $\de = p(1)$ to $79/37 \approx 2.1351$ at
$\de = p(3)$ and $2.4868$ at $\de = p(7)$.

\subsection{The simulation estimator of Section \ref{sec:sim}}
\label{sec:estimator}

\begin{figure}[htbp]
\centering
\includegraphics[width=0.80\textwidth]{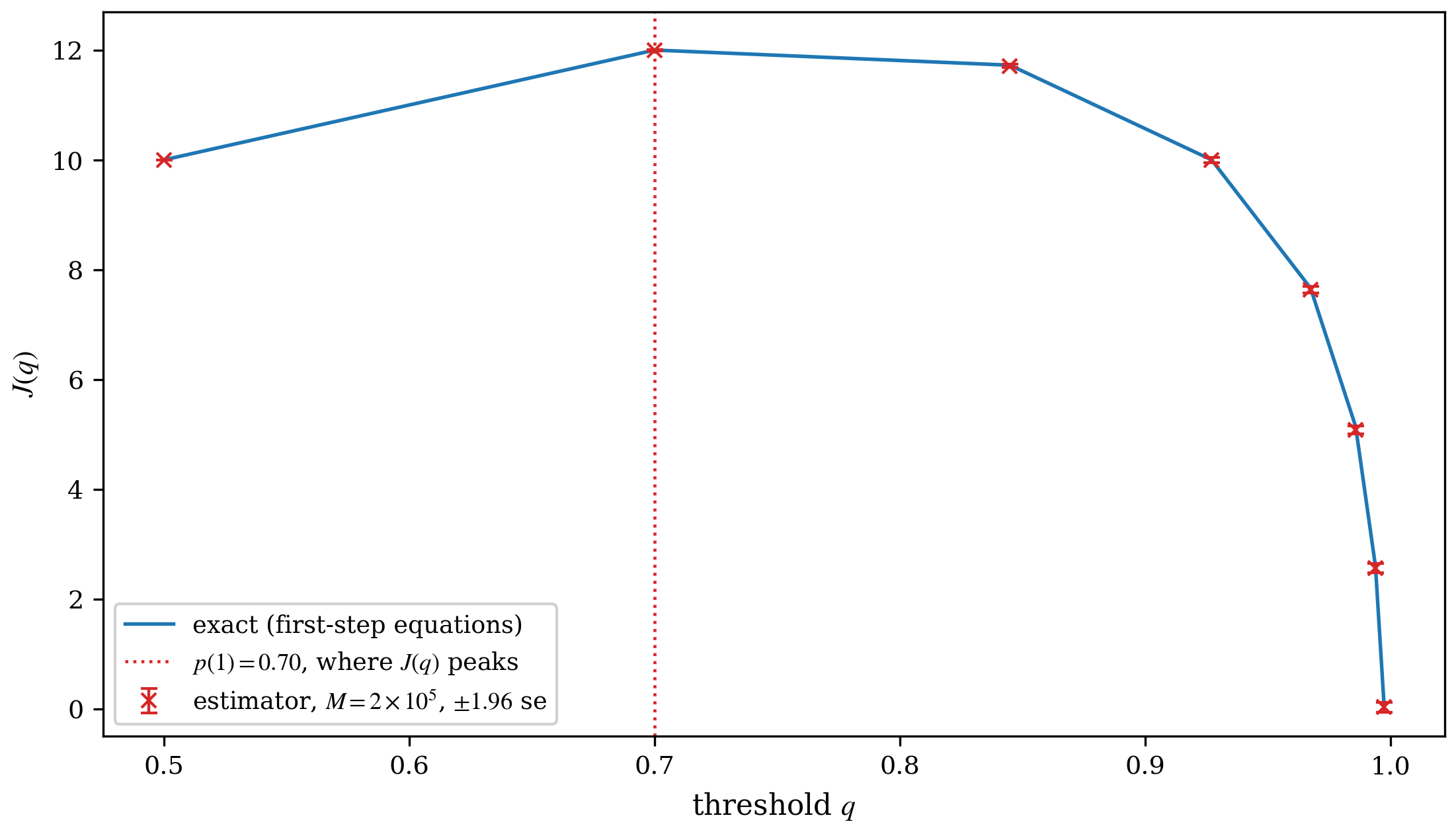}
\caption{The simulation estimator $\widehat J(q)$ of Section \ref{sec:sim}
($M = 2 \times 10^5$ cycles, common random numbers, seed $11$) against the exact
expected net return $J(q)$ over the reachable thresholds $q = p(j)$,
$j = 0, \ldots, 7$, for the Bernoulli model at $R = 20$, with $\pm 1.96$
asymptotic delta-method standard-error bars obtained by substituting exact
lattice cycle moments into \eqref{eq:delta}; the dotted line marks
$p(1) = 0.70$, where $J(q)$ peaks at $V(\al) = 12$.}
\label{fig:checks}
\end{figure}

For this model the estimator of Section \ref{sec:sim} simplifies: at a fixed
lattice threshold $q = p(j)$, suppressing the grid subscript on
$F^{(m)}, I^{(m)}, T^{(m)}$, a cycle that ends in acceptance exits at exactly
$p(j)$, so $\sum_{m=1}^M F^{(m)} I^{(m)} / \sum_{m=1}^M I^{(m)} = p(j)$
identically and
$$ \widehat J(p(j)) \;=\; R\, p(j) \;-\;
   \sum_{m=1}^M T^{(m)} \Big/ \sum_{m=1}^M I^{(m)} . $$
All of the sampling error therefore sits in the ratio estimator $\bar T / \bar I$.
While its finite-sample distribution has no elementary closed form, the
single-cycle moments $\mu_T, \mu_I, \si_T^2, \si_I^2, \si_{TI}$ entering
\eqref{eq:delta} are obtained exactly from first-step linear equations on the
lattice; substituting those exact cycle moments into \eqref{eq:delta} supplies
the asymptotic delta-method standard errors and leading-order bias approximation
without estimating moments from the run. Over $M = 2 \times 10^5$ cycles with
common random numbers (seed $11$), $\widehat J(p(j))$ agrees with the exact
values within $1.6$ asymptotic delta-method standard errors at every threshold
(Figure \ref{fig:checks}).

These asymptotic standard errors grow with $q = p(j)$ because acceptances become
rare. Because $\widehat J(p(j)) = R\, p(j) - \bar T / \bar I$, the leading-order
delta-method bias approximation from \eqref{eq:delta} is
$-\mathrm{bias}(\bar T / \bar I) \approx -1.1 \times 10^{-4}$ at $j = 7$ and
$M = 2 \times 10^5$, some $430$ times smaller than the asymptotic standard
error; at $M = 8 \times 10^4$ over $120$ independent replications, the empirical
mean deviation is $-0.0007 \pm 0.0063$, consistent with the leading-order
approximation $-0.00027$ (see Appendix \ref{ec:simdetails} for discrete-lattice boundary implementation details).

\subsection{The normal-distribution case}
\label{sec:normal}

The continuous case need not be left to simulation. With
$f = N(\theta_1, \si^2)$ and $g = N(\theta_0, \si^2)$, the posterior
probability is a function of the cumulative log-likelihood ratio $L$
accumulated over the samples drawn so far, whose single-sample increment
$\log\{f/g\}$ is $N(\Delta/2, \Delta)$ under $f$ and $N(-\Delta/2, \Delta)$
under $g$, where $\Delta = (\theta_1 - \theta_0)^2/\si^2$. The problem
therefore lives on a one-dimensional continuum and can be discretized directly.
Take first $\al = 1/2$, as in the numerical benchmark below, so that the prior
odds are $1$, a fresh population starts at $L = 0$, and the posterior
probability at cumulative log-likelihood ratio $L$ is
$\varsigma(L) = 1/(1 + e^{-L})$. Writing $\tilde V(L) = V(\varsigma(L))$, one
solves
$$ \tilde V(L) = \max\{\, R\, \varsigma(L), \; \tilde V(0), \;
   \E[\tilde V(L + \Lambda) \mid L] - 1 \,\} $$
on a grid of step $h$, where $\Lambda$ is the single-sample
log-likelihood-ratio increment drawn from the \emph{predictive} law at the
current state. Explicitly, given $L$ the population is good with probability
$\varsigma(L)$, so
\begin{equation}
\Lambda \mid L \;\sim\; \varsigma(L)\, N(\Delta/2,\, \Delta)
   \;+\; \big(1 - \varsigma(L)\big)\, N(-\Delta/2,\, \Delta) .
\label{eq:predictive}
\end{equation}
The two component laws do not depend on the state but the mixture weight does,
and writing the expectation with a state-independent increment law would solve a
different problem. For general $\al \in (0, 1)$, let $L$ be the
cumulative log-likelihood ratio of the current population, starting at $0$;
its posterior probability is
$$ p_L \;=\; \varsigma\big( \logit \al + L \big), $$
and the same equation applies to $\tilde V_{\al}(L) = V(p_L)$, with
$R\, \varsigma(L)$ replaced by $R p_L$, the mixture weight in
\eqref{eq:predictive} replaced by $p_L$, and restart value
$\tilde V_{\al}(0) = V(\al)$.

The common variance is what makes the increment normal, with the single
information number $\Delta$, and hence the lattice kernel available in closed
form; the theory does not need it. With unequal variances the log-likelihood
ratio is quadratic in the observation, so the increment is a shifted and scaled
noncentral $\chi^2$ rather than a normal, and the likelihood ratio is no longer
monotone in the observation, both tails favoring the population with the larger
variance. The state remains one-dimensional, and Theorem \ref{thm:threshold} and
Corollary \ref{cor:pstar} apply unchanged, needing only $f \neq g$.

For the $\al = 1/2$ benchmark of Table \ref{tab:normal}, the discretization is
as follows. The state is truncated to $|L| \leq 12$, which
is to say to posterior probabilities within about $10^{-5}$ of $0$ and of $1$,
and the grid is the arithmetic progression of step $h$ on that range, the grid
point $L$ carrying posterior probability $\varsigma(L)$. Transitions are binned
to the nearest grid point: the mass sent from $L$ to $L'$ is the probability,
under \eqref{eq:predictive}, that $L + \Lambda$ falls in the cell
$[L' - h/2,\, L' + h/2)$, assigning the probability in each tail to the
corresponding endpoint grid cell, so that every row of the transition matrix
sums to $1$ exactly; the endpoint cells are not made absorbing, and only the
tail probability is reassigned to them. No
interpolation of $\tilde V$ between grid points is used. Value iteration is started
from $\tilde V = R\, \varsigma$ and run until the change in $\tilde V$ is below $10^{-12}$ in
supremum norm. This is a numerical stopping rule; in the undiscounted problem a
small change between successive iterates is not by itself a rigorous a
posteriori error bound. Combining Proposition \ref{prop:upper} with outward
grid rounding after \citet{kd}, however, yields certified continuum brackets
for both $V(\al)$ and $p^*$ uniformly in the horizon $n$, as shown in Remark
\ref{rem:gridbracket} below. Table \ref{tab:normal} reports the refinement in
$h$ for the unrounded grid calculation.

\begin{remark}
\label{rem:gridbracket}
Outward grid rounding paired with Proposition \ref{prop:upper} gives rigorous
continuum brackets for both $V$ and $p^*$ without discounting. If
$\bar q = \al$, then $p^* = \al$ and $V_n(p) = V(p) = R \max\{p, \al\}$ for
every $n$ by Corollary \ref{cor:pstar}$(a)$. Assume therefore that
$\bar q > \al$, work in log-odds $\ell = \logit p$, and let
$\ell_0 = \logit \al < \ell_1 < \cdots < \ell_K = \logit \bar q$ partition the
active band $[\ell_0, \ell_K]$ with mesh at most $h$; at $R = 20$ and
$\al = 0.5$, $\bar q = 19/20$ and $[\ell_0, \ell_K] = [0, \log 19]$. Define
$Q_h^-(\ell) = \max\{\ell_k : \ell_k \leq \ell\}$ and
$Q_h^+(\ell) = \min\{\ell_k : \ell_k \geq \ell\}$ on $[\ell_0, \ell_K]$, set
$Q_h^\pm(\ell) = \ell$ outside $[\ell_0, \ell_K]$, and put
$Z_p = \logit Y_p$ and $Y_p^\pm = \varsigma(Q_h^\pm Z_p)$, so
$Y_p^- \leq Y_p \leq Y_p^+$.

Initialize $V_0^- = V_0$ and $U_0^+ \equiv R$, set $V_n^-(p) = V_n^-(\al)$ and
$U_n^+(p) = U_n^+(\al)$ for $p < \al$, set $V_n^-(p) = U_n^+(p) = Rp$ for
$p \geq \bar q$ at $n \geq 1$, and replace $Y_p$ by $Y_p^-$ in \eqref{eq:vn}
and by $Y_p^+$ in \eqref{eq:un} on $[\al, \bar q)$; an a priori fixed-horizon
$R$-Lipschitz discretization bound is recorded separately in Appendix \ref{ec:certification} and is not needed here.
Because $\varsigma(Z_p) = Y_p = p f(\xi_p)/h_p(\xi_p)$ cancels $h_p$, for $X$
with density $f$ the tail above $\bar q$ evaluates in closed form to
$\E[R\varsigma(Z_p)\mathbf 1\{Z_p \geq \ell_K\}] =
R p\, \PR(\logit p + \log\{f(X)/g(X)\} \geq \ell_K)$. Since $V$ is nondecreasing
with $V_0^- \leq V \leq U_0^+$, induction gives
$\E[V_{n-1}^-(Y_p^-)] \leq \E[V(Y_p)] \leq \E[U_{n-1}^+(Y_p^+)]$ and hence the
horizon-free continuum bracket
$$ V_n^-(p) \;\leq\; V(p) \;\leq\; U_n^+(p)
   \qquad \mbox{for every } n \geq 0 \mbox{ and } p \in [0, 1] , $$
closing as finite $(K + 1)$-state recursions on $p_k = \varsigma(\ell_k)$,
with $U_1^+(p) = \max\{Rp, \bar v\}$ at $n = 1$, and extending off-grid via
$V_n^-(p_k) \leq V(p) \leq U_n^+(p_{k+1})$ for $p \in [p_k, p_{k+1}]$.
Moreover, any grid state $p_j$ with $V_n^-(p_j) > R p_j$ satisfies
$V(p_j) > R p_j$, proving $p^* > p_j$, whereas any $p_k$ with
$U_n^+(p_k) = R p_k$ satisfies $V(p_k) = R p_k$, proving $p^* \leq p_k$.

To turn these real-arithmetic inequalities into rigorous computer-assisted
bounds, the interval-arithmetic and dyadic-rational procedure detailed in
Appendix \ref{ec:certification} encloses $\ell_k = k(\log 19)/K$, $p_k = \varsigma(\ell_k)$,
$1 - p_k = \varsigma(-\ell_k)$, and all standard normal distribution values
$\Phi_0$ in $60$-digit outward-rounded intervals, rounds every transition mass,
tail term, and dynamic-programming sum strictly outward to exact dyadic
rationals of denominator $2^{45}$, checks branch inequalities across opposite
interval endpoints, and rounds displayed posteriors outward. With $K = 5{,}889$,
giving mesh $h \approx 5 \times 10^{-4}$, and horizon $n = 90$, this certifies
$V(0.5) \in [12.552250, 12.554844]$ on Table \ref{tab:normal}'s benchmark. At
$j = 1{,}928$, where $p_j > 0.723917 > 0.7239$, the downward-rounded sample
branch exceeds the upward-rounded $R p_j$ by over $6.2 \times 10^{-4}$, while at
$k = 1{,}932$, where $p_k < 0.724318 < 0.7244$, both the upward-rounded sample
branch and $U_{90}^+(\al)$ lie more than $7.1 \times 10^{-4}$ below the
downward-rounded $R p_k$, proving that $U_{90}^+(p_k) = R p_k$ holds
identically and certifying $p^* \in (0.7239, 0.7244]$.
\end{remark}

\begin{table}[htbp]
\centering
\begin{tabular}{llll}
\toprule
$h$ & $V(\al)$ & $p^*$ (grid point) & $p^*$ (interpolated) \\
\midrule
0.16 & 12.549382 & 0.753989 & 0.723800 \\
0.08 & 12.552704 & 0.738850 & 0.724078 \\
0.04 & 12.553412 & 0.731059 & 0.724121 \\
0.02 & 12.553541 & 0.727108 & 0.724121 \\
0.01 & 12.553551 & 0.725119 & 0.724116 \\
\bottomrule
\end{tabular}
\caption{Normal case, $f = N(1,1)$, $g = N(0,1)$, $\al = 0.5$, $R = 20$: grid
refinement for the unrounded lattice dynamic program, with $p^*$ read off by
the grid-point and linear-interpolation rules defined in the text. The
interpolated column is stable at $0.7241$ from $h = 0.04$ down to $h = 0.01$
and is the value we quote (certified within $(0.7239, 0.7244]$ in Remark
\ref{rem:gridbracket}).}
\label{tab:normal}
\end{table}

Two points clarify how the threshold estimates in Table \ref{tab:normal} are
read off the computed grid solution $\tilde V$. The grid-point rule takes the
smallest grid state at or above $L = 0$ at which $\tilde V$ coincides with
$R\, \varsigma$, whereas the interpolated rule locates the zero of the computed
sampling-indifference function
$D(L) = \E[\tilde V(L + \Lambda) \mid L] - 1 - R\, \varsigma(L)$ by linear
interpolation between the adjacent grid points that bracket it. Direct
inspection of the numerical grid solutions in Table \ref{tab:normal} verifies
that, on each reported grid, $D(L)$ changes sign once on $[0, 12]$ and the first
accepting grid point $L_+ > 0$ and preceding grid point $L_- = L_+ - h$, at
which sampling is optimal, satisfy $D(L_-) > 0$ and $D(L_+) \leq 0$.
Consequently, the linearly interpolated zero $L_0$ satisfies
$0 \leq L_+ - L_0 < h$ in log-likelihood ratio rather than a fixed distance in
posterior probability, so successive differences in the grid-point column halve
primarily because the grid spacing halves and that column must not be
extrapolated; the interpolated column is stable in $h$ and is what we report,
while the continuum location of $p^*$ is certified separately by Remark
\ref{rem:gridbracket}. The refinement gives $V(\al) = 12.5536$ and
$p^* = 0.7241$. The estimator of Section \ref{sec:sim}, run on the same model
with $M = 10^5$ cycles under common random numbers with seed $11$ over the
threshold grid
$q \in \{0.55,\, 0.65,\, 0.70,\, 0.725,\, 0.75,\, 0.80,\, 0.90\}$, has its
maximum at $q = 0.725$, where $\widehat J(q) = 12.52$, consistent with both.

Corollary \ref{cor:pstar}$(a)$ and Remark \ref{rem:tv} locate the continuum
regime switch in closed form: with $\Phi_0$ denoting the standard normal
distribution function, $d_{\mathrm{TV}}(N(1,1), N(0,1)) = 2\Phi_0(1/2) - 1$, so
$\E[(\al - Y_{\al})^+] = \tfrac14(2\Phi_0(1/2) - 1) \approx 0.0957312$, placing
the critical reward at
$R_{\mathrm{crit}} = 4/(2\Phi_0(1/2) - 1) \approx 10.44591$.
Consistently with this, the unrounded lattice dynamic program transitions from
$V(\al) = R\al$ at $R = 10.44$ to $V(\al) > R\al$ at $R = 10.45$, and the two
endpoint cases $R = 10.44$ and $R = 10.45$ are independently certified on the
continuum by the
outward-rounding recursions of Remark \ref{rem:gridbracket} with $K = 4{,}500$,
mesh $h \approx 5 \times 10^{-4}$, and $n = 90$. At $R = 10.44$, where
$R\al = 5.22$, the upward-rounded sample branch satisfies
$\E[U_{89}^+(Y_{0.5}^+)] - 1 \leq 5.219690 < 5.22$, so
$U_{90}^+(0.5) = \max\{5.22,\, \E[U_{89}^+(Y_{0.5}^+)] - 1\} = 5.22$ holds
identically and certifies $V(0.5) = 5.22$. At $R = 10.45$, where
$R\al = 5.225$, the downward-rounded recursion gives
$V_{90}^-(0.5) \geq 5.225271 > 5.225$, certifying $V(0.5) > R\al$ in a model
where $V(\al)$ and $p^*$ have no closed form above break-even.

\subsection{Optimality of never returning and its boundary: Theorem \ref{thm:nr} illustrated}
\label{sec:nrnum}

We illustrate Theorem \ref{thm:nr} on a two-restart-state problem on the
Bernoulli lattice that reduces without spatial truncation error to a finite
square. The controller holds an \emph{active}
population, with net count $d$, and a \emph{retained} population, with net count
$b$, held in reserve; the state is $(d, b)$. The start, at which nothing has
been sampled, is $(0, 0)$, a retained population at $\al$ being no different
from a fresh one. It may accept the active population; sample it; set it aside
in favor of a fresh one, in which case the better of it and the previously
retained population is kept as the retained one; or \emph{return} to the
retained population, which exchanges the roles of the two. Write $W_2(d, b)$ for
the infinite-horizon value of this two-state problem, distinct from the
$n$-sample value $W_n(\mathcal S)$ of Lemma \ref{lem:super}. Forbidding returns gives the scalar equation \eqref{eq:opt}, and
every policy of this problem is a policy of the unrestricted one, so
$V(\max\{p(d), p(b)\}) \leq W_2(d, b) \leq W(\{p(d), p(b)\})$. By the ceiling
argument at the start of Section \ref{sec:numerics}, any count at or below $0$
collapses to $0$ while $W_2(d, b) = R\max\{p(d), p(b)\}$ whenever
$\max\{d, b\} \geq D_{\max}(R)$, reducing the infinite lattice without spatial
truncation error to the finite square $0 \leq d, b \leq D_{\max}(R)$, with
$D_{\max}(20) = 4$ and $D_{\max}(40) = 5$. To iterate from an upper ceiling
without zero-cost ``return'' or ``set-aside'' loops, note that any finite chain
of zero-cost switches from $(d, b)$ with $d, b \geq 0$ before the next paid
sample or acceptance simply selects either immediate acceptance of the better
held population, earning $R\max\{p(d), p(b)\}$, or one paid sample from $d$ with
reserve $b$, from $b$ with reserve $d$, or from a fresh population $0$ with
reserve $\max\{d, b\}$, whereas an infinite chain of zero-cost switches never
accepts and earns $0 < R\al$. This reduced paid-step recursion preserves
$W_2(d, b)$ identically while forcing every continuation step to incur unit
sampling cost: because all transition probabilities on the finite square are
rational, policy iteration in exact rational arithmetic confirms
$W_2(0, 0) = V(\al)$ identically across $R \in \{4, 10, 12, 20, 30, 40\}$
(Appendix \ref{ec:certification}), while iterating
from $R\max\{p(d), p(b)\}$ below and from $R$ above after \citet{kd} in
floating-point arithmetic brackets $W_2(0, 0)$ within $10^{-11}$ across those
rewards and larger caps $D \in \{10, 15, 25, 40\}$, as Theorem \ref{thm:nr}
requires.

The computation also shows where the theorem stops. A retained population is
worth nothing whenever it sits at or below $\al$: $W_2(d, b) = W_2(d, 0)$ for
every $b \leq 0$, because a discarded population is dominated by the fresh
population always available in its place. More sharply,
$W_2(d,b) = V(\max\{p(d), p(b)\})$, which equals
$V(\max\{p(d), p(b), \al\})$ by Lemma \ref{lem:flat}$(a)$, at every state where
at most one of the two populations is strictly above $\al$; that is Theorem
\ref{thm:nr} on this lattice. Where both stand above $\al$ the value can be strictly larger, and the
exact critical reward is elementary. At $(d, b) = (1, 1)$, where $p(1) = 7/10$,
$p(2) = 49/58$, and $s(1) = \PR(\mbox{success} \mid d = 1) = 29/50$, sampling
the active population once and accepting $p(2)$ on a success while returning to
accept the reserve $p(1)$ on a failure yields
$[(29/50)(49/58) + (21/50)(7/10)] R - 1 = 0.784 R - 1$, against $0.7 R$ for
immediate acceptance; the difference is
$(0.784 R - 1) - 0.7 R = (21 R - 250)/250$, which vanishes at
$R = 250/21 \approx 11.90$, where the two actions tie, and is strictly positive
for $R > 250/21$. At $R = 20$, for instance, $(1, 1)$ is worth at least
$14.680$ against $V(p(1)) = 14$. Such states exist; they are simply not reached
from a start at which nothing has been sampled.

Consistently with this, ``return'' is never the unique optimal action at a state
whose retained population is at or below $\al$. It is weakly optimal almost
everywhere for a trivial reason: a fresh population is free, so returning to a
poor retained one and immediately switching away costs nothing, which is why
the strict test is the informative one. By symmetry, $W_2(d, b) = W_2(b, d)$, so
``return'' is never strictly optimal when $b \leq d$, nor when $d \leq 0$,
where setting the active population aside transitions to $(0, b)$ and ties
returning to $(b, 0)$; strict optimality of ``return'' can occur only at
states with $1 \leq d < b$, the first of which is $(d, b) = (1, 2)$, governed
by the critical reward $R_0 = 77561/2205 \approx 35.18$. Explicitly, on the
regime $R \in [460/21,\, 18070/441] \approx [21.90,\, 40.98]$ in which the
scalar policy samples at $d \in \{0, 1\}$ and accepts at $d = 2$, solving
$V(p(0)) = \tfrac12 V(p(1)) + \tfrac12 V(p(0)) - 1$ together with the linear
equation at $d = 1$ gives
$$ V(p(1)) \;=\; \frac{49 R - 184}{58} . $$
So long as $(2, 1)$ accepts $R p(2)$, one sample at $(1, 1)$ transitions to
$(2, 1)$ with probability $29/50$ and to $(0, 1)$, of value $V(p(1))$, with
probability $21/50$, giving
$$ W_2(1, 1) \;=\; \frac{29}{50}\, R p(2) + \frac{21}{50}\, V(p(1)) - 1
   \;=\; \frac{1225 R - 3382}{1450} , $$
which remains a valid lower bound on $W_2(1, 1)$ once $W_2(2, 1) > R p(2)$.
At $(2, 1)$, where $p(3) = 343/370$ and $s(2) = 37/58$, sampling the active
population $d = 2$, accepting at $d = 3$ on a success and continuing from
$(1, 1)$ on a failure, minus immediate acceptance $R p(2)$ therefore equals the
expression below for $R \leq R_0$, and is bounded below by it for $R > R_0$:
$$ \Big(\frac{37}{58}\, R p(3) + \frac{21}{58} \cdot
   \frac{1225 R - 3382}{1450} - 1\Big) - R p(2)
   \;=\; \frac{2205 R - 77561}{42050} . $$

This identity separates the boundary equality from the strict regime. At
$R = R_0$, sampling and accepting tie at $(2, 1)$ at value
$R_0 p(2) = 77561/2610 \approx 29.7169$, and the full action comparison shows
that no other action is larger, since returning to $(1, 2)$ and setting $d = 2$
aside to $(0, 2)$ also evaluate to $77561/2610$, so
$W_2(2, 1) = R_0 p(2) = V(p(2))$ with zero reserve surplus; likewise, at
$(1, 2)$ returning to $(2, 1)$ and setting $d = 1$ aside to $(0, 2)$ both
attain $R_0 p(2) = 77561/2610$, whereas sampling $d = 1$, worth $19057349/652500 \approx 29.2067$ via
$W_2(2, 2) = 5782972/189225 \approx 30.5614$, and immediate acceptance, worth
$R_0 p(1) = 77561/3150 \approx 24.6225$, are strictly smaller. For
$R \in (R_0,\, 18070/441]$, where $V(p(2)) = R p(2)$ still holds, the positive
difference above shows analytically that sampling at $(2, 1)$ strictly exceeds
$R p(2) = V(p(2))$, spreading strict reserve surplus
$W_2(d, b) > V(\max\{p(d), p(b)\})$ off the diagonal $b = d$ to $(2, 1)$.
Consequently, returning at $(1, 2)$ strictly dominates both setting aside,
worth $W_2(0, 2) = V(p(2)) = R p(2)$, and immediate acceptance, worth
$R p(1) < R p(2)$. Solving the finite-state linear Bellman equations in exact
rational arithmetic further yields
$$ W_2(2, 1) - \big\{s(1) W_2(2, 2) + [1 - s(1)] V(p(2)) - 1\big\}
   \;=\; \frac{9261 R - 111220}{420500} \;>\; 0 $$
across $(R_0,\, 18070/441]$ (Appendix \ref{ec:certification}), proving strict dominance over sampling $d = 1$ at $(1, 2)$
analytically as well.

Above $18070/441 \approx 40.98$, the scalar policy itself begins sampling at
$d = 2$, so $V(p(2)) > R p(2)$. Across $18070/441 < R \leq 50$, plotted in
Figure \ref{fig:reserve}(b), the exact parametric rational solution on
$0 \leq d, b \leq D_{\max}(50) = 5$ in Appendix \ref{ec:certification} shows
that both strict inequalities persist with constant positive rational margins
$W_2(2, 1) - V(p(2)) = 882/2291$ and
$W_2(2, 1) - \{s(1) W_2(2, 2) + [1 - s(1)] V(p(2)) - 1\} = 37/58$, while the
elementary closed-form calculation at $R = 20$ and $(1, 1)$ above already
suffices to prove sharpness of Theorem \ref{thm:nr}'s boundary. Even under the coarser cap
$D = 4 < D_{\max}(40)$ at $R = 40$, pinning boundary states $\max\{d, b\} > 4$
below to $R\max\{p(d), p(b)\}$ and above to $R$ after \citet{kd} with outward
four-decimal rounding certifies a lower bound of $34.1133$, from exact value
$2266458/66439$, on returning to $(2, 1)$, strictly above the set-aside upper
bound $33.7932$, from exact value $980/29 = R p(2)$, at $(0, 2)$, the certified
upper bound $33.4970$, from exact value $55637531/1660975$, for sampling
$d = 1$ at $(1, 2)$, and
immediate acceptance $R p(1) = 28$. Figure \ref{fig:reserve} displays both the
$(d, b)$ state-space structure at $R = 40$ and the onset of these gains across
$R$.

Together, these results clarify four structural points. First, the hypothesis
of Theorem \ref{thm:nr} that at most one candidate lies strictly above $\al$ is
the sharp boundary of state-space collapse rather than an artifact of the upper
bound
$\Phi$. Second, unlike Problem~1, where sampling the highest posterior is
optimal from every starting configuration, unrestricted optimality of the scalar
rule in Problem~2 holds at the fresh start and, more generally, at every state
with at most one candidate strictly above $\al$ (Theorem \ref{thm:nr}), but can
fail when two candidates are above $\al$: at $R = 20$, a single population at
$p(1) = 0.70 > p^* = 37/54$ is accepted at once, yet holding a second population
at $0.70$ as an insurance fallback above $\al = 0.50$ makes continued sampling
strictly optimal at $(1, 1)$, so the scalar rule $(\al, p^*)$ succeeds on the
domain of Theorem \ref{thm:nr} only because building a second candidate above
$\al$ costs more in expected samples than the fallback option is worth (Lemma
\ref{lem:super}). Third, the critical rewards $250/21$ and $77561/2205$ separate
passive fallback value, which raises the active stopping threshold, from active
strict return to sample a better reserve. Fourth, departures that place two
candidates above $\al$ simultaneously, such as warm starts with multiple
pre-screened candidates or parallel multi-sensor looks, can create positive
reserve option value, can alter the optimal stopping threshold, and can require
tracking multiple posteriors.

\begin{figure}[htbp]
\centering
\includegraphics[width=\textwidth]{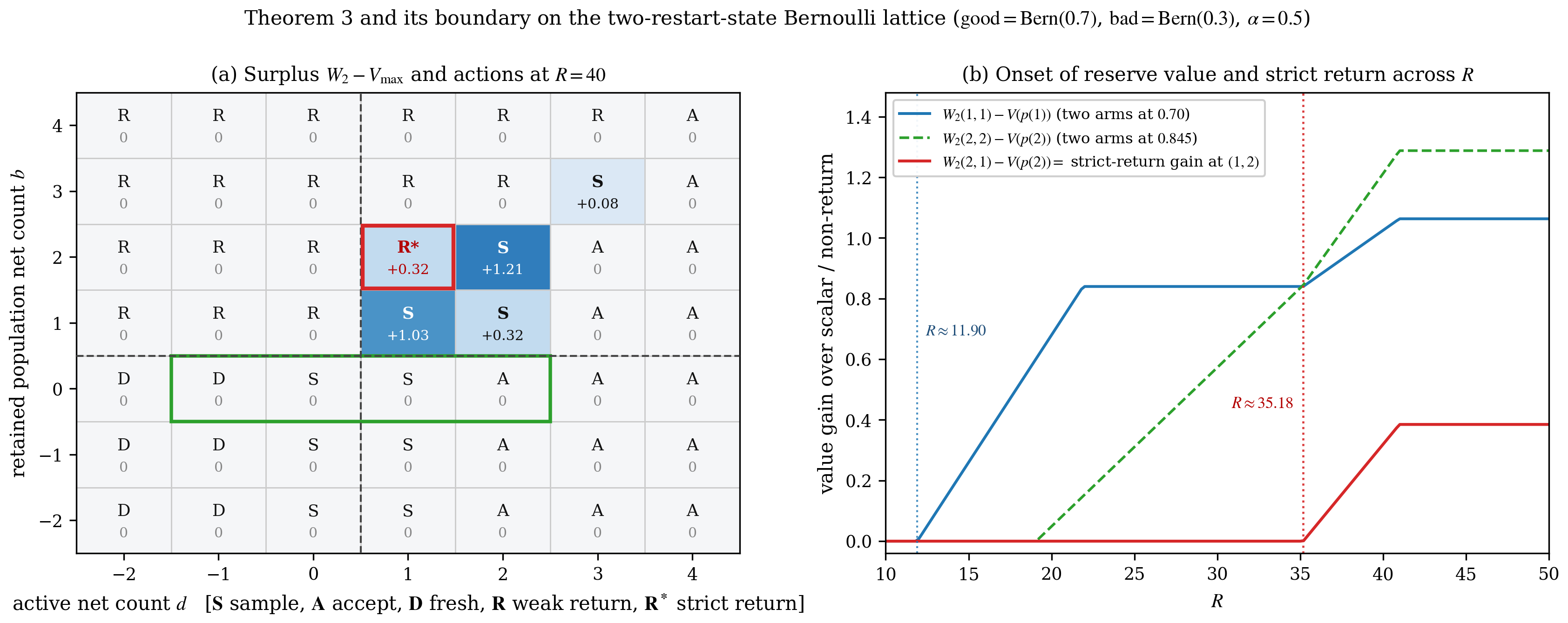}
\caption{Theorem \ref{thm:nr} and its boundary on the two-restart-state
Bernoulli lattice. (a) Reserve surplus
$W_2(d, b) - V_{\max}$ (with $V_{\max} := V(\max\{p(d), p(b)\}) =
V(\max\{p(d), p(b), \al\})$) and optimal actions at $R = 40$: the
surplus vanishes throughout the L-shaped region $\min\{d, b\} \leq 0$ of
Theorem \ref{thm:nr} and is positive only where $d, b \geq 1$, with strict
return ($\mathbf{R^*}$) at $(d, b) = (1, 2)$; the green box marks the states on
$b = 0$ reachable from $(0, 0)$ under the optimal policy. (b) Value gains over
the scalar never-return value as functions of $R$, showing the onset of reserve
value at $(1, 1)$ above $R = 250/21 \approx 11.90$ and of strict return at
$(1, 2)$ (coinciding with $W_2(2, 1) - V(p(2))$) above
$R = 77561/2205 \approx 35.18$.}
\label{fig:reserve}
\end{figure}

\section{Operational Implications}
\label{sec:managerial}

Although stated in terms of abstract populations, Problems 1 and 2 capture a
fundamental operational trade-off in sequential search, inspection, and
screening: whether to keep gathering noisy evidence on the candidate currently
under examination, commit to declaring it, or abandon it in favor of a fresh
candidate. Translating the theorems into operational terms clarifies both the
decision rules they prescribe and the structural boundaries of the model.

\subsection{Wide-area surveillance, airframe inspection, and threat screening}

Each application below serves as a large-reservoir approximation when the
probability of exhausting the candidate pool before termination under the
infinite-reservoir optimal policy is negligible, as discussed under ``Modeling
scope and structural boundaries'' below, and maps onto the formal model through
four elements together with
the statistical assumptions of Section \ref{sec:model} and the cost assumptions
stated here. A \emph{population} is an individual candidate, such as a radar
resolution cell, an airframe inspection site, or a screened cargo container; the
prior $\al$ is the base rate at which candidates are \emph{good}, meaning
occupied by a target, containing a critical structural flaw, or concealing a
threat; a \emph{sample} is one unit-cost observation drawn from known,
pre-calibrated density $f$ if the candidate is good and $g$ if it is bad; and
\emph{accepting} means declaring the candidate and terminating the search. Direct application of the theorems also
requires mutually independent candidate types and sample draws with no shared
unknown calibration parameter, conditionally i.i.d.\ repeated observations on a
given candidate given its type, fixed observation costs, and negligible
switching costs; correlated radar clutter, common calibration errors, or
systematic repeat-inspection effects violate these assumptions. Throughout this
section, ``confirmation'' means crossing a Bayesian posterior threshold, $\de$
in Problem~1 or $p^*$ in Problem~2, not error-free verification: in Problem~1,
$\de$ is the required posterior threshold for the individual declared cell,
whose posterior at stopping is at least $\de$ and may overshoot it, rather than a
system-wide confidence level or frequentist detection guarantee, while in
Problem~2, the optimal policy based on $p^*$ maximizes risk-neutral expected net
value and does not, by itself, guarantee a prescribed false-declaration rate.

In operational settings, declaration terminates the search with explicit
terminal payoff $R > 0$ for declaring a good candidate and $-B$, with
$B \geq 0$, for declaring a bad one, for example dispatching an interdiction or recovery team to
an empty cell or tearing down an intact airframe component; a false dispatch
followed by recovery and resumed search is a different model. Incorporating $B$ requires no
new analysis. At posterior probability $p$, the expected terminal payoff of an
immediate declaration is $R p - B(1-p) = (R + B)p - B$. Because per-look
sampling costs are unchanged, subtracting $B$ from every terminal payoff shifts
the value function by $-B$: writing $V_R$ for the Problem~2 value function at
reward $R$ as in Remark \ref{rem:Rmono}, the value function $V_B$ under
false-declaration loss $B$ satisfies
$$ V_B(p) \;=\; V_{R+B}(p) - B \qquad (p \in [0, 1]) . $$
Consequently, the threshold and optimality conclusions of Theorem
\ref{thm:threshold}, Corollary \ref{cor:pstar}, and Theorem \ref{thm:nr} apply
with $R$ replaced by the total stake $R + B$, while the corresponding value
functions are shifted by $-B$, and Remark \ref{rem:Rmono}, applied at reward
$R + B$, shows directly that the confirmation threshold $p^*$ is nondecreasing
in $B$ as well as in $R$. Because Problem~2 models a search committed to
eventual declaration, $V_B(\al)$ is negative whenever $B > V_{R+B}(\al)$; if
standing down without declaring for zero payoff is also available, launching the
search from $\al$ yields nonnegative expected net value if and only if
$V_{R+B}(\al) \geq B$.

\paragraph{Wide-area surveillance with electronically steered arrays.}
Consider an airborne phased-array radar or electro-optical sensor searching a
region partitioned into many resolution cells, such as in maritime
search-and-rescue where the first declared detection triggers recovery
\citep{ms62}. Each cell independently contains an object with base rate $\al$,
each beam dwell, or ``look,'' consumes one unit of sensor time, and electronic beam
steering switches between cells with negligible slew delay. Under uncorrelated
noise, matched-filter receiver outputs are approximated by $N(\theta_1, \si^2)$
on occupied cells and $N(\theta_0, \si^2)$ on empty cells, matching Section
\ref{sec:normal} with single-look signal-to-noise ratio
$\Delta = (\theta_1 - \theta_0)^2/\si^2$; a thresholded detector reporting only
alarms reduces to the Bernoulli model with detection probability $f(1)$ and
false-alarm probability $g(1)$. Problem~1 corresponds to reaching posterior
occupancy probability at least $\de$ on some cell in minimal expected sensor
time, and Problem~2 to maximizing expected net mission value under terminal
payoffs $R$ when occupied and $-B$ when empty. Under the standing approximations
above, Theorem \ref{thm:threshold} provides a Bayesian benchmark for radar
``alert--confirm'' beam scheduling \citep{ms62}, as well as for two-stage
search-and-interdiction rules when classification looks face both false
positives and false negatives \citep{krr12}, deriving $p^*$
endogenously from $(R+B, \al, f, g)$, while Theorem \ref{thm:nr} shows that
discarding cells once their posterior drops below $\al$ forfeits no value from a
fresh start.

\paragraph{Military airframe and defense readiness inspection.}
In nondestructive evaluation of military structures \citep{mil1823a}, an
ultrasonic phased-array or eddy-current probe scans airframe fasteners, wing
spars, or naval hull welds for a critical fatigue-crack class; for the
terminating-search model, assume that the first confirmed declaration triggers
depot maintenance or a fleet-wide inspection, sharing the same decision
structure. Each scan costs one unit of inspection time
and yields either a continuous amplitude response, the ``$\hat a$ versus $a$''
model, or a binary hit/miss outcome \citep{kls08,mil1823a}. When $f$ and $g$ are
pre-calibrated empirically from reference blocks rather than closed-form
parametric families, one computes $p^*$ by dynamic programming on a discretized
log-odds grid, with certified continuum brackets via Remark
\ref{rem:gridbracket}, or with the regenerative ratio estimator of Section
\ref{sec:sim}.

\paragraph{Port, border, and cargo threat screening.}
Sequential radiographic, spectroscopic, or acoustic interrogation of cargo
containers, parcels, or inbound sensor tracks at a port or border checkpoint, in
the staged-inspection spirit of \citet{weitzman}, maps onto the model when
repeated scan signatures are
conditionally i.i.d.\ given threat presence, with pre-calibrated threat and
benign densities $f$ and $g$, threat status is static during screening, and
electronic switching costs across queued items are negligible: each scan updates
the item's posterior threat probability, crossing $p^*$ triggers secondary
physical interdiction, and Theorem \ref{thm:nr} shows that clearing any item
whose posterior falls below the base threat rate $\al$ forfeits no detection
value from a fresh start. Adversary evasion or target expiration during
screening \citep{lks09}, staged sensor modalities with unequal scan costs, or
physical handling delays when switching between containers require additional
state variables or a different model.

\paragraph{Modeling scope and structural boundaries.}
Five assumptions define the boundary between the present model and neighboring
search problems. First, the infinite pool is a large-reservoir idealization:
with finitely many candidates, provided no candidate initially qualifies so that
$\max_i \al_i < \de$, Problem~1 has positive probability that no candidate
ever reaches $\de$ and hence infinite expected sampling time (Section
\ref{sec:greedy}), while in Problem~2 pool depletion can change both the optimal
value and policy, and finite deadlines or near-depletion behavior require
additional state variables. Second, occupancy is independent across cells; when
exactly one object is hidden across finitely many locations, an unsuccessful
look raises the posterior elsewhere, coupling the cells as in classical discrete
search \citep{ross69,stone75} and adversarial box-search games with overlooks
\citep{bll24}. Third, the operator uses a single look mode of
fixed cost and duration; choosing dynamically between a fast, coarse screening
look and a long, uninterruptible confirming dwell introduces commitment blocks
and superprocess mode selection \citep{ck15,cgl20}. Fourth, the sensor itself
faces no attrition risk during the search, whereas emitting in contested or
hazardous environments introduces state-dependent halting
\citep{lidbetter20,ckr}. Fifth, the process terminates upon the first
declaration rather than dispositioning every lot in an ongoing stream,
distinguishing the problem from industrial acceptance sampling.

\subsection{Operational decision rules and confirmation thresholds}

Phrased in terms of looks, with total stake $R + B$ measured in units of
single-look cost, the theoretical results translate into four operational
principles.

\paragraph{1. Posterior-based sequential confirmation and memoryless discarding.}
Under Problem 2, although an active cell's current posterior probability $p$ of
occupancy is computed from its observation history, $p$ is sufficient for the
decision by Theorem \ref{thm:threshold}: pass over the cell as soon as $p < \al$,
take another look while $\al \leq p < p^*$, and stop to declare once
$p \geq p^*$. By Theorem \ref{thm:nr} and Corollary \ref{cor:nr}, maintaining a
queue of partially promising cells to revisit later cannot improve expected net
value from a fresh start, although a reserve cell above $\al$ can carry
positive option value at unreached multi-candidate states, as shown in Section
\ref{sec:nrnum}.

\begin{figure}[htbp]
\centering
\includegraphics[width=\textwidth]{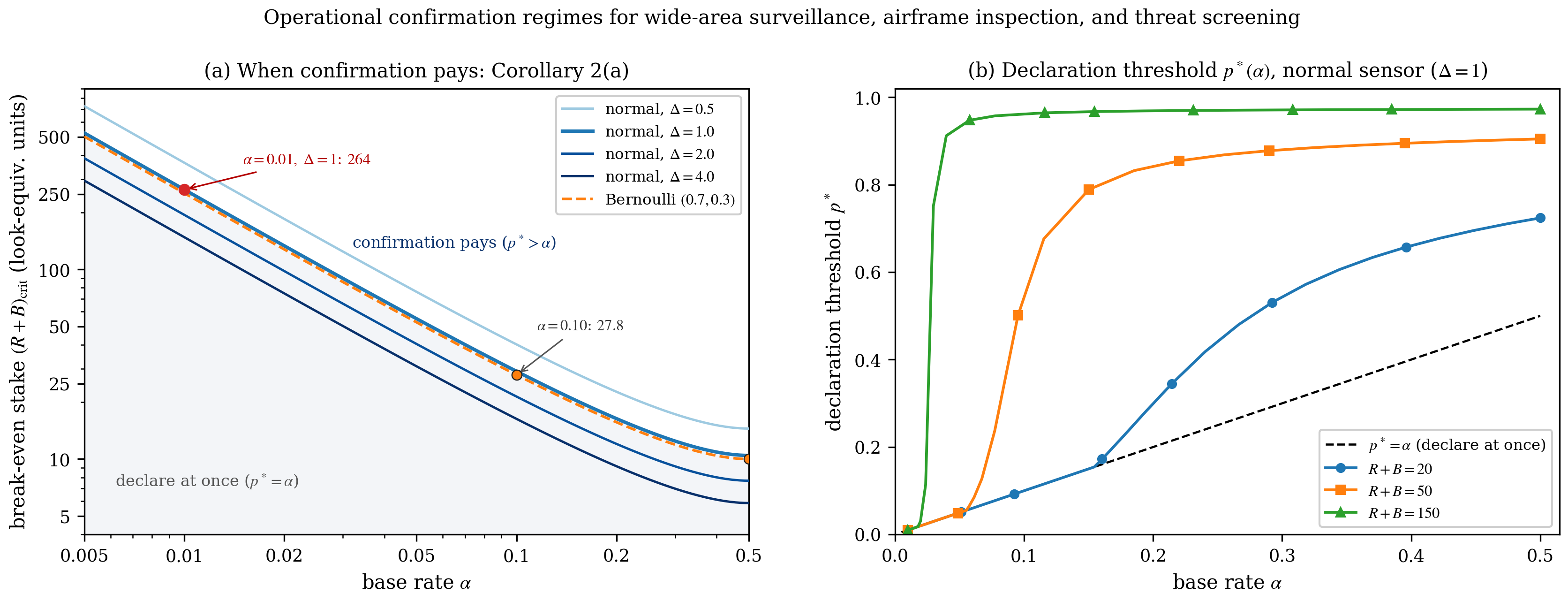}
\caption{Operational confirmation regimes for wide-area surveillance, airframe
inspection, and threat screening (unit cost per look). (a) Break-even stake
$(R + B)_{\mathrm{crit}} = [\al(1 - \al)\, d_{\mathrm{TV}}(f, g)]^{-1}$ of
Corollary \ref{cor:pstar}$(a)$ and Remark \ref{rem:tv} against the base rate
$\al$, for the normal detector at $\Delta \in \{0.5, 1, 2, 4\}$ and the
Bernoulli $(0.7, 0.3)$ detector; shading marks the immediate-declaration region
($p^* = \al$) for $\Delta = 1$. (b) Optimal declaration threshold $p^*(\al)$ for
the normal detector ($\Delta = 1$) at stakes $R + B \in \{20, 50, 150\}$,
sticking to the immediate-declaration diagonal $p^* = \al$ when objects are too
sparse to justify confirmation and lifting sharply once $\al$ crosses break-even.}
\label{fig:operational}
\end{figure}

\paragraph{2. When confirmation pays versus immediate declaration.}
Before scheduling confirmation looks, an operator must know whether sequential
evidence gathering improves on acting immediately on prior information, a
central question in search with noisy intelligence \citep{akl16}. Corollary
\ref{cor:pstar}$(a)$ and Remark \ref{rem:tv} settle this with a single
closed-form test: taking at least one look strictly improves on declaring a
fresh cell at once if and only if
$$ (R + B)\, \al(1 - \al)\, d_{\mathrm{TV}}(f, g) \;>\; 1 . $$
The left-hand side is the total stake $R + B$ multiplied by $\E[(\al - Y_\al)^+]$,
the one-step option value of discovering that the cell is unpromising and
switching to a fresh one; the right-hand side is the unit cost of the look.
When the inequality fails, $p^* = \al$ and no amount of looking strictly
improves on immediate declaration. Because $\al(1 - \al)$ peaks at $\al = 1/2$
and vanishes linearly as $\al \to 0$, target sparsity makes confirmation much
harder to justify unless the stake $R + B$ or sensor discriminability
$d_{\mathrm{TV}}(f, g)$ is large. For the Bernoulli $(0.7, 0.3)$ detector of
Section \ref{sec:numerics}, the break-even stake rises from $10$ at
$\al = 0.5$ to $27.8$ at $\al = 0.1$ in look-equivalent value units. For the
normal detector, where $d_{\mathrm{TV}}(f, g) = 2\Phi_0(\sqrt{\Delta}/2) - 1$,
matching Section \ref{sec:normal} at $\Delta = 1$, a base rate of $\al = 0.01$
at $\Delta = 1$ requires a stake of
$(R + B)_{\mathrm{crit}} \approx 264$ in look-equivalent value units before
confirmation pays. Figure
\ref{fig:operational}(a) maps this break-even boundary across $(\al, \Delta)$,
and Figure \ref{fig:operational}(b) shows how $p^*(\al)$ sticks to the
immediate-declaration diagonal $p^* = \al$ in the sparse regime before lifting
sharply once $\al$ crosses break-even.

\paragraph{3. Stake sensitivity and sensor-time budgeting.}
By Remark \ref{rem:Rmono}, the confirmation threshold $p^*$ is nondecreasing in
the total stake $R + B$, and strictly increasing once $p^* > \al$ in the
reported Bernoulli and normal examples of Figure \ref{fig:policy}(b):
higher-value finds or costlier false declarations never call for a lower
confirmation threshold. Once $p^*$ is set, the regenerative formulas of Section
\ref{sec:sim} give the expected search effort: a search examines
$\E[K] = 1/\PR(\mbox{a cycle ends in declaration})$ cells and takes
$\E[N] = \E[T]/\PR(\mbox{a cycle ends in declaration})$ total looks in
expectation. For the Bernoulli $(0.7, 0.3)$ benchmark at $\al = 0.5$ and $R + B = 20$ of
Section \ref{sec:num2}, each cycle ends in declaration with probability
$1/2$ after one look, giving expected values of two looks and one rejected cell
per declared find, an expected search cost equal to one tenth of the stake;
because the number of cycles $K$ and total search duration $N$ are random, with
geometrically decaying cycle-length tails by Lemma \ref{lem:cycle}$(a)$,
operational capacity planning should supplement these expected values with tail
probabilities or quantiles of total looks.

\paragraph{4. Linear penalty for delayed abandonment.}
When the mission requires reaching a fixed posterior threshold $\de$ in minimal
expected time, Problem~1 applies and Corollary \ref{cor:greedy} selects at each
look a cell of maximum current posterior. In general, if a previously inspected
cell remains above $\al$, as can occur under a warm start $k \geq 1$ when one
pre-screened candidate overtakes another and later deteriorates (Remark
\ref{rem:finite}), dropping below $\al$ on the active cell switches back to that
retained leader; when every retained cell lies at or below $\al$, selecting a
maximum-posterior cell switches to a cell at $\al$. In particular, from a fresh
start $k = 0$, passive cells stay frozen while the unique cell above $\al$ is
sampled, so under lowest-label tie-breaking every previously abandoned cell lies
strictly below $\al$ and no retained cell stands at or above $\al$ when the
active cell falls below $\al$; in the symmetric $\mathrm{Bern}(0.7, 0.3)$
illustration with $\al = 1/2$ and target $\de = p(j)$, where $j \geq 1$ is the
required net detection count as in Section \ref{sec:num1}, the greedy rule
therefore switches immediately to a fresh cell whenever the active posterior
drops below $\al$, coinciding pathwise with $\pi_0$. By contrast, a stubborn rule $\pi_m$ that
tolerates $m$ additional net non-detections before abandoning a cell incurs an
exact, non-diminishing linear penalty of $\frac{5}{2}(7^j - 3^j)/(7^j + 3^j)$
extra looks per unit of $m$, rising from $1$ look at $j = 1$ to $2.4868$ looks
at $j = 7$, and approaching $2.5$ looks as $j \to \infty$.

\subsection{The value of a better sensor}

Before deploying a sensor, an engineering team often faces a hardware or
waveform trade-off: how much search value is gained by sharpening single-look
discriminability at a fixed look duration? Table \ref{tab:managerial} evaluates
this upgrade for a symmetric threshold detector with $\al = 1/2$ and
$R + B = 20$ by setting the detection probability to $1/2 + \gamma$ and the
false-alarm probability to $1/2 - \gamma$, where $\gamma \in (0, 1/2)$ indexes
sensor quality, such as aperture size or transmit power.

A larger $\gamma$ dominates a smaller $\gamma' < \gamma$ in the sense of
\citet{blackwell53}: conditionally on the underlying state of the cell being
sampled, an observation from sensor $\gamma'$ can be represented as an
independent stochastic garbling of an observation from sensor $\gamma$, formed
by flipping the binary report with probability
$\varepsilon = (1 - \gamma'/\gamma)/2$, since
$(1/2 \pm \gamma)(1 - \varepsilon) + (1/2 \mp \gamma)\varepsilon =
1/2 \pm \gamma(1 - 2\varepsilon) = 1/2 \pm \gamma'$. In
sequential sampling, applying this garbling independently at each observation
epoch, with randomization independent of the sampling history and cell
types, allows any sequential sampling, switching, and declaration policy based
on sensor $\gamma'$ to be reproduced step by step using the observations of
sensor $\gamma$ plus independent randomization. Consequently,
$V_B(\al) = V_{R+B}(\al) - B$, and indeed $V_B(p)$ at every initial prior $p$,
is guaranteed to be nondecreasing in
$\gamma$ at every stake $R + B$; below and in Table \ref{tab:managerial} we
write $V(\al) := V_{R+B}(\al)$ for the $B = 0$ baseline, noting that any value
gain $\Delta V_B(\al) = \Delta V(\al)$ between two sensors is independent of how
$R + B$ splits between $R$ and $B$. Note that this comparison holds per-look cost
fixed; merely integrating $k$ consecutive looks into an uninterruptible dwell
of cost $k$ raises single-dwell signal-to-noise ratio but removes $k-1$
intermediate stopping opportunities, so absent switching or setup overheads it
cannot beat taking the same looks sequentially \citep{ck15,cgl20}.

In this symmetric family $\E[(\al - Y_{\al})^+] = \gamma/2$, yielding an exact
break-even stake of $(R + B)_{\mathrm{crit}} = 2/\gamma$. Confirmation pays
strictly whenever $2/\gamma < 20$, i.e., $\gamma > 0.10$. For
$\gamma = 0.05$, $(R+B)_{\mathrm{crit}} = 40 > 20$ and immediate declaration
without looking is uniquely optimal, with $p^* = 0.50$ and $V(\al) = 10$; at the
knife-edge $\gamma = 0.10$, looking and declaring at once tie. Across
$\gamma \in [0.20, 0.40]$, expected net value per search rises from
$V(\al) = 12.000$ to $16.098$ in look-equivalent value units. Because these sensor-value differences are
expected per-search benefits in look-equivalent units, a hardware or waveform
upgrade should be compared with its amortized per-search cost, accounting for
utilization and the number of searches over the sensor's service life, rather
than directly with its total acquisition cost. In the reported numerical
examples of Table \ref{tab:managerial}, the computed confirmation threshold
$p^*$ also increases with $\gamma$, rising from $0.685$ to $0.907$, though unlike the
monotonicity of $V(\al)$ we note this as a computational observation for these
examples rather than a general consequence of Blackwell dominance alone.

\begin{table}[!ht]
\centering
\begin{tabular}{lllrll}
\toprule
$\gamma$ & good & bad & $V(\al)$ & $p^*$ & break-even $R + B$ \\
\midrule
0.05 & 0.55 & 0.45 & 10.000 & 0.500 & 40.00 \\
0.10 & 0.60 & 0.40 & 10.000 & 0.500 & 20.00 \\
0.20 & 0.70 & 0.30 & 12.000 & 0.685 & 10.00 \\
0.30 & 0.80 & 0.20 & 14.412 & 0.839 & \phantom{0}6.67 \\
0.40 & 0.90 & 0.10 & 16.098 & 0.907 & \phantom{0}5.00 \\
\bottomrule
\end{tabular}
\caption{Effect of sensor quality, symmetric threshold detector with $\al = 1/2$
and total stake $R + B = 20$, costs in units of one look; ``good'' and ``bad''
are the probabilities that a look at an occupied or an empty cell reports a
detection. $V(\al)$ is the expected net value of the search from the outset
(for $B = 0$; subtract $B$ for $V_B(\al) = V_{R+B}(\al) - B$); $p^*$ is the declaration threshold
of Theorem \ref{thm:threshold}, computed over $[0,1]$ as in Section
\ref{sec:num2}; break-even $R + B$ is the total stake at which looking and
immediate declaration tie, from Corollary \ref{cor:pstar}$(a)$; looking is
strictly worthwhile above this value.}
\label{tab:managerial}
\end{table}
\makeatletter\ifx\@deferlist\@empty\else\newpage\fi\makeatother

\section{Conclusion}

We have studied two problems of choosing among infinitely many populations, each
of one of two types with known densities but unknown type. In the first,
minimizing the expected number of samples needed to reach a population whose
posterior probability of being good is at least $\de$,
the greedy rule is optimal: always sample the population currently most likely to
be good. This extends a result of \citet{ck} from Bernoulli to arbitrary
densities. In the second, maximizing the expected net reward, the optimal
policy is a two-threshold rule: discard below $\al$, sample on $[\al, p^*)$, and
accept at $p^*$ or above. A central result of our analysis is that this two-threshold policy, which never
returns to a discarded population, is proved to be optimal from the fresh start
among all policies, even when returning to any previously sampled population is
allowed. We gave a necessary and sufficient condition for immediate acceptance,
namely $p^* = \al$, closed-form lower and upper bounds on the threshold, monotone
lower and upper dynamic-programming sequences converging to both the value
function and $p^*$ without discounting, and operational principles for wide-area
surveillance, airframe inspection, and threat screening.

Several natural extensions go beyond the assumptions of our model. Here
the distributions $f$ and $g$ and the prior $\al$ are known; when population
distributions are unknown and no prior is assumed, adaptive confidence- and
divergence-index methods of the type of \citet{kr} and \citet{bk96} provide an
alternative frequentist formulation, while replacing a calibrated prior with
uncalibrated location predictions leads to consistency-versus-robustness
randomization \citep{alp26}. Beyond the coupled-location, multi-mode, and
attrition-risk extensions discussed in Section \ref{sec:managerial}, moving
targets \citep{krr12}, finite deadlines, and parallel multi-sensor searches
\citep{lpxg} that can place multiple populations above $\al$ simultaneously
(Section \ref{sec:nrnum}) each require additional state variables and modeling
rather than following from the present theorems.

\ACKNOWLEDGMENT{This research was supported in part by the National Science
Foundation under grant CMMI-2132759. The authors disclose that generative AI
(Google Gemini) was used to check for mathematical and language errors and to
improve the clarity of the exposition; all mathematical results, proofs,
numerical computations, and final text were independently verified by the
authors, who assume full responsibility for the content of the paper.}

\ECSwitch
\ECHead{Appendix}

\section{Likelihood-Ratio Dominance Context for Remark \ref{rem:convention}}
\label{ec:lrorder}

When $f = 0$ $\mu$-almost everywhere on $\{g = 0\}$, $r(X)$ dominates $r(Z)$ in
the stronger likelihood-ratio order, where $X$ has density $f$ and $Z$ has
density $g$. Define $r(y) = f(y)/g(y)$ where $g(y) > 0$ and $r(y) = 0$ where
$g(y) = 0$, so that $f(y) = r(y)\, g(y)$ for $\mu$-almost every $y$. Then for
every bounded measurable function $\varphi$,
$$ \E[\, \varphi(r(X)) \,] \;=\; \int \varphi(r(y))\, f(y) \, \mu(dy)
   \;=\; \int \varphi(r(y))\, r(y)\, g(y) \, \mu(dy)
   \;=\; \E[\, \varphi(r(Z))\, r(Z) \,] . $$
In the discrete case, taking $\varphi(u) = \mathbf 1\{u = \ell\}$ for
$\ell \geq 0$ uses
$\mathbf 1\{r(Z) = \ell\}\, r(Z) = \ell\, \mathbf 1\{r(Z) = \ell\}$ to give
$\PR(r(X) = \ell) = \ell\, \PR(r(Z) = \ell)$; in the continuous case, when
$r(X)$ and $r(Z)$ have densities $q_f$ and $q_g$ on $[0, \infty)$, taking
$\varphi(u) = \mathbf 1\{u \leq t\}$ for $t \geq 0$ gives
$\int_0^t q_f(\ell)\, d\ell = \int_0^t \ell\, q_g(\ell)\, d\ell$ and
differentiating yields $q_f(\ell) = \ell\, q_g(\ell)$ almost everywhere:
whenever $\PR(r(Z) = \ell) > 0$, or almost everywhere where $q_g(\ell) > 0$ in
the density case, the mass or density ratio at level $\ell$ equals $\ell$
itself. Without assuming discreteness or densities, for any $c \geq 0$ and
measurable $A \subseteq [0, c]$ and $B \subseteq [c, \infty)$, taking
$\varphi(u) = \mathbf 1\{u \in A\}$ and $\varphi(u) = \mathbf 1\{u \in B\}$
gives $\PR(r(X) \in A) \leq c\, \PR(r(Z) \in A)$ and
$\PR(r(X) \in B) \geq c\, \PR(r(Z) \in B)$, whence
$$ \PR\bigl(r(X) \in A\bigr)\, \PR\bigl(r(Z) \in B\bigr)
   \;\leq\; c\, \PR\bigl(r(Z) \in A\bigr)\, \PR\bigl(r(Z) \in B\bigr)
   \;\leq\; \PR\bigl(r(Z) \in A\bigr)\, \PR\bigl(r(X) \in B\bigr) . $$
In particular, setting $c = x \geq 0$, $A = [0, x]$, and $B = (x, \infty)$ gives
$\bigl[1 - \PR(r(X) > x)\bigr]\, \PR(r(Z) > x) \leq
\bigl[1 - \PR(r(Z) > x)\bigr]\, \PR(r(X) > x)$, and expanding and adding the
common product $\PR(r(X) > x)\, \PR(r(Z) > x)$ to both sides recovers
$\PR(r(X) > x) \geq \PR(r(Z) > x)$, which Lemma \ref{lem:lr} established without
any condition on $\{g = 0\}$.

\section{Self-Contained Verification of the Restart Identity \eqref{eq:kv}}
\label{ec:restart}

We record the self-contained proof of the single-arm restart identity
\eqref{eq:kv} of \citet{kv} on the general state space $[0, 1]$, referenced in
Remark \ref{rem:continuum}. The fixed point $w_a$ of $\Gamma_a$ in
\eqref{eq:restart} is the optimal value function of the discounted single-arm
problem in which, at each step, one either continues or restarts at $a$.
Starting from $a$, a policy for that problem is described by the first time
$\tau \geq 1$ at which it restarts, a stopping time of the population's own
observation history with $\tau = \infty$ if it never restarts, after which it
faces the same problem again. Write
\begin{align*}
A_\tau &= \E\Big[ \sum_{j=1}^{\tau} \bet^{j-1} C_j \Big], \\
B_\tau &= \E[\bet^{\tau}], \\
D_\tau &= \E\Big[ \sum_{j=1}^{\tau} \bet^{j-1} \Big],
\end{align*}
with $\bet^{\tau} = 0$ on $\{\tau = \infty\}$. Since
$\sum_{j=1}^{\tau} \bet^{j-1} = (1 - \bet^{\tau})/(1-\bet)$, one has
$$ 1 - B_\tau \;=\; (1-\bet)\, D_\tau \;\geq\; 1 - \bet \;>\; 0 . $$
Continuing without restarting up to any stopping time $\tau \geq 1$ and
restarting at $a$ thereafter at continuation cost $w_a(a)$ is a feasible policy
of the restart problem, so $w_a(a) \leq A_\tau + B_\tau w_a(a)$ and hence
$w_a(a) \leq \inf_{\tau \geq 1} A_\tau/(1 - B_\tau)$. Conversely, if
$a \geq \de$, then $C_j \equiv 0$ and $\tau = 1$ gives
$w_a(a) = 0 = \nu(a)$. Suppose therefore that $a < \de$. At $p = a$ the
continuation and restart branches in \eqref{eq:restart} coincide, so
$w_a(a) = C(a) + \bet\,\E[w_a(Y_a)]$, and hence $w_a(p) \leq w_a(a)$ for all
$p \in [0, 1]$. Let $S_0 = a, S_1, S_2, \ldots$ be the states along pure
continuation, remaining absorbed at zero cost once $S_j \geq \de$, and put
$\tau^* = \inf\{j \geq 1 : w_a(S_j) = w_a(a)\}$. On $\{\tau^* > j\}$, either
$j = 0$ with $S_0 = a$ or $j \geq 1$ with $w_a(S_j) < w_a(a)$, so in both cases
the continue branch attains the minimum in \eqref{eq:restart} and the Markov
property gives
$w_a(S_j) = C_{j+1} + \bet\,\E[w_a(S_{j+1}) \mid S_0, \ldots, S_j]$; multiplying
by $\bet^j \mathbf 1\{\tau^* > j\}$, taking expectations, and telescoping over
$j = 0, \ldots, n - 1$ yields
$$ w_a(a) \;=\; \E\Bigl[ \sum_{j=1}^{\tau^* \wedge n} \bet^{j-1} C_j
   \;+\; \bet^{\tau^* \wedge n}\, w_a(S_{\tau^* \wedge n}) \Bigr] . $$
Splitting the second term on $\{\tau^* \leq n\}$, where
$w_a(S_{\tau^*}) = w_a(a)$ and
$\bet^{\tau^*}\mathbf 1\{\tau^* \leq n\} \uparrow
\bet^{\tau^*}\mathbf 1\{\tau^* < \infty\}$, and on $\{\tau^* > n\}$, where
$0 \leq \bet^n w_a(S_n)\mathbf 1\{\tau^* > n\} \leq \bet^n/(1-\bet) \to 0$,
monotone convergence as $n \to \infty$ gives
$w_a(a) = A_{\tau^*} + B_{\tau^*} w_a(a)$, so $\tau^*$ attains equality. Hence
\begin{align*}
w_a(a) &= \min_{\tau \geq 1} \frac{A_\tau}{1 - B_\tau} , \\
(1-\bet)\, w_a(a) &= \min_{\tau \geq 1} \frac{A_\tau}{D_\tau} \;=\; \nu(a) ,
\end{align*}
the last equality being \eqref{eq:index}, establishing \eqref{eq:kv}.

\section{Proof of the Countable Heterogeneous-Prior Extension in Section \ref{sec:greedy}}
\label{ec:hetpriors}

\begin{proof}{Proof of the heterogeneous-prior extension.}
Suppose countably infinitely many populations carry ordered priors
$\al_1 \geq \al_2 \geq \cdots$ on a standard Borel observation space. If
$\al_1 \geq \de$, population $1$ already qualifies at time $0$ and
$T(\pi^*) = T(\pi) = 0$; assume therefore that $\al_1 < \de$, fix an integer
$M \geq 1$ and $\bet \in (0, 1)$, and let $\pi$ be any admissible policy,
conditioning all stages below on any exogenous randomization of $\pi$ (Section
\ref{sec:model}).

\emph{Existence of a maximum and greedy truncation.} At any round $t \geq 1$, at
most $t - 1$ populations have been sampled, and because
$\al_1 \geq \al_2 \geq \cdots$, the smallest index $i_t^*$ among populations
unsampled before round $t$ maximizes $\al_i$ over all unsampled populations. The
supremum of current posteriors is therefore the maximum over the finite set of
previously sampled populations together with $i_t^*$, so a maximum posterior
always exists. For $t \leq M$ one has $i_t^* \leq M$, so under lowest-label
tie-breaking $\pi^*$ on $\{1, 2, \ldots\}$ and greedy on $\{1, \ldots, M\}$
agree throughout rounds $1, \ldots, M$, giving
$\E[T_{\bet}(\pi^*)] \leq \E[T_{\bet}^M(\pi^*)] + \bet^M/(1-\bet)$.

\emph{Largest-unused assignment.} To construct an admissible randomized policy
$\pi^M$ on $\{1, \ldots, M\}$ together with a coupled simulated history
$\tilde H_t$ of $\pi$, let $\pi^M$ maintain $\tilde H_{t-1}$, with simulated
posteriors $\tilde P_{j,t-1}$, and an injective assignment
$j \mapsto u(j) \in \{1, \ldots, M\}$ of the populations visited so far in
$\tilde H_{t-1}$. Run the coupled loop across rounds $t = 1, \ldots, M$ until
the simulated run $\tilde H_t$ reaches $\de$ or round $M$ is completed. At each
such round $t$, evaluate $\pi$ on $\tilde H_{t-1}$ to select $j = j_t$. If $j$
is unvisited in $\tilde H_{t-1}$, the set
$U_{t-1} \subseteq \{1, \ldots, M\}$ of unassigned indices is nonempty because
at most $t - 1 \leq M - 1$ populations were assigned earlier, and $\pi^M$ sets
$u(j) = j$ if $j \in U_{t-1}$ and $u(j) = \max U_{t-1}$ otherwise. This rule
always satisfies $u(j) \leq j$: the inequality is immediate when $j > M$ or
$j \in U_{t-1}$, while if $j \leq M$ and $j \notin U_{t-1}$, index $j$ was
assigned at some earlier round $s < t$ before $\pi$'s first visit to $j$, so $j$
must have been chosen as $\max U_{s-1}$, meaning every index in
$\{j + 1, \ldots, M\}$ was already assigned before round $s$ and hence
$U_{t-1} \subseteq U_{s-1} \setminus \{j\} \subseteq \{1, \ldots, j - 1\}$,
giving $u(j) = \max U_{t-1} < j$. Monotonicity of the priors therefore gives
$\al_{u(j)} \geq \al_j$ on every first visit.

\emph{Online coupled simulation and continuation.} At round $t$ of the coupled
loop, $\pi^M$ samples population $u = u(j)$ in $\{1, \ldots, M\}$, observing
$Z_t$ and updating $P_{u,t}$ via \eqref{eq:update} from $p_u = P_{u,t-1}$ while
maintaining the inductive invariant $p_u \geq p_j := \tilde P_{j,t-1}$. Writing
$F_p(y) = \PR(Y_p \leq y)$ and
$F_p^{-1}(q) = \inf\{y \in [0, 1] : F_p(y) \geq q\}$, $\pi^M$ uses an
independent $V_t \sim \mathrm{Unif}(0, 1)$ to form
$U_t = F_{p_u}(P_{u,t}-) + V_t [F_{p_u}(P_{u,t}) - F_{p_u}(P_{u,t}-)]$, which
spreads any point mass of $Y_{p_u}$ uniformly across its jump interval so that
$U_t \sim \mathrm{Unif}(0, 1)$ and $F_{p_u}^{-1}(U_t) = P_{u,t}$ almost surely
even for discrete densities. Policy $\pi^M$ then sets
$\tilde P_{j,t} = F_{p_j}^{-1}(U_t)$; because $\pi$ may depend on raw
observations rather than posteriors alone, $\pi^M$ draws $\tilde Z_t$ from the
regular conditional distribution of $\xi_{p_j}$ given
$Y_{p_j} = \tilde P_{j,t}$, whose existence is supplied by the standard Borel
observation space without requiring continuity or common support, to append
$(j, \tilde Z_t)$ to $\tilde H_t$. By Lemma \ref{lem:stinc},
$Y_{p_u} \gst Y_{p_j}$, so $F_{p_u} \leq F_{p_j}$ and
$\tilde P_{j,t} = F_{p_j}^{-1}(U_t) \leq F_{p_u}^{-1}(U_t) = P_{u,t}$ almost
surely, preserving $P_{u(i),t} \geq \tilde P_{i,t}$ for all visited $i$. Let
$T^M(\pi^M)$ be the first hitting time of $[\de, 1]$ by the actual
$M$-population run: if $T^M(\pi^M)$ occurs before the simulated run reaches
$\de$, the actual stopping time $T^M(\pi^M)$ is frozen at that first hitting
time while the coupled loop continues hypothetically until $\tilde H_t$ reaches
$\de$ or round $M$ is completed; these additional actual-arm draws are purely
auxiliary observations used to complete $\tilde H_t$, do not alter
$T_{\bet}^M(\pi^M)$, and incur no additional cost in the stopped actual run. If
$\tilde H_M$ has still not reached $\de$, for rounds $t > M$, if
$T^M(\pi^M) > M$, policy $\pi^M$ continues in any fixed deterministic way on
$\{1, \ldots, M\}$ without consulting $\tilde H_t$, while we continue the
simulated history $\tilde H_t$ from $\tilde H_M$ under the conditioned policy
$\pi$, independently of the actual $M$-population run and with fresh observation
draws from the original model.

Because $\tilde Z_t$ has conditional predictive density $h_{p_j}$ given
$\tilde H_{t-1}$ throughout the coupled rounds and the simulated history
$\tilde H_t$ continues from $\tilde H_M$ under the conditioned policy $\pi$ after
round $M$, the simulated stopping time $\tilde T$ has the exact law of $T(\pi)$
under that conditioned policy. On $\{\tilde T \leq M\}$ some visited population
reaches $\tilde P_{j,\tilde T} \geq \de$ and hence
$P_{u(j),\tilde T} \geq \de$, giving $T^M(\pi^M) \leq \tilde T$, while on
$\{\tilde T > M\}$ one has
$T_{\bet}^M(\pi^M) \leq \tilde T_{\bet} + \bet^M/(1-\bet)$, so
$\E[T_{\bet}^M(\pi^M)] \leq \E[T_{\bet}(\pi)] + \bet^M/(1-\bet)$. Because at
each round $t$ policy $\pi^M$ depends only on the observed $M$-population
history up to round $t - 1$ and independent auxiliary randomization, it is an
admissible randomized policy on $\{1, \ldots, M\}$ (Section \ref{sec:model}),
giving $\E[T_{\bet}^M(\pi^*)] \leq \E[T_{\bet}^M(\pi^M)]$ by the finite-arm
index theorem (Remark \ref{rem:continuum}), using the index monotonicity proved
in Theorem \ref{thm:index}. Letting $M \to \infty$ and then $\bet \uparrow 1$
yields $\E[T(\pi^*)] \leq \E[T(\pi)]$. Finally, when $\al_\infty > 0$ and
$\al_1 < \de < 1$, every unsampled population satisfies $\al_i \geq \al_\infty$,
so the posterior selected by $\pi^*$ at every block start is at least
$\al_\infty$, and the block argument of Remark \ref{rem:finite} applies with
$\al_\infty$ in place of $\al$ and $\eta_0 = \al_\infty \eta_f$ to give
$\E[T(\pi^*)] \leq n_0 (\al_\infty \eta_f)^{-n_0} < \infty$. \Halmos
\end{proof}

\section{Joint Delta-Method Variance and Lattice Boundary Notes for Sections \ref{sec:sim} and \ref{sec:estimator}}
\label{ec:simdetails}

In Section \ref{sec:sim}, equation \eqref{eq:delta} gives the leading-order
delta-method bias and asymptotic variance of the cost ratio $\bar T / \bar I$.
When the accepted posterior $F_j$ overshoots $q_j$ randomly, as in continuous
models, the reward term $\overline{FI} / \bar I$ in $\widehat J(q_j)$ is a
second ratio sharing the denominator $\bar I$. Applying the multivariate delta
method to the three sample means $(\overline{FI}, \bar I, \bar T)$ with
$\phi(x, y, z) = (R x - z)/y$ and $\nabla \phi$ evaluated at
$(\E[FI], \mu_I, \mu_T)$ yields the asymptotic variance
$\nabla \phi^{\top} \Sigma \nabla \phi / M$, where $\Sigma$ is the $3 \times 3$
single-cycle covariance matrix of $(FI, I, T)$, finite by Lemma
\ref{lem:cycle}$(a)$ since $0 \leq FI \leq I \leq 1$. When $F_j = q_j$
deterministically on $\{I_j = 1\}$, as on the symmetric Bernoulli lattice at
reachable thresholds $q_j = p(j)$, one has $FI = q_j I$ identically, so
$\phi(q_j y, y, z) = R q_j - z/y$ and $\nabla \phi^{\top} \Sigma \nabla \phi / M$
reduces identically to \eqref{eq:delta}.

\begin{remark}
\label{rem:simboundary}
Two discrete-lattice boundary points govern exact implementation of the
estimator of Section \ref{sec:sim}. First, each simulated cycle must stop as
soon as the state leaves the half-open sampling interval $[\al, q_G)$, tested at
$S_0 = \al$ before the first sample, rather than the open interval
$(\al, q_G)$. Coded with $(\al, q_G)$, the estimator at $q = \al$ evaluates
``sample once, then decide'' rather than ``accept immediately,'' returning
$R\, p(1) - 1/\mu_I = 12 = V(\al)$ in the Section \ref{sec:estimator} benchmark
since $\mu_I = 1/2$, rather than the true deterministic payoff
$J(\al) = R\al = 10$. Second, forming a threshold grid on a discrete lattice by
rounding reachable posteriors upward in decimal, such as rounding
$p(2) = 49/58 \approx 0.8448276$ to $0.844828$, shifts the effective acceptance
boundary up by a full lattice step to $p(3)$.
\end{remark}

\section{Fixed-Horizon Discretization Gap and Numerical Verification Details}
\label{ec:certification}

\subsection{Fixed-horizon Lipschitz discretization gap for Remark \ref{rem:gridbracket}}

In Remark \ref{rem:gridbracket}, the horizon-free continuum brackets
$V_n^-(p) \leq V(p) \leq U_n^+(p)$ use only monotonicity of $V$ and the ceiling
initialization $U_0^+ \equiv R$, without any Lipschitz constant. If instead one
initializes both grid recursions from the floor $V_0^\pm = V_0$ and replaces
$Y_p$ in \eqref{eq:vn} by $Y_p^\pm$ on $[\al, \bar q)$, setting
$V_n^\pm(p) = V_n^\pm(\al)$ for $p < \al$ and $V_n^\pm(p) = Rp$ for
$p \geq \bar q$, induction gives $V_n^-(p) \leq V_n(p) \leq V_n^+(p)$. Moreover,
$V_n$ is $R$-Lipschitz in $p$: for every $n \geq 0$, $V_n$ is nondecreasing and
convex on $[0, 1]$ by Lemma \ref{lem:finiten}, satisfies $V_n(p) \geq Rp$ with
$V_n(1) = R$, is constant below $\al$, and equals $Rp$ on $[p^*_n, 1]$ for
$n \geq 1$ and on $[\al, 1]$ for $n = 0$, so for $0 \leq p_1 < p_2 < 1$ every
secant slope satisfies
$0 \leq [V_n(p_2) - V_n(p_1)]/(p_2 - p_1) \leq [V_n(1) - V_n(p_2)]/(1 - p_2)
\leq R$, and similarly at $p_2 = 1$. Since $dp/d\ell = p(1-p) \leq 1/4$, $V_n$
is $(R/4)$-Lipschitz in $\ell = \logit p$; hence
$a_n := \sup_p [V_n^+(p) - V_n(p)]$ satisfies $a_n \leq a_{n-1} + Rh/4$, giving
$\sup_p [V_n^+(p) - V_n^-(p)] \leq (nR/2) h$ at each fixed $n$ and the a priori
continuum bound $V_n^- \leq V \leq V_n^+ + \varepsilon_n$ via
\eqref{eq:bracket}.

\subsection{Interval-arithmetic and dyadic-rational protocol for Section \ref{sec:normal}}

Every interval bound reported in Remark \ref{rem:gridbracket} and Section
\ref{sec:normal} is obtained via $60$-digit outward-rounded decimal interval
arithmetic paired with exact integer arithmetic over dyadic
rationals of denominator $2^{45}$:
\begin{enumerate}
\item \emph{Log-odds grid construction.} For rational $R > 2$ and $\al = 1/2$,
$\bar q = 1 - 1/R > \al$ is exact rational, so the positive endpoint
$\ell_K = \logit \bar q = \log(R - 1) > 0$ and step $h = \ell_K / K > 0$
are enclosed as rigorous $60$-digit intervals
$\bm{h} = [\underline h, \overline h]$ under outward-rounded logarithm
evaluation. Each real grid point $\ell_k = k h$ ($1 \leq k \leq K - 1$) is
enclosed by $\bm{\ell}_k = k \bm{h}$, propagating grid uncertainty throughout.

\item \emph{Special functions ($\exp$, $\log$, $\logit$, and $\varsigma$).} At
each $k$, the grid posterior $p_k = \varsigma(\ell_k) = 1/(1 + e^{-\ell_k})$ and
its complement $1 - p_k = 1/(1 + e^{\ell_k})$ are enclosed directly via
outward-rounded exponential evaluation applied to $-\bm{\ell}_k$ and
$\bm{\ell}_k$, with exact endpoints $p_0 = 1/2$ and $p_K = \bar q$, and
outward-rounded to dyadic rationals $\lfloor p_k 2^{45}\rfloor / 2^{45}$ and
$\lceil p_k 2^{45}\rceil / 2^{45}$, and similarly for $1 - p_k$ and $R p_k$.

\item \emph{Normal distribution values and directed transition cells.} Unlike
the unrounded midpoint cells $[\ell_m - h/2,\, \ell_m + h/2)$ of
Table~\ref{tab:normal}, which use
$\Phi_0((d + \tfrac12)h \mp \tfrac12) - \Phi_0((d - \tfrac12)h \mp \tfrac12)$
for $d = m - k$ and preserve neither lower nor upper dominance, Remark
\ref{rem:gridbracket}'s directed quantizers $Q_h^-$ and $Q_h^+$ partition
$[\ell_0, \ell_K]$ into one-sided floor cells $[\ell_m, \ell_{m+1})$ for
$1 \leq m \leq K - 1$ in $V_n^-$ and ceiling cells $(\ell_{m-1}, \ell_m]$ for
$1 \leq m \leq K$ in $U_n^+$. Under $Z_{p_k} = \ell_k + \Lambda$ with
$\Lambda \sim N(\pm 1/2, 1)$ under $f$ and $g$, all grid-point thresholds depend
only on integer multiples $j h$ for $j \in \{-K, \ldots, K\}$. By strict
monotonicity, $\Phi_0([a, b]) = [\Phi_0(a), \Phi_0(b)]$, and at each endpoint
$u$ we enclose $\Phi_0(u)$ in $60$-digit outward-rounded interval arithmetic via
$M_0 = 80$ power-series terms with explicit interval addition of
$[-\overline{\mathcal R}_{M_0}(u),\, \overline{\mathcal R}_{M_0}(u)]$:
\begin{align*}
\Phi_0(u) &= \frac{1}{2}
  + \frac{1}{\sqrt{2\pi}} \sum_{m=0}^{M_0 - 1}
    \frac{(-1)^m u^{2m+1}}{m!\, (2m + 1)\, 2^m}
  + \mathcal R_{M_0}(u), \\
|\mathcal R_{M_0}(u)| &\leq \overline{\mathcal R}_{M_0}(u)
  := \frac{1}{\sqrt{2\pi}}\,
  \frac{|u|^{2M_0 + 1}\, e^{u^2 / 2}}{M_0!\, (2M_0 + 1)\, 2^{M_0}},
\end{align*}
where all queried arguments satisfy $|u| \leq \log 19 + 1/2 < 3.45 \leq 3.5$, so
$\overline{\mathcal R}_{80}(u) < 5.2 \times 10^{-56}$ and every interval
enclosure $\Phi_0(j\bm{h} - 1/2)$ has verified width below $10^{-55} < 10^{-48}$,
with $\Phi_0(j\bm{h} + 1/2) = 1 - \Phi_0((-j)\bm{h} - 1/2)$. Writing
$d = m - k$, with $\mp$ equal to $-$ under $f$ and $+$ under $g$, $Q_h^-$
assigns state $\ell_m$ for $1 \leq m \leq K - 1$ the floor-cell probability
$\Phi_0((d + 1)\bm{h} \mp 1/2) - \Phi_0(d\bm{h} \mp 1/2)$ and $\ell_0$ the
collapse mass $\PR(Z_{p_k} < \ell_1) = \Phi_0((1 - k)\bm{h} \mp 1/2)$, each
floored to $2^{-45}$ in $V_n^-$; $Q_h^+$ assigns state $\ell_m$ for
$1 \leq m \leq K$ the ceiling-cell probability
$\Phi_0(d\bm{h} \mp 1/2) - \Phi_0((d - 1)\bm{h} \mp 1/2)$ and $\ell_0$ the
collapse mass $\PR(Z_{p_k} \leq \ell_0) = \Phi_0(-k\bm{h} \mp 1/2)$, each ceiled
to $2^{-45}$ in $U_n^+$; and the above-$\bar q$ expectation
$R p_k [1 - \Phi_0((K - k)\bm{h} - 1/2)]$ is floored to $2^{-45}$ in $V_n^-$ and
ceiled to $2^{-45}$ in $U_n^+$.

\item \emph{Exact outward-rounded integer sums.} Probability numerators lie in
$[0, 2^{45}]$, requiring $46$ bits, and value numerators at $R \leq 20$ lie in
$[0, 20 \cdot 2^{45}]$, requiring $50$ bits, so exact inner products over
denominator $2^{90}$ have numerators up to $20 \cdot 2^{90} < 2^{95}$, requiring
at most $95$ bits. Decomposing each nonnegative numerator below $2^{60}$ into
three unsigned $20$-bit limbs in $\{0, \ldots, 2^{20} - 1\}$, accumulating the
limb convolutions in signed $64$-bit integers where each sum of at most
$K \leq 5{,}889$ products below $2^{40}$ is below
$5{,}889 \cdot 2^{40} < 2^{53} < 2^{63} - 1$ with zero floating-point
operations, and reassembling the exact sum in arbitrary-precision integers before
integer floor division by $2^{45}$ in $V_n^-$ and ceiling division by $2^{45}$
in $U_n^+$, cross-checked directly against unsplit arbitrary-precision sums at
$n = 90$, preserves
$\underline V_n^-(p_k) \leq V_n^-(p_k) \leq V(p_k) \leq U_n^+(p_k) \leq
\overline U_n^+(p_k)$ in exact real arithmetic at every step
$n = 1, \ldots, 90$.

\item \emph{Sampling-versus-acceptance comparisons and displayed posteriors.} At
$R = 20$, $K = 5{,}889$, and $n = 90$, this yields the exact dyadic bounds
\begin{align*}
V_{90}^-(0.5) &\geq \frac{441{,}643{,}038{,}315{,}018}{2^{45}}
  = 12.5522501070\ldots \;>\; 12.552250, \\
U_{90}^+(0.5) &\leq \frac{441{,}734{,}275{,}794{,}689}{2^{45}}
  = 12.5548432321\ldots \;<\; 12.554844.
\end{align*}
To certify $p^* > p_j$ at $j = 1{,}928$, the downward-rounded sample branch is
compared against the upward-rounded acceptance payoff
$\lceil R p_j \cdot 2^{45}\rceil / 2^{45}$, exceeding it by
$+6.2779 \times 10^{-4} > 0$, while the interval enclosure of $p_{1928}$
satisfies $\underline p_{1928} = 0.7239179638\ldots > 0.7239$. Symmetrically, to
certify $U_{90}^+(p_k) = R p_k$ identically at $k = 1{,}932$, both the
upward-rounded sample branch and $\overline U_{90}^+(0.5)$ are compared against
the downward-rounded acceptance payoff
$\lfloor R p_k \cdot 2^{45}\rfloor / 2^{45}$, lying below it by
$7.1745 \times 10^{-4}$ and $1.9315$, respectively, while
$\overline p_{1932} = 0.7243174980\ldots < 0.7244$. At $K = 4{,}500$ and
$n = 90$, the same protocol certifies an upward-rounded sample branch of at most
$183{,}651{,}497{,}643{,}483 / 2^{45} = 5.2196895025\ldots < 5.22$ at
$R = 261/25 = 10.44$ and
$V_{90}^-(0.5) \geq 183{,}847{,}885{,}175{,}688 / 2^{45} = 5.2252711719\ldots > 5.225$
at $R = 209/20 = 10.45$.
\end{enumerate}

\subsection{Exact rational verification for Section \ref{sec:nrnum} and simulation parameters}

For the Bernoulli two-restart-state dynamic program $W_2(d, b)$ of Section
\ref{sec:nrnum}, all transitions on $0 \leq d, b \leq D_{\max}(R)$ have rational
probabilities, so the Bellman equations admit exact rational solution without
floating-point error:
\begin{enumerate}
\item Across $R \in \{4, 10, 12, 20, 30, 40\}$, exact rational policy iteration
verifies $W_2(d, 0) = W_2(0, d) = V(p(d))$ for all $0 \leq d \leq D_{\max}(R)$,
with $W_2(0, 0) = V(\al)$ equal to $2, 5, 32/5, 12, 585/29$, and $830/29$.

\item On $[R_0, 50]$ with $R_0 = 77561/2205$ and $D_{\max}(R) = 5$, parametric
homotopy over $\{0, \ldots, 5\}^2$ partitions $[R_0, 50]$ into three closed
intervals on each of which one stationary policy satisfies all rational Bellman
inequalities at both endpoints, and thus by linearity for every $R$ in the
interval: $[77561/2205,\, 342250/9261]$, where $(3, 3)$ switches to sampling at
the right endpoint; $[342250/9261,\, 18070/441]$, where $d = 2$ switches in the
scalar problem; and $[18070/441,\, 50]$. Because $(3, 2)$ and $(3, 1)$ accept
$R p(3)$ throughout $[R_0, 18070/441]$, $(3, 3)$ is unreached from
$\min\{d, b\} \leq 2$, yielding
\begin{align*}
W_2(2, 1) &= \frac{121079\, R - 310244}{132878}, \\
W_2(2, 2) &= \frac{8875468\, R - 17777560}{9633655},
\end{align*}
whence $W_2(2, 1) - V(p(2)) = (4410 R - 155122)/66439 > 0$ on
$(R_0, 18070/441]$ and returning at $(1, 2)$ exceeds sampling $d = 1$ by
$(9261 R - 111220)/420500 \in [36989/72500,\, 37/58]$. On $[18070/441,\, 50]$,
both margins remain constant at $W_2(2, 1) - V(p(2)) = 882/2291 \approx 0.3850$
and $W_2(2, 1) - [s(1) W_2(2, 2) + (1 - s(1)) V(p(2)) - 1] = 37/58 \approx
0.6379$.

\item Under the coarser cap $D = 4 < D_{\max}(40) = 5$ at $R = 40$, solving the
rational Bellman systems with $\max\{d, b\} > 4$ pinned below to
$R\max\{p(d), p(b)\}$ and above to $R$ gives
\begin{align*}
\underline W_2(2, 1) &= \frac{2266458}{66439} = 34.113367\ldots \;>\; 34.1133, \\
\overline W_2(0, 2) &= \frac{980}{29} = 33.793103\ldots \;<\; 33.7932, \\
s(1)\overline W_2(2, 2) + [1 - s(1)]\overline W_2(0, 2) - 1
  &= \frac{55637531}{1660975} = 33.496910\ldots \;<\; 33.4970.
\end{align*}
\end{enumerate}

Finally, the regenerative simulation estimates use common random numbers
over candidate thresholds for Figure~\ref{fig:checks} at $M = 2 \times 10^5$
cycles in Section \ref{sec:estimator} and for the normal cross-check at
$M = 10^5$ cycles in Section \ref{sec:normal}, yielding
$\widehat J(0.725) = 12.5239 \approx 12.52$.

\end{document}